\documentclass[a4paper,reqno]{amsart}

\usepackage[utf8]{inputenc}
\usepackage{amssymb}
\usepackage{enumitem}
\usepackage{mathrsfs}
\usepackage{mathtools}
\usepackage{exscale}
\usepackage{relsize}
\usepackage{stmaryrd}
\setlist[enumerate]{label=\textnormal{(\roman*)}}
\usepackage{hyperref}
\usepackage{xcolor}
\usepackage{slashed}
 \usepackage[leqno]{amsmath}
\usepackage{appendix}
\usepackage{verbatim}
\usepackage{needspace}
\newtheorem{theorem}{Theorem}[section]
\newtheorem{corollary}[theorem]{Corollary}
\newtheorem{lemma}[theorem]{Lemma}
\newtheorem{proposition}[theorem]{Proposition}
\newtheorem{claim}[theorem]{Claim}
\theoremstyle{definition}

\newtheorem{remark}[theorem]{Remark}
\newtheorem*{remark*}{Remark}
\numberwithin{equation}{section}
\newcommand\RR{  \mathbb{R}}
\newcommand{\eps}{\epsilon}
\newcommand\ZZ{\mathbb{Z}}
\newcommand\ud{\, \mathrm{d}}

\newcommand{\LL}{\mathcal{L}}
\newcommand{\AT}{\mathcal{A}(T)}
\newcommand{\HLRd}{\dot{H}^1\times L^2(\mathbb{R}^d)}
\newcommand{\HLES}{(\dot{H}^1\times L^2)\cap (\dot{H}^{s_c}\times \dot{H}^{s_c-1})}
\newcommand{\HLS}{\dot{H}^{s_c}\times \dot{H}^{s_c-1}(\mathbb{R}^d)}

\newcommand{\CHSc}{\dot{\mathcal H}^{s_c}(\mathbb{R}^d)}

\newcommand{\Red}[1]{{\color{red}#1}}

\begin{document}
 \parindent=8pt
    \title[Energy-subcritical NLW with inverse-square potential]{Scattering for the defocusing energy-subcritical wave equation with an inverse-square potential in the critical space}

 \author{Haiming Du}

\address{Beijing Institute of Mathematical Sciences and Applications, Beijing 101408, People’s Republic of China}
 \email{duhaming@bimsa.cn}
\author{Baoping Liu}

\address{Department of Mathematics, School of Mathematical Sciences\\
	Peking University\\
	Beijing\\ China}
 \email{baoping@math.pku.edu.cn}
\thanks{
The authors are supported by the NSF of China (grant nos. 12571254 and 12341102).}

    \begin{abstract}
We study the defocusing energy-subcritical nonlinear wave equation with an inverse-square potential in $\mathbb{R}^{1+d}$
	\[ u_{tt}-\Delta u+\frac{a}{|x|^2}u+|u|^{p-1}u=0, \] for $d \ge 3$, $\frac{d+3}{d-1}\le p< \frac{d+2}{d-2}$, and $a\ge -\frac{(d-1)(d-3)}{4}$. We prove global well-posedness and scattering for radial initial data lying in the critical Sobolev space $\dot{H}^{s_c}(\mathbb{R}^d)\times\dot{H}^{s_c-1}(\mathbb{R}^d)$.

   We also extend the global well-posedness result to the nonlinear wave equation with more general radial potentials, which may have a singularity at $0$ and quadratic decay at infinity.

Our proof follows the work of Dodson~\cite{Dodson, Dodson10}, which uses the Fourier truncation method and the hyperbolic coordinate transformation. Another key ingredient is the endpoint Strichartz estimate for wave equations with potentials of critical decay.

    \end{abstract}           

    \maketitle

 	\tableofcontents

\section{Introduction}
In this paper, we study the defocusing wave equation with an inverse-square potential in $\RR \times \RR^d$,  $d \ge 3$,
\begin{equation}\label{NLW} 
\left\{\begin{aligned}
u_{tt}-\Delta u+\frac{a}{|x|^2}u+|u|^{p-1} u&=0, \quad  (t,x)\in \RR  \times \RR^d,\\ 
u(0,x)=u_0(x), \quad u_t(0,x)&=u_1(x). 
 \end{aligned}\right.
\end{equation}
For $a>-\frac{(d-2)^2}{4}$, the map 
$$
Q(f)=\int_{\mathbb{R}^d}\left( |\nabla f(x)|^2+\frac{a}{|x|^2}|f(x)|^2\right)  \ud x
$$
defines a positive-definite quadratic form on $C_c^{\infty}\left(\mathbb{R}^d\backslash\{0\}\right)$, as guaranteed by the sharp Hardy inequality.  The operator 
 \[\mathcal{L}_a=-\Delta+\frac{a}{|x|^2}\] is the Friedrichs extension associated with $Q$ and is positive definite. For the general construction, see~\cite{Simon}. For discussions of the operator $\mathcal{L}_a$, see~\cite{Planchon2, Visan-1, Planchon3, Planchon1}.

Equation~\eqref{NLW} is Hamiltonian with the conserved energy 
\begin{equation} 
E(u(t)) = \frac{1}{2} \int \left( |\nabla_{t,x} u(t,x)|^{2} +a \frac{|u(t,x)|^2}{|x|^2}+ \frac{2}{p+1}|u(t,x)|^{p+1} \right) \ud x.
\end{equation}
 The equation is invariant under the scaling
\begin{equation}\label{scaling}
u_{\lambda}(t,x) = \lambda^{\frac{2}{p-1}} u(\lambda t, \lambda x),
\end{equation}
which implies that the scale-invariant space is $ \dot{H}^{s_c}\left(\RR^d\right)\times \dot{H}^{s_c-1}\left(\RR^{d}\right)$, with
\begin{equation}
s_c=\frac{d}{2}-\frac{2}{p-1}.
\end{equation}
In particular, we consider $\frac{d+3}{d-1}\le p< \frac{d+2}{d-2}$, which corresponds to $\frac{1}{2} \le s_c <1$. This is the energy-subcritical problem. 
The goal of this paper is to address the global behavior of \eqref{NLW} in the radial setting. Our main result is the following theorem.
\begin{theorem}\label{main theorem}
Suppose that $d \ge3$, $\frac{d+3}{d-1}\le p < \frac{d+2}{d-2}$, and $a\ge-\frac{(d-1)(d-3)}{4}$. Then the initial value problem \eqref{NLW} is globally well-posed for radial initial data $$\left(u_{0}, u_{1}\right) \in \dot{H}^{s_c}(\RR^d) \times \dot{H}^{s_c-1}(\RR^d).$$ 
The solution $u(t,x)$ scatters in both time directions. More precisely, there exist solutions $v_{\pm}(t,x)$ to the linear wave equation $(\partial_t^2+\mathcal{L}_a) v_{\pm}=0$ such that
\begin{equation}
    \lim _{t \rightarrow \pm \infty}\|\left( u-v_{\pm},\partial_{t}u-\partial_{t}v_{\pm}\right) \|_{ \dot{H}^{s_c} \times  \dot{H}^{s_c-1}}=0. \label{mainresult:scattering}
\end{equation}
	
\end{theorem}
\begin{remark}\label{scattering-lwa-lw}
Under the assumptions of Theorem~\ref{main theorem}, we can 
replace $v_{\pm}$ by $\tilde{v}_{\pm}$, which are solutions to the free wave equation $(\partial_t^2 -\Delta)\tilde{v}_{\pm}=0$. This is proved in Lemma~\ref{lem:potential-nonpotential}.
\end{remark}
We also consider the wave equation with a more general potential,
\begin{equation}\label{NLWV}
\left\{\begin{aligned}
u_{tt}-\Delta u+Vu+|u|^{p-1} u&=0, \quad  (t,x)\in \RR  \times \RR^d,\\ 
u(0,x)=u_0(x), \quad u_t(0,x)&=u_1(x).\end{aligned}
\right.
\end{equation}
Under suitable conditions on $V$
 ensuring the validity of the Morawetz and endpoint Strichartz estimates, we can prove global existence.  
 We state assumptions (A1)--(A5) in Section~\ref{sec:Strichartz}.

\begin{theorem}\label{Mainthm:EqV}
If $V$ satisfies (A1)--(A5) and $\frac{1}{2}\le s_c<1$, the initial value problem \eqref{NLWV} is globally well-posed for radial initial data $$\left(u_{0}, u_{1}\right) \in \dot{H}^{s_c}(\RR^d) \times \dot{H}^{s_c-1}(\RR^d).$$ 
\end{theorem}

\subsection{Background and previous results} 
To give an overview of the history, 
we start with the nonlinear wave equation without potential,
\begin{equation}\label{equ-ref}
\left\{\begin{array}{l}
\square u=u_{t t}-\Delta u=- |u|^{p-1} u, \\
\left.\left(u, u_t\right)\right|_{t=0}=\left(u_0, u_1\right).
\end{array}\right.
\end{equation}
Lindblad and Sogge~\cite{Sogge} proved sharp local well-posedness for \eqref{equ-ref} with initial data in $\dot{H}^{s} \times \dot{H}^{s-1}(\RR^d)$ if $s \ge s(p,d)$. It is slightly complicated to define $s(p,d)$; however, we note that $s(p,d)=s_c$ for $p\geq p_{con}=\frac{d+3}{d-1}$, while $s(p,d)> s_c$ for $p< p_{con}$.
The energy-critical wave equation has been extensively studied by Grillakis~\cite{Grillakis-1, Grillakis-2}
and later by Bahouri and Gérard~\cite{Bahouri} and Shatah and Struwe~\cite{Shatah-Struwe-1, Shatah-Struwe-2}. These works establish global existence and scattering to a free wave for finite-energy data. The difficulty with the energy-subcritical equation is that we cannot apply the conservation of energy when studying the problem in the critical space.  
 Shen~\cite{Shen2} established the global well-posedness and scattering result for the radial 3D energy-subcritical case under the assumption that the $\dot{H}^{s_c} \times \dot{H}^{s_c-1}$ norm of the solution is uniformly bounded throughout its lifespan, for $3<p<5$. The proof uses the concentration-compactness method developed by Kenig and Merle~\cite{Kenig-1, Kenig-2, Kenig-3}. Under the same assumption, Dodson and Lawrie~\cite{Dodson1} proved global existence and scattering for the cubic 3D radial case. Dodson, Lawrie, Mendelson, and Murphy~\cite{Dodson7} proved the same result for the nonradial 3D energy-subcritical case ($3<p<5$). On the other hand, unconditional global well-posedness results are also available. In~\cite{Dodson9, Dodson8, Dodson13}, Dodson proved a global well-posedness and scattering result for the defocusing wave equation with data in the Besov space $\dot{B}_{1,1}^{s_c+\frac{d}{2}}\times \dot{B}_{1,1}^{s_c+\frac{d-2}{2}}$, which is a scale-invariant subspace of $\dot{H}^{s_c}(\mathbb{R}^d) \times \dot{H}^{s_c-1}(\mathbb{R}^d)$. See also the work of Miao, Yang, and Zhao~\cite{Miao4} for the five-dimensional conformally invariant equation. In a recent breakthrough, Dodson~\cite{Dodson, Dodson10} proved scattering for the defocusing wave equation with radial initial data lying in the critical Sobolev space for $3 \leq p < 5$ in three dimensions. 
Later, he extended the result to higher dimensions in~\cite{Dodson12, Dodson11}. From a different perspective, Shen~\cite{shen5} proved the scattering result for \eqref{equ-ref} in three dimensions with initial data in a weighted energy space using the inward/outward energy method. Yang~\cite{Yang} and Wei and Yang~\cite{Yang-1, Yang-2} studied the problem using the vector field method and established pointwise decay and scattering for initial data with finite weighted energy. Their estimates also cover low powers of the nonlinearity.

We now turn to the wave equation \eqref{NLW} with an inverse-square potential. Such equations arise in various problems in physics and geometry; see, for instance, \cite{Taylor, Gajic2023}.
    Schlag, Soffer, and Staubach proved dispersive estimates for the linear wave and Schr\"odinger equations on a class of manifolds with conical ends~\cite{SchlagSofferStaubachI, SchlagSofferStaubachII}.  
One of the main ingredients in their proofs is the analysis of one-dimensional Schr\"{o}dinger operators with inverse-square-type potentials.


From a mathematical point of view, the inverse-square potential is the borderline case in the study of wave equations with a potential.  In fact, we have dispersive and Strichartz estimates for 
\[(\square +V(x))u=0\]
for $V$ decaying faster than $|x|^{-2}$, under suitable spectral assumptions on $-\Delta+V$; see the survey by Schlag~\cite{SchlagSurvey} for more details. 
For the wave equation with the inverse-square potential, Strichartz estimates were initially proved in the radial setting in~\cite{Planchon3, Planchon1} and later in the nonradial setting in~\cite{Planchon2}. These estimates were subsequently extended in~\cite{Planchon4} to general potentials decaying like $|x|^{-2}$ at infinity, using the weighted $L^2$ estimate. It is important to note that for general potentials of critical decay, the Strichartz estimate in that work was proved only for initial data in $\dot{H}^{\frac{1}{2}}\times \dot{H}^{-\frac{1}{2}}$~\cite{Planchon4}, while for the inverse-square potential $V=\frac{a}{|x|^{2}}$, the results in~\cite{Planchon2, Planchon3} allow initial data with regularity in a range depending on $a$ and the Strichartz exponent.

Under the radial assumption, the range of Strichartz-admissible exponents can be extended. This follows from the results of Sterbenz (with an appendix by Rodnianski)~\cite{JS} for the free wave equation and of Miao, Zhang, and Zheng~\cite{Miao2} for the equation with an inverse-square potential when $a>\frac{1}{(d-1)^2}-\frac{(d-2)^2}{4}$. This is particularly useful since the endpoint Strichartz exponent is included in the extended range.

For the nonlinear equation \eqref{NLW}, global well-posedness for small data was established in~\cite{Planchon1, Planchon2} using the Strichartz estimate. In the energy-critical case, Miao, Murphy, and Zheng~\cite{Miao3} proved global well-posedness for \eqref{NLW} and scattering to a solution of $\square u+a |x|^{-2}u=0$ for $a>-\frac{1}{4}+\frac{1}{25}$ when $d=3$ and $a>-1+\frac{1}{9}$ when $d=4$. In the energy-subcritical case in dimensions $3\leq d\leq 6$, Miao, Shen, and Zhao~\cite{Miao} 
demonstrated that radial energy solutions to \eqref{NLW} scatter to a free wave outside the light cone and developed a scattering theory for solutions with radial data lying in weighted energy spaces for $a>-\frac{(d-2)^2}{4}+(\frac{(d-2)p-d}{2p})^2$. 

To our knowledge, scattering for the energy-subcritical equation \eqref{NLW} in critical or scale-invariant spaces has not been addressed previously. It is the focus of this paper.

\subsection{Outline of the proof}

The main challenge in proving global well-posedness and scattering for equation \eqref{NLW} is the lack of a conserved quantity that can control the critical norm of the solution. To overcome this difficulty, we follow the approach of Dodson~\cite{Dodson, Dodson10}, who established the first unconditional global well-posedness and scattering result for the energy-subcritical wave equation in three dimensions for data in the critical Sobolev space.

To prove the global existence of the solution to \eqref{NLW}, our main strategy involves decomposing the initial data into a high-frequency piece that is small in the critical Sobolev space and a low-frequency piece with finite energy. We evolve the high-frequency part by equation \eqref{NLW}. Then the corresponding solution $w(t,x)$ exists globally and scatters by the small-data theory. We evolve the low-frequency part using the difference equation, whose solution $v(t,x)$ exists locally on a time interval $[0,T]$ with $T$ depending on $E(v(0))$. Then the main task is to control the growth of the energy of $v$. With the help of the Morawetz estimate, we prove that $E(v(t))$ grows slowly for $d=3$ and stays bounded for $d\geq 4$. Iterating this argument extends the solution globally in time.

The proof of scattering involves demonstrating the finiteness of a global spacetime norm. The most natural choice for this norm in equation \eqref{NLW} is $L_{t,x}^{\frac{(d+1)(p-1)}{2}}(\RR \times \RR^d)$. We divide the entire spacetime region into two parts: one is inside the light cone $\Omega_{in}:=\left\lbrace |x|\le R+|t|\right\rbrace$ and the other is outside the light cone $\Omega_{out}:=\left\lbrace|x|\ge R+|t|\right\rbrace$. In $\Omega_{out}$, by finite speed of propagation and a small-data argument, 
 we can choose $R=R(u_0,u_1,\epsilon)$ sufficiently large that $$
\|u(t,x)\|_{L_{t,x}^{\frac{(d+1)(p-1)}{2}}(|x|\ge R+|t|)} \lesssim \epsilon.
$$ 
After rescaling and translating time, our goal inside the light cone is to prove 
\begin{equation}\label{aiminside light cone}
\|u(t,x)\|_{L_{t,x}^{\frac{(d+1)(p-1)}{2}}(|x|\le |t|-\frac{1}{2})} < \infty.
\end{equation}
We pass to hyperbolic coordinates following~\cite{Shen3}. 
Define $\mathbf{T}_1$ and $\mathbf{T}_2$ by
\begin{align}
\left(\mathbf{T}_1 u\right)(t,x)&=|x|^{\frac{d-1}{2}} u(t,x),\\
\left(\mathbf{T}_2 w\right)(\tau,s)&=w\left(e^\tau \cosh s, e^\tau \sinh s\right).
\end{align}
We then define the hyperbolic transform by
\begin{equation}\label{hyper trans}
\tilde{u}(\tau,s)=\mathbf{T}_1^{-1} \circ \mathbf{T}_2 \circ \mathbf{T}_1u=\left( \frac{e^{\tau }\sinh s}{s}\right)^\frac{d-1}{2}u\left(e^\tau \cosh s,e^\tau \sinh s\right).
\end{equation}
Now $\tilde{u}(\tau,s)$ satisfies
\begin{equation}\label{equ-hyper}
\Big(\partial_{\tau \tau} - \partial_{ss} - \frac{d-1}{s} \partial_{s}\Big) \tilde{u} +\left(\frac{a+\lambda_{d}}{\sinh^2 s}-\frac{\lambda_{d}}{s^2} \right) \tilde{u}+e^{-\gamma_{d, p}\tau}\left( \frac{s}{\sinh s}\right)^{\gamma_{d, p}+2}|\tilde{u}|^{p-1}\tilde{u}  =0,
\end{equation}
where $\lambda_{d} =\frac{(d-1)(d-3)}{4}, \gamma_{d, p}=\frac{(d-1)(p-1)}{2}-2$. 
 The energy of $\tilde{u}$ is
\begin{align*}
\mathcal{E}(\tilde{u}(\tau)) &=\frac{1}{2} \int \left( |\partial_{s} \tilde{u}|^{2} + |\partial_{\tau} \tilde{u}|^{2}  + \left(\frac{a+\lambda_{d}}{\sinh^2 s}-\frac{\lambda_{d}}{s^2} \right)\tilde{u}^2 \right) s^{d-1}\ud s\\&+\frac{1}{p+1}\int_0^{\infty}e^{-\gamma_{d, p}\tau} |\tilde{u}|^{p+1}\left(\frac{s}{\sinh s}\right)^{\gamma_{d, p}+2} s^{d-1}\ud s.
\end{align*}

Estimate~\eqref{aiminside light cone} can be rewritten in hyperbolic coordinates as a spacetime estimate for $\tilde{u}$ in \eqref{hyper-scattering norm}.  As in the proof of global well-posedness, we decompose $\tilde{u}$ into two pieces $\tilde{w}$ and $\tilde{v}$, corresponding to small data and finite-energy data. 
 For $\tilde{w}$,  \eqref{aiminside light cone} follows from small-data theory. For $\tilde{v}$, \eqref{aiminside light cone} follows from the Morawetz estimate, provided we can control the growth of $\mathcal{E}(\tilde{v})$. In this sense,  the proof of scattering reduces to an argument similar to the one for global well-posedness.
  See Section~\ref{sec:scattering} for more details.


The argument discussed above works for $p> 2$.  For $p\leq 2$, which corresponds to $d\geq 6$ (also $d=5, s_c=\frac{1}{2}$), the nonlinearity in the difference equation is of the form $\inf\{|v|^{p-1}|w|, |v||w|^{p-1}\}$. We do not see an easy way to control the growth of $E(v(t))$ or $\mathcal{E}(\tilde{v}(t))$ because the power of $v$ is too low.  To overcome this,  we follow~\cite{Dodson12, Dodson11}. 
The intuition is that the low-frequency piece $v(t,x)$ should be larger than the high-frequency solution $w(t,x)$ (since $w$ has small data).  We evolve the high-frequency piece by a ``modified equation''~\eqref{e-high}. The solution still exists globally and scatters by small-data theory. We then evolve the low-frequency piece by the difference equation~\eqref{e-low}. 
Now, to bound the derivative of $E(v(t))$, we have the freedom to trade $w$ for $v$ and thus gain enough power of $v$ to close the estimate.   The same idea is applied in the proof of scattering.
We will also use this strategy in dimensions $3\leq d\leq 5$, so as to have a unified proof for all dimensions $d\geq 3$. See Sections~\ref{sec:gwp} and~\ref{sec:scattering} for more details. 

Now, let us discuss some technical issues that we encounter. The first concerns Strichartz estimates. For $d>3$, even when $a=0$, once we apply the hyperbolic coordinate transformation, we are led to consider a wave equation with a potential that decays quadratically at infinity, as in \eqref{equ-hyper}. Since we are dealing with a radial solution, we want to extend the Strichartz estimate in~\cite{Planchon2, Planchon4} to a wider admissible range, and also allow data with general regularity. This was done in~\cite{Miao2} for the inverse-square potential. In this paper, we prove weighted $L^2$ estimates for solutions of the linear wave equation with a class of time-independent potentials.  By~\cite{Kazuhiro}, we see that the heat kernel estimate for  $\mathcal{L}_V=-\Delta +V $ is essentially the same as in the inverse-square case, and thus we can adapt the argument in~\cite{Visan-1} to establish $L^p$ equivalence for Sobolev spaces defined using $\mathcal{L}_V$ and those defined through $-\Delta$. Then the weighted $L^2$ estimates together with Sobolev embedding imply Strichartz estimates.  With these estimates, global well-posedness for both \eqref{NLW} and \eqref{NLWV} can be established using the same method. However, applying the hyperbolic coordinate transformation reveals a key difference: \eqref{NLW} transforms to \eqref{equ-hyper} with a time-independent potential, whereas \eqref{NLWV} transforms into an equation featuring a time-dependent potential. This time-dependent potential makes Strichartz estimates the main obstacle to proving scattering for \eqref{NLWV}. Indeed, if all Strichartz estimates hold, the proof would apply equally to both equations.

The second issue concerns the range of $a$. From the Morawetz estimate for equation \eqref{NLW} (see Lemma~\ref{lem:Morawetz} with $V=\frac{a}{|x|^2}$), we obtain the global spacetime bound when $a>-\lambda_d$,
\begin{equation}
 \int_0^T \int_{\mathbb{R}^d} \frac{|u|^2}{|x|^3}\ud x \ud t \lesssim \|u\|_{L_{t}^{\infty} \dot{H}^{1}\left([0, T] \times \RR^{d}\right)}\left\|u_{t}\right\|_{L_{t}^{\infty} L_{x}^{2}\left([0, T] \times \RR^{d}\right)}.
\end{equation}
When $a=-\lambda_d$, we obtain the weaker estimate 
\begin{equation}
\frac{1}{R}\int_0^T \int_{|x|\leq R} \frac{|u|^2}{|x|^2}\ud x \ud t \lesssim \|u\|_{L_{t}^{\infty} \dot{H}^{1}\left([0, T] \times \RR^{d}\right)}\left\|u_{t}\right\|_{L_{t}^{\infty} L_{x}^{2}\left([0, T] \times \RR^{d}\right)}.
\end{equation}
To control the growth of $E(v(t))$ with this estimate, we divide the spatial domain into annuli and sum the resulting bounds. In fact, this is exactly the idea Dodson used in the three-dimensional case~\cite{Dodson}.  However, it is unclear how to extend our result for $a<-\lambda_d$, as there is no reasonable Morawetz estimate.

Finally, we want to point out that, in recent works~\cite{Dodson11, Dodson12}, Dodson 
obtained global well-posedness and scattering for the subcritical wave equation in all dimensions $d\geq 4$, with a remarkably simple proof. The proof is based on the Fourier truncation method together with the use of conformal energy. The critical observation is that the conformal energy is nonincreasing and controls the $L^{p+1}_x$ norms of the solution. Hence, it is possible to obtain a spacetime bound for the solution, which further implies scattering. See also the earlier work of Dodson~\cite{Dodson8}.  It is an interesting question whether this method applies to wave equations with an inverse-square potential or more general potentials.  
Finding such a conformal energy is nontrivial for equations with a potential. At a technical level, it is related to finding conformal Killing vector fields that have nice commutators with the flow; see the discussion in~\cite[Chapter 2.5]{Tao-book} and~\cite{DK}. 
 Even if we succeed in defining this quantity for equation~\eqref{NLW}, 
it is conceivable that the well-posedness and scattering result would still be valid only for $a\geq -\lambda_d$ because the proof involves the same Morawetz estimate as in our paper. 
 
\subsection{The structure of this paper}
In Section~\ref{sec:preliminary}, we introduce basic notation and inequalities. Section~\ref{sec:Strichartz} develops the distorted Hankel transform and gives heat kernel estimates. In Section~\ref{sec:Virial}, we prove the weighted $L^2$ and Strichartz estimates and the virial identity. In Section~\ref{sec:gwp}, we prove global well-posedness using the Fourier truncation method. The key part is to control the growth of the low-frequency piece. In Section~\ref{sec:scattering}, we prove scattering using the hyperbolic coordinate transformation. 
\par\medskip
\noindent \textbf{Acknowledgments.}
The first author is deeply grateful to Professor Rapha\"el C\^ote
 for his guidance and support.
The authors thank Professors Rapha\"el C\^ote and Lifeng Zhao for their valuable comments and suggestions on this result.

\noindent \textbf{AI usage statement.}
This paper is based on the first author's doctoral thesis submitted to Peking University. The final version of the thesis was deposited in the Peking University Library in February 2025. The thesis already contained Theorem~\ref{main theorem} but not Theorem~\ref{Mainthm:EqV}, which requires additional work. 
In revising the manuscript, the authors used generative AI tool  to help improve the writing of Subsection~\ref{subsec:hankel} and Claim~\ref{claim_hankel}.

All other mathematical content is entirely the authors' own work. In the final round, we used generative AI tool  to review the entire manuscript.



\section{Preliminaries}\label{sec:preliminary}
\subsection{Notation} We write $X\lesssim Y$ or $Y\gtrsim X$ to indicate $X\leq CY$ for
some constant $C>0$. We write $X\simeq Y$ if 
$c_1 X\leq Y\leq c_2 X$ for some constants $c_1,c_2>0$. We indicate dependence on additional parameters by subscripts.

We consider time-independent radial potentials $V(x)=V(|x|)$ and write
\[\mathcal{L}_V=-\Delta +V.
\] 
For the two potentials used throughout the paper, we write
 \begin{equation}
 V_a=\frac{a}{|x|^2}, \quad  V_{a,h}(r)=\frac{a+\lambda_{d}}{\sinh ^2r}-\frac{\lambda_d}{r^2}, 
 \end{equation}
where $\lambda_d=\frac{(d-1)(d-3)}{4}$.
We write $\LL_a=\LL_{V_a}$ and $\LL_{a,h}=\LL_{V_{a,h}}$ for the corresponding operators.

For initial data $(f,g)$, we write the solution of $(\partial_t^2-\Delta+V)u=0$ as
$$
S_V(t)(f,g)=
\cos \left(t \sqrt{\mathcal{L}_V}\right) f+\frac{\sin(t \sqrt{\mathcal{L}_V})}{\sqrt{\mathcal{L}_V}} g,$$
and the corresponding matrix operator as
$$\mathbf{S}_{V}(t)=\left[\begin{array}{ll}\cos t\sqrt{\mathcal{L}_V}  &  \mathcal L_V^{-\frac{1}{2}}\sin(t\sqrt{\mathcal L_V}) \\  -\mathcal L_V^{\frac{1}{2}}\sin(t\sqrt{\mathcal L_V})& \cos t\sqrt{\mathcal{L}_V} \end{array}\right]$$
when it is well defined. 
We write $S(t)$, $S_a(t)$, and $S_{a,h}(t)$ for the propagators corresponding to $V=0$, $V_a$, and $V_{a,h}$, respectively.

On any spacetime slab $I\times \mathbb{R}^d$, we use $\|u\|_{L_{t}^{q} L_{x}^{r}\left(I \times \RR^{d}\right)}$ 
to denote the spacetime norm
$$
\left(\int_{I}\left(\int_{\RR^{d}}|u(t, x)|^{ r} \ud x\right)^{\frac{q}{r}} \ud t\right)^{\frac{1}{q}},
$$
with the usual modifications if $q$ or $r$ equals infinity. When $q=r$, we use the abbreviation $L^q_{t,x}$.

We will write $\dot{\mathcal H}^{s}=\dot H^{s}\times\dot H^{s-1}$.

\subsection{Littlewood--Paley operators}
We use classical Littlewood--Paley projections associated with a smooth dyadic partition of unity~\cite{BCD}. Specifically, consider a smooth radial function $\phi\in C_0^\infty(\mathbb{R}^d)$ supported in $\{\xi\in\mathbb{R}^d:\frac{3}{4}\leq |\xi|\leq\frac83\}$
such that 
\[\sum_{j\in \mathbb{Z}} \phi(2^{-j}\xi)=1, \quad \forall \xi\not=0.\]
We define 
\[\widehat{P_j f}(\xi) =
\phi(\frac{\xi}{2^j})\hat{f}(\xi), \quad  j\in \mathbb{Z},\]
and $P_{\geq j}f= \sum_{k\geq j}P_kf$. We define $P_{>j}$, $P_{\leq j}$, and $P_{<j}$ similarly.  

These operators are bounded on $L_x^p$ for $1\leq p\leq\infty$ and on $\dot H_x^s$ for $s\in\RR$. They satisfy the following Bernstein inequalities.
\begin{lemma}[Bernstein's inequalities {\cite{Tao-book}}] Let $1 \le p \le q \le \infty$ and $s \ge 0$. Let $f: \RR^{d} \rightarrow \RR^{d}$. Then
	\begin{align}
	\left\|P_{\ge j} f\right\|_{L^{p}} &\lesssim 2^{-sj}\left\||\nabla|^{s} P_{\ge j} f\right\|_{L^{p}}, \\
	\left\|P_{j}|\nabla|^{\pm s} f\right\|_{L^{p}}& \simeq 2^{\pm sj}\left\|P_{j} f\right\|_{L^{p}}, 
 \\
  \left\|P_{\le j}|\nabla|^{s} f\right\|_{L^{p}}&\lesssim 2^{sj}\left\|P_{\le j} f\right\|_{L^{p}},\\ \left\|P_{j} f\right\|_{L^{q}} &\lesssim 2^{j(\frac{d}{p}-\frac{d}{q})}\left\|P_{j} f\right\|_{L^{p}},\\
	\left\|P_{\le j} f\right\|_{L^{q}} &\lesssim 2^{j(\frac{d}{p}-\frac{d}{q})}\left\|P_{\le j} f\right\|_{L^{p}}. 
	\end{align}
\end{lemma}

\subsection{Inequalities}  
We use the following radial Sobolev inequality.
\begin{lemma}[Radial Sobolev inequality {\cite{Visan}}]\label{thm-RadialSob}
Let $1\le p,q\le\infty$, $d\ge1$, and $0<s<d$. Let $p'$ and $q'$ denote the conjugate exponents of $p$ and $q$, respectively. Suppose that $\alpha,\beta\in\RR$ satisfy
	\begin{align}
	\alpha&>-\frac{d}{p^{\prime}},\\
	\beta&>-\frac{d}{q^{\prime}}, \\
	1 \le \frac{1}{p}+\frac{1}{q} &\le 1+s,
	\end{align}
	and the scaling condition
	\begin{equation}
	\alpha+\beta-d+s=-\frac{d}{p^{\prime}}-\frac{d}{q^{\prime}},
	\end{equation}
	with at most one of the equalities 
	$$
	p=1, \quad p=\infty, \quad q=1, \quad q=\infty, \quad \frac{1}{p}+\frac{1}{q}=1+s
	$$ holding.  Then every radial function $u:\RR^d\to\RR$ satisfies
\begin{equation}
     \left\||x|^{\beta} u\right\|_{L^{q'}\left(\RR^{d}\right)} \lesssim_{\alpha, \beta, q, p, s, d}\left\||x|^{-\alpha}|\nabla|^{s} u\right\|_{L^{p}\left(\RR^{d}\right)}. 
     \label{est:radialSob}
\end{equation}	
\end{lemma}
\begin{remark}
The endpoint $q=1$, $p=2$, $s=\tfrac12$ is excluded from the lemma. In this case the Strauss estimate~\cite{Strauss} gives, for every $d\ge2$ and $u\in H_{\mathrm{rad}}^1(\mathbb R^d)$,
\begin{equation}\label{Strauss inequality}
\sup _{x \in \mathbb{R}^d\backslash\{0\}}|x|^{\frac{d-1}{2}}|u(x)| \lesssim_{d}\|u\|_{L^2}^{\frac{1}{2}}\|\nabla u\|_{L^2}^{\frac{1}{2}}.
\end{equation}

\end{remark}

We need the following local version of Hardy's inequality. 
\begin{lemma}[{\cite{Miao}}]\label{local hardy inequality} Let $u \in \dot{H}^1\left(\mathbb{R}^d\right)$. Then for any $R>0$ and $b>-\frac{(d-2)^2}{4}$, we have
	\begin{equation}
	    \int_{|x|\le R}\left(|\nabla u(x)|^2+b \frac{|u(x)|^2}{|x|^2}\right) \ud x+\sigma_b \int_{|x|=R} \frac{|u(x)|^2}{R} \ud S(x) \geq 0, \label{est:local-hardy}
	\end{equation}
	where
	$$
	\sigma_b =\frac{d-2}{2}-\sqrt{\frac{(d-2)^2}{4}+b}.
	$$
\end{lemma}
\begin{corollary}\label{cor:a-control} Let $u \in \dot{H}^1\left(\mathbb{R}^d\right)$ and $a>-\frac{(d-2)^2}{4}$. Then for any $R>0$, we have
\begin{align}
   & \int_{|x|\le R} \left(|\nabla u(x)|^2 + a \frac{|u(x)|^2}{|x|^2}\right)\ud x+\frac{d-1}{2}\int_{|x|=R}\frac{|u(x)|^2}{R}\ud S \\
& \gtrsim \int_{|x|\le R}\left(|\nabla u(x)|^2 +\frac{|u(x)|^2}{|x|^2}\right)\ud x.
\end{align}\end{corollary}

\begin{proof} For $a>0$, the estimate follows directly. It remains to consider $a\leq0$.
	Using the notation from Lemma~\ref{local hardy inequality}, 
 set $b(\epsilon_0)=- \frac{(d-2)^2}{4}+\epsilon_{0}$,
 where $0<\epsilon_{0}<\frac{(d-2)^2}{4}$ will be chosen below.  Multiplying both sides of \eqref{est:local-hardy} by the positive constant $\frac{a-\epsilon_0}{b(\epsilon_0)}$ gives 
 $$
	\int_{|x|\leq R}\left(\frac{a-\epsilon_0}{b(\epsilon_0)}|\nabla u(x)|^2+(a-\epsilon_0)\frac{|u(x)|^2}{|x|^2}\right)\ud x +\frac{a-\epsilon_0}{b(\epsilon_0)}\sigma_{b(\epsilon_0)} \int_{|x|=R} \frac{|u(x)|^2}{R}\ud S\geq 0,
	$$
which implies
 \begin{align*}
 & \int_{|x|\leq R}\left(|\nabla u(x)|^2+a \frac{|u(x)|^2}{|x|^2}\right)\ud x +\frac{d-1}{2} \int_{|x|=R} \frac{|u(x)|^2}{R}\ud S
 \\
 &\geq \int_{|x|\leq R}\left((1-\frac{a-\epsilon_0}{b(\epsilon_0)})|\nabla u(x)|^2+ \epsilon_0 \frac{|u(x)|^2}{|x|^2}\right)\ud x \\
 &+(\frac{d-1}{2}-\frac{a-\epsilon_0}{b(\epsilon_0)}\sigma_{b(\epsilon_0)}) \int_{|x|=R} \frac{|u(x)|^2}{R}\ud S.
 \end{align*}
The proof is complete once we choose
$\epsilon_0$ sufficiently small that
\[ 1-\frac{a-\epsilon_0}{b(\epsilon_0)}>\epsilon_0, \quad  \quad \frac{d-1}{2}-\frac{a-\epsilon_0}{b(\epsilon_0)}\sigma_{b(\epsilon_0)}>\epsilon_0.\]
	\end{proof}
We also use the following elementary estimates.
\begin{lemma}\label{calculus estimate}
Let $f(u)=|u|^{p-1}u$. Then the following estimates hold.
	\begin{itemize}
		\item For $1< p< 2$, 
		\begin{align}
	f(v+w)-f(v)-f(w) = O(\inf\left\lbrace |v|^{p-1}|w|, |v||w|^{p-1}\right\rbrace ). \label{calculus-p-small}
		\end{align}
		\item For $p\geq 2$, 
		\begin{align}
		f(v+w)-f(v)-f(w)=O(|v|^{p-1}|w|+|v||w|^{p-1}). \label{calculus-p-large1}
		\end{align}
	\end{itemize}
	\end{lemma}
\begin{proof}
		Note that 
		\begin{equation}
		   \big||x|^{s}-|y|^{s}\big| \le 2^{1-s} |x-y|^s,\quad 0\le s \le 1. \label{Calculus-id}
		\end{equation} 
For $p\geq2$, direct computation gives
	\begin{align}
	    & |v+w|^{p-1}(v+w)-|v|^{p-1} v-|w|^{p-1} w \notag \\&= p w \int_0^1 (|v+\tau w|^{p-1} -|\tau w|^{p-1})\ud \tau \label{calculus-id2} \\
        &= p(p-1) wv \int_0^1 \int_0^1 |s v+\tau w|^{p-3}(s v+\tau w)  \ud s\ud \tau,
	\end{align}
    which gives \eqref{calculus-p-large1}.

The identity \eqref{calculus-id2} also holds for $1<p<2$. Applying \eqref{Calculus-id} to its integrand gives
\[|v+w|^{p-1}(v+w)-|v|^{p-1} v-|w|^{p-1} w =O(|w||v|^{p-1}).\]
Switching the roles of $v$ and $w$, we obtain \eqref{calculus-p-small}.
\end{proof}

\section{Distorted Hankel transform and heat kernel estimates}\label{sec:Strichartz}
Throughout this paper, we consider time-independent potentials that satisfy the following assumptions.
\begin{itemize}
\item[(A1)] $V$ is radial, $V(x)=V(|x|)$, and $V\in C^1( \mathbb{R}^d\backslash\{0\})$.
\item[(A2)]  There exist $\theta>0$ and $\lambda_1, \lambda_2 \in\left [-\lambda_d, \infty\right)$ such that 	
\begin{equation}
    \lim _{r \rightarrow 0} r^{-\theta}\left|r^2 V(r)-\lambda_1\right|=0, \quad \lim _{r \rightarrow \infty} r^\theta\left|r^2 V(r)-\lambda_2\right|=0. \label{Assumption-A2}
\end{equation}

\item[(A3)] For every $r>0$, we have
\begin{equation}
    \lambda_d -\frac{1}{2} r^3 V'(r)\geq 0. 
\end{equation}
\item[(A4)] There exists $\delta>0$ such that, for all $u\in \dot{H}^1$, we have 
	\begin{equation}
	    \int_{\mathbb{R}^d}\left(  |\nabla u|^2+ Vu^2 \right) \ud x \geq \delta \int_{\mathbb{R}^d} |\nabla u|^2\ud x.
 	\end{equation}	
\item[(A5)] There exists $\delta>0$ such that, for all $u\in \dot{H}^1$ and $R>0$, we have 
	\begin{align}
	 &  \int_{|x|\leq R}\left(|\nabla u|^2-u^2(V+|x|V')\right)\ud x +\int_{|x|=R}\frac{d-1}{2R}u^2\ud S(x) \notag 
     \\
     &\geq \delta \int_{|x|\leq R}\left( |\nabla u|^2+\frac{|u|^2}{|x|^2}\right) \ud x.  
	\end{align}

\end{itemize}	  

Some of our results hold for a wider range of parameters in (A2).
For those results we use the following alternative assumption.
\begin{itemize}
\item[(H2)] Equation~\eqref{Assumption-A2} holds for some $\theta>0$ and
 $\lambda_1, \lambda_2 \in\left (-\frac{(d-2)^2}{4}, \infty\right)$.
\end{itemize}

Consider the linear wave equation with radial initial data
\begin{equation}\label{eq:waveV}
\left\{\begin{aligned}
u_{tt}-\Delta u+V(x)u &=0, \quad  (t,x)\in \RR  \times \RR^d,\\ 
(u,u_t)|_{t=0} &=(u_0, u_1).\end{aligned}
\right.
\end{equation}
\subsection{Distorted Hankel transform}\label{subsec:hankel}
We denote by $\mathcal{L}_{V}$ the Friedrichs extension of $-\Delta+V$, which is self-adjoint and positive
under our assumptions. 

When restricted to radial functions, $\mathcal{L}_{V}$ can be represented as
\[ \mathcal{L}_{V}=-\left(\partial_r^2+\frac{d-1}{r} \partial_r\right)+\frac{\lambda_{1}}{r^2}+V-\frac{\lambda_{1}}{r^2}:=-\partial_r^2-\frac{d-1}{r} \partial_r+\frac{\lambda_{1}}{r^2} +\tilde{V}(r) ,
\]
with $\tilde{V}(r)=V-\frac{\lambda_1}{r^2}$.  Here $\lambda_1$ is the constant in \eqref{Assumption-A2}.

Consider the eigenvalue problem for $\mathcal{L}_V$,
\begin{equation}
   \mathcal{L}_V u = \rho^2 u, \quad \rho > 0.  \label{eq:eigenproblem}
\end{equation}
Let $u_\rho(r)$ be a radial solution. Set $\lambda=\rho r$ and $u_\rho(r)=\lambda^{-\frac{d-2}{2}}g(\lambda)$. Then $g$ satisfies
\begin{equation}\label{eq:eigen-g}
g^{\prime \prime}(\lambda)+\frac{1}{\lambda} g^{\prime}(\lambda)+\left(1-\frac{\lambda_{1}+(\frac{d-2}{2})^2}{\lambda^2}-\rho^{-2}\tilde{V}(\frac{\lambda}{\rho})\right) g(\lambda)=0.
\end{equation}
Define
\begin{equation}\label{def:nu0-nuinf}
\nu_0=\sqrt{\lambda_1+\left(\frac{d-2}{2}\right)^2},
\quad
\nu_\infty=\sqrt{\lambda_2+\left(\frac{d-2}{2}\right)^2},
\quad
\nu_*=\min\{\nu_0,\nu_\infty\}.
\end{equation}
If $V$ is exactly the inverse-square potential ($\tilde V=0$), then the Bessel function $J_{{\nu_0}}(\lambda)$ solves \eqref{eq:eigen-g}, and the corresponding solution to \eqref{eq:eigenproblem} is
\[u_\rho(r)=(r\rho)^{-\frac{d-2}{2}}J_{{\nu_0}}(r\rho).\]

 For general $V$, we construct eigenfunctions of $\mathcal{L}_{V}$ with prescribed asymptotics at both endpoints.  
\begin{lemma}\label{lem:new eigen esti}
Assume that $V$ satisfies (A1), (H2), and (A4), and set $
 \alpha=\min\{2,\theta\}$. Here $\theta$ is the parameter in \eqref{Assumption-A2}.

For every $\rho>0$, there exists a real solution $ f(r,\rho)$ of
	$$
	\mathcal{L}_{V} f(\cdot, \rho)=\rho^2 f(\cdot, \rho).
	$$
The function \((r,\rho)\mapsto f(r,\rho)\) belongs to \(C^3((0,\infty)^2)\).
There are
$R_\infty(\rho)>0$, and $\phi_\infty(\rho)\in\mathbb R$
such that, as $r\to0^+$,
\begin{align}
  f(r,\rho)
 &=
 (r\rho)^{-\frac{d-2}{2}}J_{\nu_0}(r\rho)
   +O_\rho\bigl((r\rho)^{\nu_0-\frac{d-2}{2}+\alpha}\bigr),
 \label{eq:f-asymptotic-zero}\\
 \partial_r f(r,\rho)
 &=\rho 
 \left[
 (r\rho)^{-\frac{d-2}{2}}J_{\nu_0}'(r\rho)
 -\frac{d-2}{2}(r\rho)^{-\frac d2}J_{\nu_0}(r\rho)
 \right]\notag\\
 &\quad
 +O_\rho\bigl((r\rho)^{\nu_0-\frac{d-2}{2}+\alpha-1}\bigr),
 \label{eq:df-asymptotic-zero}
\end{align}
and as $r\to+\infty$,
\begin{align}
 f(r,\rho)
 &=R_\infty(\rho)(r\rho)^{-\frac{d-1}{2}}
 \cos\left(r\rho-\frac{\pi\nu_0}{2}-\frac{\pi}{4}
 -\phi_\infty(\rho)\right)
 +O_\rho\bigl((r\rho)^{-\frac{d+1}{2}}\bigr),
 \label{eq:f-asymptotic-infinity}\\
 \partial_r f(r,\rho)
 &=-\rho R_\infty(\rho)(r\rho)^{-\frac{d-1}{2}}
 \sin\left(r\rho-\frac{\pi\nu_0}{2}-\frac{\pi}{4}
 -\phi_\infty(\rho)\right)
 +O_\rho\bigl((r\rho)^{-\frac{d+1}{2}}\bigr).
 \label{eq:df-asymptotic-infinity}
\end{align}
The implicit constants are locally uniform in $\rho\in(0,\infty)$.
\end{lemma}

\begin{proof}
 Set $\lambda=r\rho$ and
write
$
f(r,\rho)=\lambda^{-\frac{d-2}{2}}g(\lambda).
$
Then $g$ solves
\begin{equation}\label{eq:perturbed-Bessel}
g''+\frac{1}{\lambda}g'
+\left(1-\frac{\nu_0^2}{\lambda^2}\right)g
=\tilde V_\rho(\lambda)g,
\qquad
\tilde V_\rho(\lambda)=\rho^{-2}\tilde V(\rho^{-1}\lambda),
\end{equation}
where $\tilde V(r)=V(r)-\lambda_1r^{-2}$. Let $J_{\nu_0}$ and $Y_{\nu_0}$ be the Bessel functions of the first and second kinds, respectively. The Green kernel for the unperturbed Bessel equation is
\[
K(\lambda,s)=\frac{\pi s}{2}
\bigl(
Y_{\nu_0}(\lambda)J_{\nu_0}(s)-J_{\nu_0}(\lambda)Y_{\nu_0}(s)\bigr),
\qquad 0<s\le \lambda.
\]
We construct the regular solution $g$
by solving the Volterra equation
\begin{equation}\label{eq:Volterra}
g(\lambda)=J_{\nu_0}(\lambda)
+\int_0^\lambda K(\lambda,s)\tilde V_\rho(s)g(s)\ud s.
\end{equation}
Define the space
\[
X_{\nu_0}
=\left\{
 g\in C\bigl((0,R]\bigr):
 \sup_{0<\lambda\le R}\lambda^{-\nu_0}|g(\lambda)|<\infty
\right\}
\]
and the operator
$$(\mathcal{T}g)(\lambda):=J_{\nu_0}(\lambda)+\int_0^\lambda K(\lambda,s)\widetilde{V}_\rho(s)g(s)\ud s.$$
Using $J_{\nu_0}(\lambda)=O(\lambda^{\nu_0})$ and $Y_{\nu_0}(\lambda)=O(\lambda^{-\nu_0})$ near $0$, together with $\tilde V_\rho(\lambda)=O_\rho(\lambda^{-2+\theta})$, we obtain
$$\| \mathcal{T} g - J_{\nu_0} \|_{X_{\nu_0}} \lesssim R^\theta \| g \|_{X_{\nu_0}}.$$
Similarly, for $g_1, g_2 \in X_{\nu_0}$,
$$
\| \mathcal{T} g_1 - \mathcal{T} g_2 \|_{X_{\nu_0}} \lesssim R^\theta \| g_1 - g_2 \|_{X_{\nu_0}}.$$
Take $R>0$ sufficiently small that $\mathcal{T}$ is a contraction. Then there exists a unique
$g \in X_{\nu_0}$
satisfying the Volterra equation and 
\begin{equation}\label{eq:g_at_zero}
g(\lambda)=J_{\nu_0}(\lambda)
+O_\rho(\lambda^{\nu_0+\alpha}),
\qquad \lambda\to0^+.
\end{equation}
Differentiating the Volterra equation \eqref{eq:Volterra} with
respect to $\lambda$ gives
\begin{equation}\label{eq:g_derivative}
g^{\prime}(\lambda)=J_{\nu_0}'(\lambda)
+O_\rho(\lambda^{\nu_0+\alpha-1}),
\qquad\lambda\to0^+.
\end{equation}

To extend the solution to $+\infty$, we
define $E(\lambda)=g^{\prime}(\lambda)^2+g(\lambda)^2$.  Using \eqref{eq:perturbed-Bessel}, we obtain 
\begin{align*}
 E^{\prime}(\lambda)
 =-\frac{2}{\lambda}g^{\prime}(\lambda)^2
 +2\left(\frac{\nu_0^2}{\lambda^2}
 +\widetilde{V}_\rho(\lambda)\right)g(\lambda)g^{\prime}(\lambda)
 \le
 \left|\frac{\nu_0^2}{\lambda^2}
 +\widetilde{V}_\rho(\lambda)\right|E(\lambda).
\end{align*}
Assumption (H2) gives $|\widetilde V_\rho(\lambda)|\lesssim_\rho\lambda^{-2}$ for large $\lambda$.
Then Gronwall's inequality gives
$
 \sup_{\lambda\ge R}E(\lambda)\lesssim_{\rho,R} E(R)<\infty.
$
This prevents finite-time blow-up, so standard ODE
continuation extends the solution to all $\lambda>0$.

To determine the asymptotics as $\lambda\to+\infty$, we
rewrite \eqref{eq:Volterra} as
\[
g(\lambda) = A(\lambda) J_{\nu_0}(\lambda) + B(\lambda) Y_{\nu_0}(\lambda),
\]
where
\[
A(\lambda) =1- \frac{\pi}{2} \int_0^\lambda s Y_{\nu_0}(s) \widetilde{V}_\rho(s) g(s)\ud s,
\]
and
\[
B(\lambda) = \frac{\pi}{2} \int_0^\lambda s J_{\nu_0}(s) \widetilde{V}_\rho(s) g(s)\ud s.
\]
Since $g$ is bounded,
$J_{\nu_0}(\lambda)$ and $Y_{\nu_0}(\lambda)$ are both $O(\lambda^{-\frac{1}{2}})$, and
$\widetilde V_\rho(\lambda)=O_\rho(\lambda^{-2})$,
the coefficient integrals converge, so we have $g(\lambda)=O_\rho(\lambda^{-\frac{1}{2}})$ as $\lambda\rightarrow +\infty$.  Substitution of this
improved bound gives
\[
s J_{\nu_0}(s) \widetilde{V}_\rho(s) g(s) = O_\rho(s^{-2}),\quad 
s Y_{\nu_0}(s) \widetilde{V}_\rho(s) g(s) = O_\rho(s^{-2}).
\]
In particular, the limits
\[
A_\infty := \lim_{\lambda \to \infty} A(\lambda), \qquad
B_\infty := \lim_{\lambda \to \infty} B(\lambda)
\]
exist. Moreover,
\[
A(\lambda) - A_\infty = O(\lambda^{-1}), \qquad
B(\lambda) - B_\infty = O(\lambda^{-1}).
\]
It follows that
\[
g(\lambda) = A_\infty J_{\nu_0}(\lambda) + B_\infty Y_{\nu_0}(\lambda) + O(\lambda^{-3/2}).
\]
Differentiation gives
\[
A'(\lambda) = - \frac{\pi}{2} \lambda Y_{\nu_0}(\lambda) \widetilde{V}_\rho(\lambda) g(\lambda),\quad 
B'(\lambda) = \frac{\pi}{2} \lambda J_{\nu_0}(\lambda) \widetilde{V}_\rho(\lambda) g(\lambda).
\]
This gives 
$
A'(\lambda) J_{\nu_0}(\lambda) + B'(\lambda) Y_{\nu_0}(\lambda) = 0,
$
and hence
\[
g'(\lambda) = A(\lambda) J_{\nu_0}'(\lambda) + B(\lambda) Y_{\nu_0}'(\lambda).
\]
Using
$
J_{\nu_0}'(\lambda)=O(\lambda^{-\frac{1}{2}}),\quad Y_{\nu_0}'(\lambda)=O(\lambda^{-\frac{1}{2}}),
$
we obtain
\[
g'(\lambda) = A_\infty J_{\nu_0}'(\lambda) + B_\infty Y_{\nu_0}'(\lambda) + O(\lambda^{-3/2}).
\]
With
$\phi_{\nu_0}(\lambda)=\lambda-\frac{\pi\nu_0}{2}-\frac{\pi}{4}$, the Bessel asymptotics give 
\begin{equation}
    g(\lambda) = \left( \frac{2}{\pi \lambda} \right)^{\frac{1}{2}}
\bigl[ A_\infty \cos \phi_{\nu_0}(\lambda) + B_\infty \sin \phi_{\nu_0}(\lambda) \bigr]
+ O(\lambda^{-3/2}), \label{eq:g-asym1}
\end{equation}
and
\begin{equation}
    g'(\lambda) = \left( \frac{2}{\pi \lambda} \right)^{\frac{1}{2}}
\bigl[ -A_\infty \sin \phi_{\nu_0}(\lambda) + B_\infty \cos \phi_{\nu_0}(\lambda) \bigr]
+ O(\lambda^{-3/2}). \label{eq:g-asym2}
\end{equation}
By taking $R_\infty(\rho)= \sqrt{2(A_\infty(\rho)^2+B_\infty(\rho)^2)/\pi}$, and natural choice for $\phi_\infty(\rho)$,  we get the expansions for $f$ and its derivative at $0$ and infinity from \eqref{eq:g_at_zero}  \eqref{eq:g_derivative} and \eqref{eq:g-asym1}\eqref{eq:g-asym2}.

\end{proof}

\begin{remark*}[Spectral normalization]
For the distorted Hankel transform below, we use the   normalized eigenfunction. Let $R_\infty(\rho)$ be its amplitude in \eqref{eq:f-asymptotic-infinity}. We set
\begin{equation}
\tilde f(r,\rho)
:=\sqrt{\frac{2}{\pi}}\frac{f(r,\rho)}{R_\infty(\rho)}. \label{def:f-renormal}  
 \end{equation}
 
 From now on, $\tilde f$ denotes this normalized eigenfunction. 
\end{remark*}

\begin{corollary}\label{coro_hankel}
 Define the distorted Hankel transform
\begin{equation} \label{def:distorted-Hankel}
  \left(\mathcal H^V\varphi\right)(\rho)
=\int_0^\infty \tilde f(r,\rho)\varphi(r)r^{d-1}\ud r.  
\end{equation}
Then $\mathcal H^V$ is unitary from
$L^2((0,\infty),r^{d-1}\ud r)$ onto
$L^2((0,\infty),\rho^{d-1}\ud\rho)$, with inverse
\[
\left((\mathcal H^V)^{-1}\psi\right)(r)
=\int_0^\infty \tilde f(r,\rho)\psi(\rho)\rho^{d-1}\ud\rho.
\]
For $\varphi$ in the domain of $\mathcal L_V$, we have 
\begin{itemize}
	\item
$(\mathcal H^V)^{-1}=(\mathcal H^V)^*,$ 
\item 
$\|\mathcal H^V\varphi\|_{L^2_\rho(\rho^{d-1}\ud\rho)}
=\|\varphi\|_{L^2_r(r^{d-1}\ud r)},$
\item 
$
\mathcal H^V(\mathcal L_V\varphi)(\rho)
=\rho^2\mathcal H^V\varphi(\rho).
$
\end{itemize}

\end{corollary}
\begin{proof}
For $\rho,\sigma>0$, set
$\tilde{f}_\rho(r)=\tilde f(r,\rho)$ and $\tilde{f}_\sigma(r)=\tilde f(r,\sigma)$.
They satisfy
\[
-\tilde{f}_\rho''-\frac{d-1}{r}\tilde{f}_\rho'+V(r)\tilde{f}_\rho=\rho^2\tilde{f}_\rho,
\qquad
-\tilde{f}_\sigma''-\frac{d-1}{r}\tilde{f}_\sigma'+V(r)\tilde{f}_\sigma=\sigma^2\tilde{f}_\sigma.
\]
Multiplying crosswise and subtracting gives the Lagrange identity
\begin{equation}\label{eq:perturbed-lagrange-identity}
\frac{\ud}{\ud r}\left[
r^{d-1}\bigl(\tilde{f}_\rho \tilde{f}_\sigma'-\tilde{f}_\sigma \tilde{f}_\rho'\bigr)
\right]
=(\rho^2-\sigma^2)r^{d-1}\tilde{f}_\rho \tilde{f}_\sigma.
\end{equation}
By \eqref{eq:f-asymptotic-zero}--\eqref{eq:df-asymptotic-zero},
the boundary term in \eqref{eq:perturbed-lagrange-identity} vanishes at
$r=0$.  The asymptotics
\eqref{eq:f-asymptotic-infinity}--\eqref{eq:df-asymptotic-infinity}
give the following identity in the sense of distributions: 
\begin{equation}\label{eq:orth_f}
\int_0^\infty \tilde f(r,\rho)\tilde f(r,\sigma)r^{d-1}\ud r
=\frac{\delta(\rho-\sigma)}{\rho^{d-1}}.
\end{equation}
The potential term cancels in
\eqref{eq:perturbed-lagrange-identity}. Finally, after the unitary conjugation
$h(r)\mapsto r^{(d-1)/2}h(r)$, the radial operator becomes the
half-line Sturm--Liouville operator
\[
-\partial_r^2+V(r)+\frac{(d-1)(d-3)}{4r^2}
\]
with the Friedrichs boundary condition at zero.  The spectral theorem
for this operator gives completeness of the normalized family
$\{\tilde f(\cdot,\rho)\}_{\rho>0}$.  Together with
\eqref{eq:orth_f}, this yields the inversion and Plancherel formulas.
The last identity follows directly from the eigenvalue
equation.
\end{proof}

\subsection{Heat kernel estimate}

We use the notation
\begin{equation}
    \sigma(\lambda):=\frac{d-2}{2}-\sqrt{\frac{(d-2)^2}{4}+\lambda},
\end{equation}
\begin{equation}
    A \vee B:=\max \{A, B\}, \quad A \wedge B:=\min \{A, B\}.
\end{equation}
We first give the properties of the positive solution of $\mathcal L_VU=0$
which will be used in the heat kernel estimate and in Claim~\ref{claim_hankel}.

\begin{lemma}[Positive harmonic function]\label{lem:positive-U}
Let $d\ge3$ and suppose that $V$ satisfies (A1), (H2), and (A4).
There is a unique positive radial solution $U$ of $\mathcal L_VU=0$
which is regular at the origin and satisfies $U(1)=1$. Moreover,
\begin{equation}\label{ASU}
U(r)\simeq
\begin{cases}
r^{\nu_0-\frac{d-2}{2}},&0<r\le1,\\
r^{\nu_\infty-\frac{d-2}{2}},&r\ge1,
\end{cases}
\qquad r|U'(r)|\lesssim U(r).
\end{equation}
In particular, $U(r)\simeq U(R)$ whenever $r\simeq R$, and
\begin{equation}\label{eq:U-ratio}
\frac{U(r)}{U(R)}
\lesssim\left(\frac rR\right)^{\nu_*-\frac{d-2}{2}},
\qquad 0<r\le R 
\end{equation}
with $\nu_*$ defined in \eqref{def:nu0-nuinf}.
For $P(r)=r^{d-1}U(r)^2$, we have
\begin{equation}\label{est:P}
\int_0^r P(s)\ud s\lesssim rP(r).
\end{equation}
\end{lemma}

\begin{proof}
By (A4) and the Sobolev inequality, $\mathcal L_V$ is subcritical.
The existence and uniqueness of $U$ and the two-sided bounds in \eqref{ASU} follow from \cite[Theorem~1.1]{Kazuhiro}.

These bounds give $U(r)\simeq U(R)$ for $r\simeq R$ and imply
\eqref{eq:U-ratio} directly when $r\le R\le1$ or $1\le r\le R$.
For $r\le1\le R$, multiply the bounds for $U(r)/U(1)$ and $U(1)/U(R)$
to obtain \eqref{eq:U-ratio}.

Since $|V(s)|\lesssim s^{-2}$, the interior gradient estimate for
$\Delta U=VU$ on the annulus $r/2<|x|<2r$ gives
\[
r|U'(r)|\lesssim\sup_{r/2<s<2r}U(s)\lesssim U(r).
\]
Finally, by \eqref{eq:U-ratio},
\[
\frac{1}{P(r)}\int_0^r P(s)\ud s
=\int_0^r\left(\frac sr\right)^{d-1}
\left(\frac{U(s)}{U(r)}\right)^2\ud s
\lesssim\int_0^r\left(\frac sr\right)^{1+2\nu_*}\ud s
\lesssim r.
\]
This proves the first estimate in \eqref{est:P}. Integrating the last
inequality from $0$ to $r$ gives the second.
\end{proof}

The asymptotics in Lemma~\ref{lem:new eigen esti} hold for each fixed
$\rho>0$.  Now we use the positive harmonic function $U$ to give a uniform estimate. 
\begin{lemma}[Uniform eigenfunction estimates]\label{lem:uniform-eigenfunction}
Let $V$ and $U$ be as in Lemma~\ref{lem:positive-U}.
Uniformly for $r,\rho>0$, we have
\begin{align}
|\tilde f(r,\rho)|+r|\partial_r\tilde f(r,\rho)|
&\lesssim\frac{U(r)}{U(\rho^{-1})},
&&r\rho \lesssim 1,\label{eq:f-uniform-bounds}\\
|\tilde f(r,\rho)|+\rho^{-1}|\partial_r\tilde f(r,\rho)|
&\lesssim(r\rho)^{-\frac{d-1}{2}},
&&r\rho\gtrsim 1.\label{eq:f-uniform-large}
\end{align}
\end{lemma}

\begin{proof}
 For $r\rho \gtrsim 1$, to obtain bounds independent of $\rho$, set
\[
h(r,\rho)=(r\rho)^{\frac{d-1}{2}}\tilde f(r,\rho),
\qquad Q(r)=V(r)+\frac{(d-1)(d-3)}{4r^2}.
\]
The eigenvalue equation gives
\begin{equation}\label{eq:h}
-h_{rr}+Qh=\rho^2h,\qquad |Q(r)|\lesssim r^{-2}.
\end{equation}
By \eqref{eq:f-asymptotic-infinity}--\eqref{eq:df-asymptotic-infinity}
and the normalization of $\tilde f$ \eqref{def:f-renormal},
\begin{equation}\label{eq:energy-lim}
E(r,\rho):=|h(r,\rho)|^2+\rho^{-2}|h_r(r,\rho)|^2
\longrightarrow\frac2\pi\qquad(r\to\infty).
\end{equation}
Since $|\partial_rE|=2\rho^{-2}|Qhh_r|\le \rho^{-1}|Q|E$,
integration from $r$ to infinity yields
\[
E(r,\rho)\le\frac2\pi
\exp\left(\frac1\rho\int_r^\infty |Q(s)|\ud s\right)
\le\frac2\pi e^{C/(r\rho)}\lesssim 1.
\]
\noindent
For $r\rho\lesssim 1$, set $w(r,\rho)=\tilde f(r,\rho)/U(r)$.
With $P$ as in Lemma~\ref{lem:positive-U}, we have
\[
(Pw')'
=-\rho^2Pw.
\]
By \eqref{eq:f-asymptotic-zero}--\eqref{eq:df-asymptotic-zero}
and \eqref{ASU}, $w$ is bounded near zero for each $\rho>0$, and
$Pw'=O_\rho(r^{2\nu_0})\to0$ as $r\to0$. Thus \eqref{est:P} gives
\begin{equation}\label{eq:U-quotient-derivative}
|w'(r,\rho)|
=\frac{\rho^2}{P(r)}
\left|\int_0^rP(s)w(s,\rho)\ud s\right|
\lesssim \rho^2 r\sup_{0<s\le r}|w(s,\rho)|.
\end{equation}
 Integrating from $r$ to $c/\rho$, we obtain
\[
\sup_{0<r\le c/\rho}|w(r,\rho)|
\lesssim |w(c/\rho,\rho)|+c^2\sup_{0<r\le c/\rho}|w(r,\rho)|.
\]
Choose $c$ independently of $\rho$ so that $c$ small enough to allow the absorption.
By \eqref{eq:f-uniform-large} and \eqref{ASU},
\[
\sup_{0<r\le c/\rho}|w(r,\rho)|
\lesssim\frac{|\tilde f(c/\rho,\rho)|}{U(c/\rho)}
\lesssim_c \frac1{U(\rho^{-1})}.
\]
Using $\tilde f=Uw$, \eqref{eq:U-quotient-derivative} and
$r|U'(r)|\lesssim U(r)$ gives \eqref{eq:f-uniform-bounds} for $r\le c/\rho$.
For $ r\rho\sim 1$, we have $U(r)\sim U(\rho^{-1})$.
\end{proof}

Recall that the heat kernel, denoted by $e^{-t\LL_V}(x,y)$, is the fundamental solution of 
\[\partial_t u=-\mathcal{L}_V u,\quad (t,x)\in  (0,\infty)\times \mathbb{R}^d.\]
We use the following heat kernel estimate to compare Sobolev norms.
\begin{lemma}[Heat kernel estimate]\label{le:heat kernel} Let $d\geq 3$. Suppose that $V$ satisfies (A1), (A2), and (A4), and set $\sigma=\sigma(\lambda_{1})\vee\sigma(\lambda_{2})$. There exist positive constants $C_*,c_*$ such that, for all $t>0$ and $x,y\in\mathbb{R}^d\backslash\{0\}$,
\begin{align}
 e^{-t\mathcal{L}_V}(x,y) 
 \leq C_* \left(1\vee \frac{\sqrt{t}}{|x|}\right)^{\sigma}\left(1\vee \frac{\sqrt{t}}{|y|}\right)^{\sigma} t^{-\frac{d}{2}}e^{-\frac{|x-y|^2}{c_*t}}. \label{HK-estimate}
\end{align}

In particular, the estimate applies in the following two cases.
\begin{enumerate}
	\item For $V=V_a$ with $a\geq -\frac{(d-2)^2}{4}$, take $\sigma=\sigma(a)$.

\item For $V=V_{a,h}$ with $a>-\frac{(d-2)^2}{4}$, take $\sigma=\sigma(a)\vee\sigma(-\lambda_d)$.
\end{enumerate}
\end{lemma}
\begin{proof}
For $V=V_a$, including $a=-\frac{(d-2)^2}{4}$, the estimate follows
from \cite[Theorem~2.1]{Visan-1}. For $V=V_{a,h}$ with
$a>-\frac{(d-2)^2}{4}$, (H2) holds with $\lambda_1=a$ and
$\lambda_2=-\lambda_d$. Moreover,
$r^2V_{a,h}(r)\ge\min\{a,-\lambda_d\}>-\frac{(d-2)^2}{4}$,
so Hardy's inequality gives (A4).

In both the general case and the case $V=V_{a,h}$, let $U$ be as in
Lemma~\ref{lem:positive-U}. By \cite[Theorem~1.3]{Kazuhiro},
\begin{equation}\label{heat kernel-upper bound}
e^{-t\LL_V}(x,y)\le C t^{-\frac d2}
\frac{U(|x|\wedge\sqrt t)U(|y|\wedge\sqrt t)}{U(\sqrt t)^2}
\exp\left(-\frac{|x-y|^2}{Ct}\right).
\end{equation}
Since $\sigma=\frac{d-2}{2}-\nu_*$, \eqref{eq:U-ratio} gives
\[
\frac{U(|x|\wedge\sqrt t)}{U(\sqrt t)}
\lesssim\left(\frac{|x|\wedge\sqrt t}{\sqrt t}\right)^{-\sigma}
=\left(1\vee\frac{\sqrt t}{|x|}\right)^\sigma.
\]
Applying the same estimate to $y$ proves \eqref{HK-estimate}.
\end{proof}


We can now derive the basic properties of \(\LL_V\). The proofs are  identical to those for the inverse-square potential in \cite{Visan-1}, using the heat-kernel bound from Lemma~\ref{le:heat kernel}. We note that only the upper bounds are needed. Hence we omit the proofs and only state the results.

\begin{lemma}[Riesz kernels] Let $d\geq 3$ and suppose $0<s<d$ and $d-s-2\sigma>0$. Then the Riesz kernel
\[\mathcal{L}_{V}^{-\frac{s}{2}}(x,y):= \frac{1}{\Gamma(s/2)}\int_0^\infty e^{-t\mathcal{L}_{V}}(x,y)t^{\frac{s}{2}}\frac{\ud t}{t}\]
satisfies the upper bound
\begin{align}\label{esti:upper bound}
   \mathcal{L}_{V}^{-\frac{s}{2}}(x, y) \lesssim|x-y|^{s-d}\left(\frac{|x|}{|x-y|} \wedge \frac{|y|}{|x-y|} \wedge 1\right)^{- \sigma}.
\end{align}

\end{lemma}

\begin{lemma}[Equivalence of Sobolev norms]\label{lem:eqvnorm} Let $V$ be as in Lemma~\ref{le:heat kernel}. Suppose $d \geq 3$ and $0<s<2$. If $1<p<\infty$ satisfies $$\frac{s+\sigma}{d}<\frac{1}{p}<\min \left\{1, \frac{d-\sigma}{d}\right\},$$ then for all $ f \in C_c^{\infty}\left(\mathbb{R}^d\right)$ we have
	$$
	\left\|(-\Delta)^{\frac{s}{2}} f\right\|_{L^p} \lesssim_{d, p, s}\left\|\mathcal{L}_{V}^{\frac{s}{2}} f\right\|_{L^p}.
	$$
If $$\max \left\{\frac{s}{d},\frac{\sigma}{d}\right\}<\frac{1}{p}<\min \left\{1, \frac{d-\sigma}{d}\right\},$$
then for all $ f \in C_c^{\infty}\left(\mathbb{R}^d\right)$ we have
$$\left\|\mathcal{L}_{V}^{\frac{s}{2}} f\right\|_{L^p}
 \lesssim_{d, p, s} \left\|(-\Delta)^{\frac{s}{2}} f\right\|_{L^p}.
$$
\end{lemma}

\section{Strichartz estimates and a virial identity}\label{sec:Virial}
We consider radial solutions of the nonlinear wave equation with a radial potential $V(x)=V(|x|)$,
\begin{equation}\label{equ-V-Morawetz}
u_{tt}-\Delta u+Vu+F=0.
\end{equation}	
Following~\cite{Miao}, we define the Morawetz potential by
\begin{align}\label{definition-morawetz}
M_R(t)&=\frac{1}{R} \int_{|x|\le R} u_t \Big( x\cdot \nabla u + \frac{d-1}{2} u\Big) \ud x + \int_{|x|\ge R} u_t \Big(\frac{x}{|x|} \cdot\nabla u +  \frac{d-1}{2}\frac{u}{|x|}\Big) \ud x
\\&\nonumber := M_R^{(1)}(t)+M_R^{(2)}(t).
\end{align}
Differentiating the two terms gives
\begin{align}
\frac{\ud}{\ud t}M_R^{(1)}(t)&=-\frac{1}{R}\int_{|x|\leq R}\left(\frac{1}{2}u_t^2+\frac{1}{2}|\nabla u|^2 \right)\ud x\\
&+\frac{1}{R}\int_{|x|\leq R}\frac{u^2}{2}\left(V+|x|V'\right)\ud x
\\
&+\frac{1}{2}\int_{|x|=R}\left(  u_t^2+ |\nabla u|^2 -  u^2V +\frac{d-1}{R}\frac{\partial u}{\partial n_1}u \right)\ud S(x)\\
& -\frac{1}{R}\int_{|x|\leq R} F\Big( x\cdot \nabla u + \frac{d-1}{2} u\Big) \ud x,
\end{align}
\begin{align}
\frac{\ud}{\ud t}M^{(2)}_R(t)&= \int_{|x|\geq R}\left( -\frac{(d-1)(d-3)}{4}\frac{u^2}{|x|^3}   +\frac{u^2}{2}V'\right)\ud x \\
&-\frac{1}{2}\int_{|x|=R} \left( u_t^2+ |\nabla u|^2 - Vu^2 +\frac{d-1}{2R^2}u^2 -\frac{d-1}{R}u\frac{\partial u}{\partial n_2}\right)\ud S(x)\\
&-\int_{|x|\ge R} F \Big(\frac{x}{|x|} \cdot\nabla u +  \frac{d-1}{2}\frac{u}{|x|}\Big) \ud x,
\end{align}
where $n_1=x/|x|$ and
$n_2=-x/|x|$.
Adding the two identities and integrating from $0$ to $T$ gives
\begin{align}
&M_R(0)-M_R(T)\\&=\frac{1}{R}\int_0^T\int_{|x|\leq R}\left(\frac{1}{2} u^2_t+\frac{1}{2} |\nabla u|^2-\frac{u^2}{2}(V+|x|V')\right)\ud x\ud t \label{identity:morawetz1}\\
&+ \int_0^T\int_{|x|\geq R}\left( \left(\lambda_d-\frac{1}{2}|x|^3V'(|x|)\right)\frac{u^2}{|x|^3}\right)\ud x\ud t \label{identity:morawetz2}\\
&+\frac{d-1}{4R^2}\int_0^T\int_{|x|=R}u^2\ud S(x)\ud t \label{identity:morawetz3}\\
&+  \frac{1}{R}\int_0^T\int_{|x|\leq R} F\Big( x\cdot \nabla u + \frac{d-1}{2} u\Big) \ud x\ud t\\&+ \int_0^T\int_{|x|\ge R} F \Big(\frac{x}{|x|} \cdot\nabla u +  \frac{d-1}{2}\frac{u}{|x|}\Big) \ud x \ud t. \label{identity:morawetz4}
\end{align}

We use this identity to prove Strichartz estimates in the extended radial range and, in later sections, to prove global well-posedness and scattering.
\begin{lemma}\label{lem:Morawetz} Let $V=V(|x|)$ be a radial potential satisfying (A1)-(A5).
%
	Then any finite-energy solution to the equation 
	\begin{equation}
	u_{tt}-\Delta u +V u=0,\label{eq:V-radial}
	\end{equation}
	satisfies 
	\begin{equation}\label{V-Morawetz}
	\sup _{R>0} \frac{1}{R} \int_{0}^{T} \int_{|x| \le R}\left[|\nabla u|^{2}+u_{t}^{2}+\frac{|u|^2}{|x|^2}\right]\ud x\ud t \lesssim \|(u_0, u_1)\|_{\HLRd}^2,
	\end{equation}
	uniformly for all $T>0$.
\end{lemma}

\begin{proof}
	Equation \eqref{eq:V-radial} conserves the energy
	\[E(u)=\frac{1}{2}\int \left(|\nabla u|^2+u_t^2+Vu^2\right) \ud x.\]
From assumption (A4), we obtain $E(u)\simeq\|(u,u_t)\|_{\HLRd}^2$.
Applying \eqref{identity:morawetz1}--\eqref{identity:morawetz4} with $F=0$ and using (ii) and (iv) gives the result.
\end{proof}
\begin{remark} 
    Corollary~\ref{cor:a-control} shows that $V_a, V_{a,h}$ satisfy the assumptions (A1)-(A5) when $a\ge -\lambda_d$.
\end{remark}

\subsection{Strichartz estimates}
Miao, Zhang, and Zheng~\cite{Miao2} proved Strichartz estimates for the wave equation with an inverse-square potential. 
We now state and prove the corresponding theorem for a more general potential.

\begin{theorem}\label{Thm:strichartz}
Let $d\ge3$ and $0\le s_1,s_2<\min\{2,\frac12+\nu_*\},0<s<\min\{2,\frac{d}{2},\frac12+\nu_*\}$. Let $2\le q,\tilde q\le\infty$ and $2\le r,\tilde r<\infty$, with $q$ and $\tilde q$ not both equal to $2$. Assume the admissibility conditions
\begin{equation}\label{adm-radial}
	\frac{1}{q}+\frac{d-1}{ r} < \frac{d-1}{2},\quad \frac{1}{\tilde{q}}+\frac{d-1}{\tilde{r}} < \frac{d-1}{2} 
	\end{equation}  and the scaling condition 
	\begin{equation}
	\frac{1}{q}+\frac{d}{r}-s_1=\frac{d}{2}-s=\frac{1}{\tilde{q}'}+\frac{d}{\tilde{r}'}-2-s_2.\label{eq:scaling} 
	\end{equation}
Consider the wave equation with radial source $F$
	\begin{equation}
	u_{tt}-\Delta u +V u +F=0,\label{eq:waveV-inhom}
	\end{equation}
and with radial initial data $(u_0, u_1) \in \dot{H}^{s}(\RR^d) \times \dot{H}^{s-1}(\RR^d)$, where $V$ satisfies (A1), (A2), and (A4).   
	Then the following Strichartz estimate holds.
	\begin{equation}
	\left\|\nabla^{s_1}u\right\|_{L_t^q L_x^r\left([0,T] \times \mathbb{R}^d\right)} \lesssim \|u_0\|_{\dot{H}^s(\RR^d)}+\|u_1\|_{\dot{H}^{s-1}(\RR^d)}+\| \nabla^{s_2} F\|_{L_t^{\tilde{q}'}L_x^{\tilde{r}'}([0,T]\times\RR^d)} .\label{Strichartz:critical}
	\end{equation}
   
\end{theorem}

We first give the spectral representation needed for the homogeneous estimate.  It is enough here to consider the zero-velocity part.  
\begin{equation}\label{eq:Sv-formula}
    S_{V}(t)(u_0,0)=\frac{1}{2}\left(e^{i t \sqrt{\mathcal{L}_{V}}}+e^{-i t \sqrt{\mathcal{L}_{V}}}\right) u_0.
\end{equation}
The   half-wave has the representation
\begin{equation}\label{eq:hankel sol}
e^{it\sqrt{\mathcal L_V}}u_0(r)
=
\int_0^\infty e^{it\rho}\tilde f(r,\rho)
\varphi_0(\rho)\rho^{d-1}\ud\rho,
\quad
\varphi_0(\rho)=\left(\mathcal H^Vu_0\right)(\rho).
\end{equation}
We prove the following claim later in this section.
It applies to every dyadic spectral
interval $[N,2N]$. 
\begin{claim}\label{claim_hankel}
Let $\gamma\ge2$, $N\in2^{\mathbb Z}$, and
$\operatorname{supp}\varphi_N\subset[N,2N]$.  Set
\[
\alpha_\gamma=\frac{d-1}{2}-\frac d\gamma.
\]
Let $U$ be as in Lemma~\ref{lem:positive-U}.
In the spatial norm below, $[R,2R]$ denotes the annulus $R\le |x|\le2R$.
Then, for every $R\in2^{\mathbb Z}$, we have 
\begin{align*}
&\left\|(\mathcal H^V)^{-1}
  \left[\cos(t\rho)\varphi_N(\rho)\right](r)
 \right\|_{L_t^2L_x^\gamma(\mathbb R\times[R,2R])}
\\&\qquad\lesssim 
\begin{cases}
N^{\frac{d-1}{2}}R^{\frac d\gamma}
\dfrac{U(R)}{U(N^{-1})}\left\|\varphi_N(\rho)\rho^{\frac{d-1}{2}}\right\|_{L_\rho^2([N,2N])},&NR\le1,\\[8pt]
N^{\frac{1}{2}-\frac1\gamma}R^{\frac{d-1}{\gamma}-\frac{d-2}{2}}\left\|\varphi_N(\rho)\rho^{\frac{d-1}{2}}\right\|_{L_\rho^2([N,2N])},&NR\ge1
\end{cases}.
\end{align*}
The implicit constant is independent of $N$ and $R$.  If in addition,
\begin{equation}\label{eq:claim-summability-range}
\frac d\gamma+\nu_*-\frac{d-2}{2}>0,
\qquad
\frac{d-1}{\gamma}-\frac{d-2}{2}<0,
\end{equation}
where $\nu_*$ is defined in \eqref{def:nu0-nuinf}, then we have 
\begin{equation}\label{eq:claim-global-single-frequency}
\left\|(\mathcal H^V)^{-1}
  \left[\cos(t\rho)\varphi_N(\rho)\right]\right\|_{L_t^2L_x^\gamma}
\lesssim
N^{\alpha_\gamma}
\left\|\varphi_N(\rho)\rho^{\frac{d-1}{2}}\right\|_{L_\rho^2}.
\end{equation}
Moreover, if $\gamma<\infty$ and \eqref{eq:claim-summability-range} holds,
then for every 
family
$\{\varphi_N\}_{N\in2^{\mathbb Z}}$ with
$\operatorname{supp}\varphi_N\subset[N,2N]$, we have 
\begin{align}\label{eq:claim-frequency-sum}
\left\|\sum_N(\mathcal H^V)^{-1}
  \left[\cos(t\rho)\varphi_N(\rho)\right]\right\|_{L_t^2L_x^\gamma}
\lesssim
\left(
\sum_NN^{2\alpha_\gamma}
\left\|\varphi_N(\rho)\rho^{\frac{d-1}{2}}\right\|_{L_\rho^2}^2
\right)^{\frac{1}{2}}.
\end{align}
\end{claim}

Now we  prove Theorem~\ref{Thm:strichartz}, assuming Claim~\ref{claim_hankel}.
\begin{proof}
We start with the endpoint $q=2$. For $N\in2^{\mathbb Z}$, let
$\chi_N=1$ on$ {[N,2N)}$, set
$\varphi_N=\chi_N\mathcal H^Vu_0$, and define
\[
\mathcal{U}_N(t,r)=(\mathcal H^V)^{-1}
\left[\cos(t\rho)\varphi_N(\rho)\right](r).
\]
Equivalently, if
$P_N^V=\chi_N(\sqrt{\mathcal L_V})$, then
$\mathcal{U}_N(t)=\cos(t\sqrt{\mathcal L_V})P_N^Vu_0$.
Choose $2\le\gamma<\infty$ satisfying \eqref{eq:claim-summability-range}.
Applying
\eqref{eq:claim-frequency-sum} first to finite partial sums and then
passing to the limit,
we obtain
\begin{align*}
\left\|\sum_N \mathcal{U}_N\right\|_{L_t^2L_x^\gamma}
&\lesssim
\left(\sum_NN^{2\alpha_\gamma}
\left\|\varphi_N(\rho)\rho^{\frac{d-1}{2}}\right\|_{L_\rho^2}^2
\right)^{\frac{1}{2}}\sim\|\mathcal L_V^{\alpha_\gamma/2}u_0\|_{L_x^2}
\sim\|u_0\|_{\dot H^{\alpha_\gamma}}.
\end{align*}
The first equivalence follows from $\rho\simeq N$ on $[N,2N)$,
the disjointness of these intervals and the Plancherel theorem for
$\mathcal H^V$. 
In view of \eqref{eq:Sv-formula} and \eqref{eq:hankel sol}, we get 
\begin{equation}\label{eq:base-strichartz-gamma}
\left\|S_V(t)(u_0,0)\right\|_{L_t^2L_x^\gamma}
\lesssim \|u_0\|_{\dot H^{\alpha_\gamma}}.
\end{equation}

To extend the range of spatial integrability provided directly by
\eqref{eq:base-strichartz-gamma}, we
choose $\gamma$ in the admissible range above and set
\[
r=\frac{2d}{d-1-2s},\quad \mu=d\left(\frac1\gamma-\frac1r\right)\ge0.
\]
Lemma~\ref{lem:eqvnorm} and Sobolev embedding give
\[
\|f\|_{L_x^r}
\lesssim
\|(-\Delta)^{\mu/2}f\|_{L_x^\gamma}
\lesssim
\|\mathcal L_V^{\mu/2}f\|_{L_x^\gamma}.
\]
This requires $\mu<\nu_*-\alpha_\gamma+\frac{1}{2}$.
Since $\mathcal L_V^{\mu/2}$ commutes with $\cos(t\sqrt{\mathcal L_V})$, applying
\eqref{eq:base-strichartz-gamma} to
$\mathcal L_V^{\mu/2}u_0$ yields
\begin{align*}
\|S_V(t)(u_0,0)\|_{L_t^2L_x^r}
&\lesssim
\|\mathcal L_V^{\mu/2}S_V(t)(u_0,0)\|_{L_t^2L_x^\gamma} 
\\&=
\|S_V(t)(\mathcal L_V^{\mu/2}u_0,0)\|_{L_t^2L_x^\gamma} \\
&\lesssim
\|\mathcal L_V^{\mu/2}u_0\|_{\dot H^{\alpha_\gamma}} \\
&\lesssim
\|\mathcal L_V^{(\mu+\alpha_\gamma)/2}u_0\|_{L_x^2}
\lesssim
\|u_0\|_{\dot H^{\mu+\alpha_\gamma}}.
\end{align*}
Moreover, $
s=\mu+\alpha_\gamma<\nu_*+\frac{1}{2}.
$ Thus, the equivalence of the Sobolev norms associated with $-\Delta$ and
$\mathcal L_V$ allows us to pass from the exponent $\gamma$ covered by
\eqref{eq:base-strichartz-gamma} to the larger exponent $r$.

The other endpoint is $q=\infty$.
Since $s<\frac12+\nu_*$, Sobolev embedding and Lemma~\ref{lem:eqvnorm} give
\[
\|S_V(t)(u_0,0)\|_{L_t^\infty L_x^{\frac{2d}{d-2s}}}
\lesssim \|\mathcal{L}_V^{\frac{s}{2}}S_V(t)(u_0,0)\|_{L_t^\infty L^2}
\lesssim \|u_0\|_{\dot H^s}.
\]
Interpolating between the $q=2$ and $q=\infty$ endpoints gives the homogeneous Strichartz estimates with $s_1=0$.  Applying this estimate to the solution with displacement $\mathcal L_V^{s_1/2}u_0$ and using Lemma~\ref{lem:eqvnorm} gives the stated homogeneous estimate with general $s_1\ge0$.

Finally, let $u$ solve
\[
u_{tt}+\mathcal L_Vu=-F.
\]
The preceding homogeneous estimate and duality give the non-retarded estimate for the Duhamel operator, and the Christ--Kiselev lemma then yields
\[
\left\|\nabla^{s_1}\int_0^t S_V(t-\tau)(0,F(\tau))\ud\tau\right\|_{L_t^qL_x^r}
\lesssim \|\nabla^{s_2}F\|_{L_t^{\tilde q'}L_x^{\tilde r'}},
\]
under the scaling condition \eqref{eq:scaling}.  Combining this with the homogeneous estimate proves \eqref{Strichartz:critical}.
\end{proof}
We next give two corollaries of Claim~\ref{claim_hankel}.

\begin{corollary}[Weighted $L^2$ estimate]\label{cor:weighted L2}
Let $V$ be as in Theorem~\ref{Thm:strichartz}.  For radial initial data $(u_0,u_1)$ and
$\frac{1}{2}<\beta<\frac{3}{2}$,  we have
\[
\left\||x|^{-\beta}S_V(t)(u_0,u_1)\right\|_{L_{t,x}^2(\mathbb R^{1+d})}
\lesssim
\|u_0\|_{\dot H^{\beta-\frac{1}{2}}(\mathbb R^d)}
+
\|u_1\|_{\dot H^{\beta-\frac32}(\mathbb R^d)} .
\]
\end{corollary}

\begin{proof}
For $N\in 2^{\mathbb Z}$, let $\chi$ be the smooth cut-off function and supported on $[1,2]$, also we define $\chi_{[N,2N)}=\chi(\cdot/N)$.
\[
P_N^V=\chi_{[N,2N)}(\sqrt{\mathcal L_V}),
\qquad
w_N=S_V(t)(P_N^Vu_0,P_N^Vu_1).
\]
We first consider data with only finitely many nonzero dyadic spectral
pieces. By the spectral representation \eqref{eq:hankel sol},
\[
\begin{aligned}
w_N(t,r)
=\int_N^{2N}\tilde f(r,\rho)
  \biggl(\cos(t\rho)(\mathcal H^Vu_0)(\rho)
  +\frac{\sin(t\rho)}{\rho}(\mathcal H^Vu_1)(\rho)\biggr)
  \rho^{d-1}\ud\rho.
\end{aligned}
\]
Applying the annular estimate of Claim~\ref{claim_hankel} with
$\gamma=2$ to both half-waves and using $\rho^{-1}\simeq N^{-1}$
on $[N,2N)$, we obtain, for $R\in 2^{\mathbb Z}$,
\[
\begin{aligned}
\|w_N\|_{L_{t,x}^2(\RR\times[R,2R])}^2\lesssim
\bigl(\|P_N^Vu_0\|_2^2+N^{-2}\|P_N^Vu_1\|_2^2\bigr)
\begin{cases}
N^{d-1}R^d\dfrac{U(R)^2}{U(N^{-1})^2},&NR\le1,\\[6pt]
R,&NR>1.
\end{cases}
\end{aligned}
\]
For $NR\le1$, \eqref{eq:U-ratio} gives
\[
N^{d-1}R^d\frac{U(R)^2}{U(N^{-1})^2}
\lesssim N^{d-1}R^d(NR)^{2\nu_*-(d-2)}
=N^{-1}(NR)^{2+2\nu_*}.
\]
Consequently,
\begin{equation}\label{eq:cor-annular-N}
\begin{aligned}
&\|w_N\|_{L_{t,x}^2(\RR\times[R,2R])}^2\lesssim
\bigl(\|P_N^Vu_0\|_2^2+N^{-2}\|P_N^Vu_1\|_2^2\bigr)
\begin{cases}
N^{-1}(NR)^{2+2\nu_*},&NR\le1,\\
R,&NR>1.
\end{cases}
\end{aligned}
\end{equation}
Multiplying \eqref{eq:cor-annular-N} by $R^{-2\beta}$ and summing
over the spatial annuli, we obtain
\begin{align}
&\||x|^{-\beta}w_N\|_{L_{t,x}^2}^2 
=\sum_{R\in2^{\mathbb Z}}\int_{\RR}\int_{R\le |x|<2R}
 |x|^{-2\beta}|w_N(t,x)|^2\ud x\ud t \notag\\
&\quad\lesssim \sum_{R\in2^{\mathbb Z}}R^{-2\beta}
 \|w_N\|_{L_{t,x}^2(\RR\times[R,2R])}^2 \notag\\
&\quad\lesssim
 \left(\sum_{NR\le1} R^{-2\beta}N^{-1}(NR)^{2+2\nu_*}
       +\sum_{NR>1} R^{1-2\beta}\right) \notag
 \bigl(\|P_N^Vu_0\|_2^2+N^{-2}\|P_N^Vu_1\|_2^2\bigr) \notag\\
&\quad=N^{2\beta-1}
 \left(\sum_{NR\le1}(NR)^{2+2\nu_*-2\beta}
       +\sum_{NR>1}(NR)^{1-2\beta}\right) 
 \bigl(\|P_N^Vu_0\|_2^2+N^{-2}\|P_N^Vu_1\|_2^2\bigr) \notag\\
&\quad\lesssim N^{2\beta-1}\|P_N^Vu_0\|_2^2
             +N^{2\beta-3}\|P_N^Vu_1\|_2^2.
\label{eq:cor-weighted-N}
\end{align}
Both dyadic sums are bounded uniformly in $N$ since
$2+2\nu_*-2\beta>0$ and $1-2\beta<0$.


We next sum over $N$. Expanding the cosine and sine, we have
\[
\begin{aligned}
w_N(t,r)
&=\frac12\int_N^{2N}e^{it\rho}\tilde f(r,\rho)
 \left((\mathcal H^Vu_0)(\rho)
       +\frac{(\mathcal H^Vu_1)(\rho)}{i\rho}\right)
 \rho^{d-1}\ud\rho\\
&\quad+\frac12\int_N^{2N}e^{-it\rho}\tilde f(r,\rho)
 \left((\mathcal H^Vu_0)(\rho)
       -\frac{(\mathcal H^Vu_1)(\rho)}{i\rho}\right)
 \rho^{d-1}\ud\rho.
\end{aligned}
\]
Thus for  every fixed $x\in\RR^d$, the time Fourier transform
$\mathcal F_t w_N(\tau,x)$ vanishes unless $N\le|\tau|\le2N$.
For $N\ne M$, these frequency intervals are disjoint up to endpoints.
Plancherel's theorem in $t$ therefore gives
\[
\int_{\RR}w_N(t,x)w_M(t,x)\ud t
=\int_{\RR}\mathcal F_t w_N(\tau,x)
\mathcal F_t w_M(\tau,x)\ud\tau=0,
\]
where we use the unitary Fourier transform in $t$.
Integrating this orthogonality relation against $|x|^{-2\beta}\ud x$
and using \eqref{eq:cor-weighted-N} and Plancherel's theorem for
$\mathcal H^V$, we obtain
\begin{align*}
&\||x|^{-\beta}S_V(t)(u_0,u_1)\|_{L_{t,x}^2}^2
\\&=\int_{\RR^d}|x|^{-2\beta}\int_{\RR}
 \left|\sum_N w_N(t,x)\right|^2\ud t\ud x\\
&=\int_{\RR^d}|x|^{-2\beta}\sum_N\int_{\RR}
 |w_N(t,x)|^2\ud t\ud x=\sum_N\||x|^{-\beta}w_N\|_{L_{t,x}^2}^2\\
&\lesssim\sum_N\bigl(N^{2\beta-1}\|P_N^Vu_0\|_2^2
                         +N^{2\beta-3}\|P_N^Vu_1\|_2^2\bigr)\\
&\simeq\sum_N\int_N^{2N}
 \rho^{2\beta-1}|(\mathcal H^Vu_0)(\rho)|^2\rho^{d-1}\ud\rho+\sum_N\int_N^{2N}
 \rho^{2\beta-3}|(\mathcal H^Vu_1)(\rho)|^2\rho^{d-1}\ud\rho\\
&=\| \sqrt{\mathcal L_V}^{\beta-\frac12}u_0\|_2^2
       +\sqrt{\mathcal L_V}^{\beta-\frac32}u_1\|_2^2\sim\|u_0\|_{\dot H^{\beta-\frac12}}^2
              +\|u_1\|_{\dot H^{\beta-\frac32}}^2.
 \end{align*}
The last inequality follows from Lemma~\ref{lem:eqvnorm}.
\end{proof}

\begin{corollary}\label{weighted_L2_endpoint}
Let $V$ be as in Theorem~\ref{Thm:strichartz}. For radial initial data
$(u_0,u_1)\in L^2(\mathbb R^d)\times\dot H^{-1}(\mathbb R^d)$ and every $A,T>0$, we have
\[
\frac1A\|S_V(t)(u_0,u_1)\|_{L_{t,x}^2([0,T]\times[0,A])}^2
\lesssim
\|u_0\|_{L^2}^2+\|u_1\|_{\dot H^{-1}}^2 .
\]
\end{corollary}

\begin{proof}
Let $w_N$ be as in the proof of Corollary~\ref{cor:weighted L2}.
Since $$N^{-1}(NR)^{2+2\nu_*}=R(NR)^{1+2\nu_*}\le R, \ \text{as}
 \ NR\le1.$$
\eqref{eq:cor-annular-N} gives
\[
\|w_N\|_{L_{t,x}^2(\RR\times[R,2R])}^2
\lesssim R\bigl(\|P_N^Vu_0\|_2^2+N^{-2}\|P_N^Vu_1\|_2^2\bigr).
\]
Summing over dyadic $R\le A$ and using $\sum_{R\le A}R\lesssim A$, we obtain
\begin{align*}
\frac1A\|w_N\|_{L_{t,x}^2(\RR\times[0,A])}^2
&\le\frac1A\sum_{R\le A}\|w_N\|_{L_{t,x}^2(\RR\times[R,2R])}^2\\
&\lesssim\|P_N^Vu_0\|_2^2+N^{-2}\|P_N^Vu_1\|_2^2.
\end{align*}
As in the proof of Corollary~\ref{cor:weighted L2}, we get
\begin{align*}
\frac1A\|S_V(t)(u_0,u_1)\|_{L_{t,x}^2(\RR\times[0,A])}^2
&=\frac1A\sum_N\|w_N\|_{L_{t,x}^2(\RR\times[0,A])}^2\\
&\lesssim\sum_N\bigl(\|P_N^Vu_0\|_2^2+N^{-2}\|P_N^Vu_1\|_2^2\bigr)\\
&\simeq\|u_0\|_2^2+\|\mathcal L_V^{-\frac12}u_1\|_2^2\\
&\lesssim\|u_0\|_2^2+\|u_1\|_{\dot H^{-1}}^2.
\end{align*}
Restricting the time integral to $[0,T]$ proves the result.
\end{proof}

\begin{proof}[Proof of Claim~\ref{claim_hankel}]
By time reversal, it suffices to replace $\cos(t\rho)$ by $e^{it\rho}$.
The same argument applies to $\sin(t\rho)$. Set
\[
T_N\varphi_N(t,r)
:=\int_0^\infty e^{it\rho}
\tilde f(r,\rho)
\varphi_N(\rho)\rho^{d-1}\ud\rho,
\qquad
F_N=\left\|\varphi_N(\rho)\rho^{\frac{d-1}{2}}\right\|_{L_\rho^2}.
\]

For $r\in\Omega$ and $\rho\in[N,2N]$,
we have $r\rho\lesssim4$ if $NR\le1$, and $r\rho\gtrsim1$ if $NR\ge1$.
By Plancherel in $t$,
\[
\|T_N\varphi_N\|_{L_t^2L_r^2([R,2R]}^2
\simeq\int_R^{2R}\int_N^{2N}
|\tilde f(r,\rho)|^2|\varphi_N(\rho)|^2\rho^{2(d-1)}\ud\rho\ud r,
\]
and the analogous identity holds for $\partial_r(T_N\varphi_N)$
with $\partial_r\tilde f$ in place of $\tilde f$.
Using Lemma~\ref{lem:uniform-eigenfunction} and the comparability of
$U$ at comparable radii, we obtain
\begin{equation}\label{eq:claim-Plancherel}
\begin{aligned}
&\|T_N\varphi_N\|_{L_t^2L_r^2([R,2R])}
+\frac1{N+R^{-1}}\|\partial_r(T_N\varphi_N)\|_{L_t^2L_r^2([R,2R])}\\
&\qquad\lesssim
\begin{cases}
N^{\frac{d-1}{2}}R^{\frac12}\dfrac{U(R)}{U(N^{-1})}F_N,&NR\le1,\\[6pt]
R^{-\frac{d-2}{2}}F_N,&NR\ge1.
\end{cases}
\end{aligned}
\end{equation}
Since $r^{d-1}\simeq R^{d-1}$ on $[R,2R]$, this gives
\[
\|T_N\varphi_N\|_{L_t^2L_x^2([R,2R])}
\lesssim
\begin{cases}
N^{\frac{d-1}{2}}R^{\frac d2}\dfrac{U(R)}{U(N^{-1})}F_N,&NR\le1,\\[6pt]
R^{\frac12}F_N,&NR\ge1.
\end{cases}
\]

The one-dimensional Sobolev embedding $H^1([R,2R])\hookrightarrow
L^\infty([R,2R])$ and Cauchy--Schwarz in $t$ give
\begin{equation}\label{eq:claim-interval-sobolev}
\begin{aligned}
\|T_N\varphi_N\|_{L_t^2L_r^\infty([R,2R])}^2
&\lesssim R^{-1}\|T_N\varphi_N\|_{L_t^2L_r^2([R,2R])}^2\\
&\quad+\|T_N\varphi_N\|_{L_t^2L_r^2([R,2R])}
\|\partial_r(T_N\varphi_N)\|_{L_t^2L_r^2([R,2R])}.
\end{aligned}
\end{equation}
Substituting \eqref{eq:claim-Plancherel} into \eqref{eq:claim-interval-sobolev} yields
\[
\|T_N\varphi_N\|_{L_t^2L_r^\infty(\Omega)}
\lesssim
\begin{cases}
N^{\frac{d-1}{2}}\dfrac{U(R)}{U(N^{-1})}F_N,&NR\le1,\\[6pt]
N^{\frac{1}{2}}R^{-\frac{d-2}{2}}F_N,&NR\ge1.
\end{cases}
\]
For $2<\gamma<\infty$, interpolation gives
\[
\|T_N\varphi_N\|_{L_t^2L_x^\gamma([R,2R])}
\lesssim
\|T_N\varphi_N\|_{L_t^2L_x^2([R,2R])}^{2/\gamma}
\|T_N\varphi_N\|_{L_t^2L_r^\infty([R,2R])}^{1-2/\gamma}.
\]
For $NR\le1$, this gives
\[
\|T_N\varphi_N\|_{L_t^2L_x^\gamma([R,2R])}
\lesssim
N^{\frac{d-1}{2}}R^{\frac d\gamma}
\frac{U(R)}{U(N^{-1})}F_N.
\]
For $NR\ge1$, we get
\[
\|T_N\varphi_N\|_{L_t^2L_x^\gamma([R,2R])}
\lesssim
N^{\frac{1}{2}-\frac1\gamma}
R^{\frac{d-1}{\gamma}-\frac{d-2}{2}}F_N.
\]
At the transition scale $NR\simeq1$, either bound applies
after adjusting the implicit constant.

By \eqref{eq:claim-summability-range}, we may take
\[
\eta=\min\left\{\frac d\gamma+\nu_*-\frac{d-2}{2},
\frac{d-2}{2}-\frac{d-1}{\gamma}\right\}>0.
\]
Using \eqref{eq:U-ratio} when $NR\le1$, we combine the two bounds into
\[
\|T_N\varphi_N\|_{L_t^2L_x^\gamma([R,2R])}
\lesssim \min\{(NR)^\eta,(NR)^{-\eta}\}\,N^{\alpha_\gamma}F_N.
\]
Since $\gamma\ge2$, summing over the annuli and applying
Cauchy--Schwarz in $N$ gives, for finite sums,
\begin{align*}
\left\|\sum_N T_N\varphi_N\right\|_{L_t^2L_x^\gamma}^2
&\le \sum_R\left(\sum_N
\|T_N\varphi_N\|_{L_t^2L_x^\gamma([R,2R])}\right)^2\\
&\lesssim \sum_R\left(\sum_N
\min\{(NR)^\eta,(NR)^{-\eta}\}\,N^{\alpha_\gamma}F_N\right)^2\\
&\lesssim \sum_N N^{2\alpha_\gamma}F_N^2
\sum_R\min\{(NR)^\eta,(NR)^{-\eta}\}\\
&\lesssim \sum_N N^{2\alpha_\gamma}F_N^2.
\end{align*}
Taking a single nonzero term gives \eqref{eq:claim-global-single-frequency}.
Applying the bound to tails gives \eqref{eq:claim-frequency-sum}.
\end{proof}

\begin{remark}
For the inverse-square potential, \eqref{Strichartz:critical}
was proved in~\cite{Planchon2} for the nonradial admissible range
\begin{equation}
\frac{2}{q}+\frac{d-1}{r}\leq \frac{d-1}{2}.\label{eq:nonradial}
\end{equation}
Miao, Zhang, and Zheng~\cite{Miao2} proved the radial estimate in the range~\eqref{adm-radial} with $s_1=0$. The estimate with the additional derivative follows from the $L^p$ theory for the Schr\"{o}dinger operator $\mathcal L_a$~\cite{Visan-1}.

For potentials with critical decay, the authors of~\cite{Planchon4} proved \eqref{Strichartz:critical} for general data when $s=\tfrac12$ and $\frac2q+\frac{d-1}{r}=\frac{d-1}{2}$. For $V=V_{a,h}$, we extend the range for radial solutions to include the endpoint
$(q,r)=(2,\frac{2d}{d-1-2s_c})$ for $s_c\in[\tfrac12,1)$.
\end{remark}
\section{Global well-posedness}\label{sec:gwp}
In this section,  we will always assume potential $V$ satisfy (A1)-(A5). We will use  the Fourier truncation method to prove global well-posedness for \eqref{NLWV}, while global well-posedness for \eqref{NLW} follows as a special case.


Rescaling the frequency cutoff from $N$ to $1$ replaces $V$ by $V_N(x)=N^{-2}V(x/N)$.
For the inverse-square potential, $V_N=V$. For a general potential $V$, a change of variables gives the Strichartz and Morawetz estimates for $V_N$ with the same constants as for $V$.
Writing $V$ for the rescaled potential, we decompose the initial data into a small component and a finite-energy component. We set
$$
w_0=P_{\ge1}u_0,\quad w_1=P_{\ge 1}u_1,
$$
$$
v_0=P_{<1}u_0,\quad v_1=P_{< 1}u_1,
$$
so that
\begin{equation}\| w_{0} \|_{\dot{H}^{s_c}} + \| w_{1} \|_{\dot{H}^{s_c-1}}\le \epsilon \ll 1 \label{w-data}
\end{equation}
and
\begin{equation}
E(v_{0}, v_{1}) = \int \frac{1}{2} \left( |\nabla v_{0}|^{2}+V |v_0|^2+     |v_{1}|^{2} +\frac{2}{p+1} |v_{0}|^{p+1} \right) \ud x < \infty.
\end{equation}

\subsection{Well-posedness theory}
We first collect three results for \eqref{NLWV} that we will use to establish local well-posedness in the critical space.
\begin{lemma}\label{WP:smalldata}{\rm (Small-data theory)}
	There exists $\epsilon_*>0$ such that, for any radial initial data satisfying  
	$\|(u_0, u_1)\|_{\dot{H}^{s_c}\times \dot{H}^{s_c-1}}\leq \epsilon_*$,
	there exists a unique global radial solution $u$ to \eqref{NLWV}. Moreover,
	$$
	\begin{aligned}
&\|u\|_{L_{t,x}^{\frac{(d+1)(p-1)}{2}}}+ \|(u,u_t)\|_{L^\infty_t (\dot{H}^{s_c}\times \dot{H}^{s_c-1})} +\left\| \nabla^{s_c-\frac{1}{2}}u\right\|_{L_{t,x}^{\frac{2(d+1)}{d-1}}}\lesssim \|(u_0,u_1)\|_{\dot{H}^{s_c}\times \dot{H}^{s_c-1}}.
\end{aligned}
	$$
\end{lemma}
\begin{proof}
	See Appendix~\ref{Appendix:WPtheory}.
\end{proof}

The next lemma concerns finite-energy data.
\begin{lemma}\label{WP:energydata} If the initial data satisfy $\vec{u}(0)\in (\dot{H}^{s_c}\times \dot{H}^{s_c-1}) \cap (\dot{H}^{1}\times L^2)$, then there exists a unique global solution $u$ to equation \eqref{NLWV} with $\vec{u}(t)\in (\dot{H}^{s_c}\times \dot{H}^{s_c-1}) \cap (\dot{H}^{1}\times L^2)$, and the energy $E(u(t))$ is conserved. 
\end{lemma}
\begin{proof}
	See Appendix~\ref{Appendix:WPtheory}.
\end{proof}

We will also need the following perturbation lemma. The norms will be defined in Appendix~\ref{Appendix:WPtheory}.
\begin{lemma}{\rm (Perturbation lemma)}\label{perturbation lemma}
	Let $I\subset\RR$ be a time interval. Fix $t_0\in I$ and radial initial data $(u_0,u_1)\in\dot H^{s_c}\times\dot H^{s_c-1}$. Suppose that $\tilde u$ is a radial solution of
	\begin{equation}\label{e-perturbation}
	(\partial_{tt}-\Delta+V)\tilde u+|\tilde u|^{p-1}\tilde u=e
	\end{equation}
	on $I\times\RR^d$ with $(\tilde u,\partial_t\tilde u)\in C(I;\dot H^{s_c}\times\dot H^{s_c-1})$. Assume that
	\[
	\|\tilde u\|_{S_{s_c}(I)}\le\delta,\qquad
	\|\tilde u\|_{W_{s_c}(I)}\le M<\infty
	\]
	and that
	\[
	\|\nabla^{s_c-\frac12}e\|_{L_{t,x}^{\frac{2(d+1)}{d+3}}(I\times\RR^d)}
	+\|(u_0-\tilde u(t_0),u_1-\partial_t\tilde u(t_0))\|_{\dot H^{s_c}\times\dot H^{s_c-1}}\le\epsilon.
	\]
	Then there exist constants $\epsilon_0(M),\delta_0(d,p)>0$ such that for $\epsilon\le\epsilon_0(M)$ and $\delta\le\delta_0(d,p)$, equation \eqref{NLWV} has a unique solution $u$ on $I$ with data $(u(t_0),\partial_tu(t_0))=(u_0,u_1)$. This solution satisfies
	\begin{align*}
	\|(u-\tilde u,u_t-\partial_t\tilde u)\|_{L_t^\infty(I;\dot H^{s_c}\times\dot H^{s_c-1})}
	&\lesssim C(M)\epsilon,\\
	\|u-\tilde u\|_{S_{s_c}(I)}+\|u-\tilde u\|_{W_{s_c}(I)}
	&\lesssim C(M)\epsilon.
	\end{align*}
\end{lemma}

\begin{proof}
	See Appendix~\ref{Appendix:WPtheory}.
\end{proof}

The next lemma gives a lower bound on the lifespan of a solution to \eqref{NLWV} with initial data in the critical space.
\begin{lemma}\label{lem:criticalWP}\setlength{\emergencystretch}{1.5em}
	Fix radial initial data $(u_0,u_1)\in \dot{H}^{s_c}(\RR^d)\times \dot{H}^{s_c-1}(\RR^d)$.
	There exists $\epsilon_*\in(0,1]$, depending only on
	$\|\vec u(0)\|_{\dot{\mathcal H}^{s_c}}$ for fixed $d,p$ and $V$,
	such that the following holds. Suppose that
	\[
	\vec u(0)=\vec\phi(0)+\vec\psi(0),
	\]
	where both components are radial and
	\[
	\|\vec\phi(0)\|_{\dot{\mathcal H}^{s_c}}\le\epsilon_*,
	\qquad
	\vec\psi(0)\in\dot{\mathcal H}^{1}\cap\dot{\mathcal H}^{s_c}.
	\]
	Then there exists a unique radial solution $u$ to equation \eqref{NLWV} with initial data $(u_0,u_1)$ and $\vec u\in C(I_*;\dot H^{s_c}\times\dot H^{s_c-1})$ on the time interval
	\[
	I_*=\left[-\delta E(\vec\psi(0))^{-\frac{1}{2(1-s_c)}},\,
	            \delta E(\vec\psi(0))^{-\frac{1}{2(1-s_c)}}\right]
	\]
	for some sufficiently small fixed $\delta>0$. If $E(\vec\psi(0))=0$, take $I_*=\RR$.
\end{lemma}
\begin{proof}
	Let
	\[
	q=\frac{(d+1)(p-1)}{2}=\frac{2(d+1)}{d-2s_c},
	\qquad
	\|f\|_{S(I)}:=\|f\|_{L_{t,x}^q(I\times\RR^d)},
	\]
	and
	\[
	\|f\|_{W(I)}:=\left\|\nabla^{s_c-\frac{1}{2}}f\right\|_{L_{t,x}^{\frac{2(d+1)}{d-1}}(I\times\RR^d)}.
	\]
	Let $\psi$ solve the finite-energy initial value problem
	\begin{equation}\label{e-low-1}
	\left\{\begin{array}{c}\aligned
	\psi_{tt}-\Delta \psi+V\psi+|\psi|^{p-1}\psi&=0, \\
	\psi(0,x)=\psi_0(x), \quad \psi_t(0,x)&=\psi_1(x).
	\endaligned\end{array}\right.
	\end{equation}
	By Lemma~\ref{WP:energydata}, this solution exists globally and conserves its energy.  Set
	\[
	I_*=[-T_*,T_*],\qquad
	T_*:=\delta E(\vec\psi(0))^{-\frac{1}{2(1-s_c)}},
	\]
	where $\delta>0$ will be chosen sufficiently small.  We first show that the $S(I_*)$ norm of $\psi$ is small.

	If $\frac{1}{2}\le s_c\le \frac{1}{2}+\frac1d$, then
	\[
	p+1\le q=\frac{2(d+1)}{d-2s_c}\le \frac{2d}{d-2}.
	\]
	Choose $\theta\in[0,1]$ so that
	\[
	\frac1q=\frac{\theta}{p+1}+\frac{(1-\theta)(d-2)}{2d}.
	\]
	By interpolation, Sobolev embedding, and energy conservation,
	\begin{align*}
	\|\psi\|_{S(I_*)}
	&\lesssim T_*^{\frac1q}\|\psi\|_{L_t^\infty L_x^{p+1}(I_*)}^{\theta}
	\|\psi\|_{L_t^\infty L_x^{\frac{2d}{d-2}}(I_*)}^{1-\theta} \\
	&\lesssim T_*^{\frac1q}E(\vec\psi(0))^{\frac{\theta}{p+1}+\frac{1-\theta}{2}}
	\lesssim \delta^{\frac1q}.
	\end{align*}
	Here we used the identity
	\[
	\frac{\theta}{p+1}+\frac{1-\theta}{2}=\frac{1}{2q(1-s_c)}.
	\]
	If $\frac{1}{2}+\frac1d<s_c<1$, the Strichartz bound for the energy solution gives
	\[
	\|\psi\|_{L_t^{\frac{2(d+1)}{(2s_c-1)d-2}}L_x^{\frac{2(d+1)}{d-2s_c}}(I_*\times\RR^d)}
	\lesssim E(\vec\psi(0))^{\frac{1}{2}}.
	\]
	Hölder's inequality in time then yields
	\[
	\|\psi\|_{S(I_*)}
	\lesssim T_*^{1-s_c}E(\vec\psi(0))^{\frac{1}{2}}
	\lesssim \delta^{1-s_c}.
	\]
	Thus, after choosing $\delta$ sufficiently small, we may assume
	\begin{equation}\label{eq:psi-small-criticalWP}
	\|\psi\|_{S(I_*)}\le \eta,
	\end{equation}
	where $0<\eta\le\delta_0(d,p)/2$ is sufficiently small.
	Since $\|\vec\phi(0)\|_{\dot{\mathcal H}^{s_c}}\le\epsilon_*\le1$,
	the Strichartz estimate, \eqref{eq:psi-small-criticalWP} and the triangle inequality give
	\[
	\|\psi\|_{W(I_*)}
	\le C\|\vec\psi(0)\|_{\dot{\mathcal H}^{s_c}}
	\le C\bigl(1+\|\vec u(0)\|_{\dot{\mathcal H}^{s_c}}\bigr)=:M.
	\]

	Next let $\phi$ solve the small-data initial value problem
	\begin{equation}\label{e-high-1}
	\left\{\begin{array}{c}\aligned
	\phi_{tt}-\Delta \phi+V\phi+|\phi|^{p-1}\phi&=0, \\
	\phi(0,x)=\phi_0(x), \quad \phi_t(0,x)&=\phi_1(x).
	\endaligned\end{array}\right.
	\end{equation}
	By Lemma~\ref{WP:smalldata}, after decreasing $\epsilon_*$ if necessary,
	\begin{equation}\label{eq:phi-small-criticalWP}
	\|\phi\|_{S(\RR)}+\|\phi\|_{W(\RR)}\lesssim \|\vec\phi(0)\|_{\dot H^{s_c}\times\dot H^{s_c-1}}\le \epsilon_*.
	\end{equation}
	Define the approximate solution $\tilde u:=\psi+\phi$.  Then $\tilde u(0)=u_0$, $\partial_t\tilde u(0)=u_1$, and
	\begin{equation}\label{e-perturbation-1}
	\tilde{u}_{tt} - \Delta \tilde{u} +V\tilde{u}+|\tilde{u}|^{p-1}\tilde{u}=e,
	\end{equation}
	where
	\[
	e=|\psi+\phi|^{p-1}(\psi+\phi)- |\psi|^{p-1}\psi-|\phi|^{p-1}\phi.
	\]
	The fractional chain rule gives
	\begin{align*}
	\left\|\nabla^{s_c-\frac{1}{2}}e\right\|_{L_{t,x}^{\frac{2(d+1)}{d+3}}(I_*\times\RR^d)}
	&\lesssim
	\|\phi\|_{S(I_*)}^{p-1}\|\psi\|_{W(I_*)}
	+\|\psi\|_{S(I_*)}^{p-1}\|\phi\|_{W(I_*)} \\
	&\quad +\|\phi\|_{S(I_*)}^{p-1}\|\phi\|_{W(I_*)}.
	\end{align*}
	By \eqref{eq:psi-small-criticalWP} and \eqref{eq:phi-small-criticalWP},
	we may choose $\epsilon_*$ sufficiently small depending only on $M$ so that
	\[
	\|\tilde u\|_{S(I_*)}\le\delta_0(d,p),\qquad
	\|\tilde u\|_{W(I_*)}\le M+1,
	\]
	and
	\[
	\left\|\nabla^{s_c-\frac12}e\right\|_{L_{t,x}^{\frac{2(d+1)}{d+3}}(I_*\times\RR^d)}
	\le\epsilon_0(M+1).
	\]
	The perturbation lemma therefore applies to $\tilde u$ on $I_*$ and gives a unique solution $u$ to \eqref{NLWV} with initial data $(u_0,u_1)$.
  
\end{proof}

\subsection{Proof of global well-posedness}

We decompose $u=w+v$, where $w$ solves 
\begin{equation}\label{e-high}
\left\{\begin{array}{l}
\aligned
\square w+Vw+\chi\left( \frac{u}{w}\right) |u|^{p-1}u &= 0,  \\w(0,x) = w_{0},  w_{t}(0,x) &= w_{1},
\endaligned
\end{array}\right.
\end{equation}
and $v$ solves
\begin{equation}\label{e-low}
\left\{\begin{array}{l}
\aligned
\square v +Vv +\left(1-\chi \Big(\frac{u}{w}\Big)\right) |u|^{p-1}u   &= 0, \\v(0,x) = v_{0},  v_{t}(0,x) &= v_{1}.
\endaligned
\end{array}\right.
\end{equation}
Here $\chi$ is a radial smooth cutoff, with $\chi(x)=1$ for $|x|\leq 3$ and $\chi(x)=0$ for $|x|> 6$.

With $u$ fixed on $[0,T]$, we prove existence and a uniform estimate for $w$ in \eqref{e-high}.

\begin{lemma}\label{lem:modified-WP}
	Fix $u$ on $[0,T]$.  
	If $(w_0,w_1) \in \dot{H}^{s_c}\times \dot{H}^{s_c-1}$ are radial initial data of sufficiently small norm, then there exists a unique solution to \eqref{e-high} on $[0,T]$ with the following bounds.
	For $\frac{1}{2}<s_c <1$, we have 
	\begin{align}
	& \|\vec{w}\|_{L^\infty_t([0,T];\HLS)} +
	\||x|^{\frac{d-1}{2}-s_c}w\|_{L_{t}^2L_x^\infty[0,T]}
	+ \|w \|_{L_{t,x}^{\frac{(d+1)(p-1)}{2}}[0,T]}\notag \\+&\| w\|_{L_t^2L_x^{\frac{2d}{d-1-2s_c}}[0,T]} 
	\leq  C \|(w_0,w_1)\|_{\dot{H}^{s_c}\times \dot{H}^{s_c-1}}. \label{est:modified-w1}
	\end{align}

	If $s_c=\frac{1}{2}$, then for any $\theta\in (0,\frac{d-2}{2})$, we have
		\begin{align}
		&  \|\vec{w}\|_{L^\infty_t([0,T];\HLS)}+  \||x|^{\frac{d-2}{2}-\theta}w\|_{L_t^2L_x^{\frac{d}{\theta}}[0,T]}+\|w\|_{L_{t,x}^{\frac{2(d+1)}{d-1}}[0,T]}\notag \\+ &\| w\|_{L_t^2L_x^{\frac{2d}{d-2}}[0,T]}
		\leq  C \|(w_0,w_1)\|_{\dot{H}^{s_c}\times \dot{H}^{s_c-1}}.\label{est:modified-w2}
		\end{align}
	The constant $C$ is independent of $T$. In particular, the estimate holds globally in time if $u$ exists globally. 
\end{lemma}

\begin{proof}
	See Appendix~\ref{Appendix:WPtheory}.
\end{proof}

The difference $v=u-w$ solves \eqref{e-low} on $[0,T]$. The following lemma controls its energy.
\begin{lemma}\label{lem:uniformbound} Given  a solution to \eqref{NLWV}  $\vec{u}\in \CHSc$  on $[0,T]$. Let $w$ be the solution given by Lemma~\ref{lem:modified-WP} with initial data $\vec{w}(0)=P_{\ge 1}(u_0,u_1)$. If $(d,p)\ne(3,3)$, then $v=u-w$ satisfies
	\begin{equation}
	\sup_{t\in [0,T]} E(\vec{v}(t))\lesssim E(\vec{v}(0)). \label{est:uniformboundE}
	\end{equation}
	For $d=3$, $p=3$, we have
	\begin{equation}\label{est:uniformboundE-cubic}
	\sup_{t\in [0,T]} E(\vec{v}(t))\lesssim E(\vec{v}(0))(1+T)^{C\epsilon}.
	\end{equation}
	The constants are independent of $T$. In both cases, $\vec{v}(t)\in\HLES$ for every $t\in[0,T]$.
\end{lemma}

Assuming Lemma~\ref{lem:uniformbound}, we now prove global well-posedness.
\begin{theorem}\label{pf main theorem}
	Equation \eqref{NLWV} is globally well-posed for radial initial data  $$(u_{0}, u_{1}) \in \dot{H}^{s_c}(\RR^{d}) \times \dot{H}^{s_c-1}(\RR^{d}).$$
\end{theorem}
\begin{proof} We solve the equation iteratively on finite intervals and join the solutions to obtain a global solution.  

Let us first consider the case $(d,p)\not=(3,3)$.

	\textbf{Step 1:} Decompose the initial data as 
	\[\overrightarrow{\phi^{(1)}}(0) =P_{\ge 1}(u_0, u_1), \quad  \overrightarrow{\psi^{(1)}}(0)=P_{<1}(u_0,u_1).\]
    Lemma~\ref{lem:criticalWP} gives a solution $u$ on $[0,T_1]$. The length $T_1$ depends only on $E(\overrightarrow{\psi^{(1)}}(0))$.

	\textbf{Step 2:} With $u$ from Step 1, we construct a solution $w$ satisfying equation~\eqref{e-high} with data $\vec{w}(0)=P_{\geq 1}\vec{u}(0)$.  By Lemma~\ref{lem:modified-WP}, $w$ exists on the interval $[0,T_1]$ with 
	the uniform estimate \eqref{est:modified-w1} or \eqref{est:modified-w2}.

	Thus $v=u-w$ satisfies equation \eqref{e-low} on $[0,T_1]$, and Lemma~\ref{lem:uniformbound} gives \eqref{est:uniformboundE}.
	
	\textbf{Step 3:}  Restart the argument with $\overrightarrow{\phi^{(2)}}(0)=\vec{w}(T_1)$ and $\overrightarrow{\psi^{(2)}}(0)=\vec{v}(T_1)$.
	Applying Lemma~\ref{lem:criticalWP}, we extend the solution $u$ to the interval $[T_1, T_1+T_2]$, with $T_2$ depending on $E(\overrightarrow{\psi^{(2)}}(0))=E(\vec{v}(T_1))$. By \eqref{est:uniformboundE}, $T_2$ has a fixed lower bound.

	\textbf{Step 4:} Since $u$ exists on $[0, T_1+T_2]$, we can repeat Step 2.  Keeping the same initial data $\vec{w}(0)=P_{\geq 1}\vec{u}(0)$, we obtain $w$ on $[0,T_1+T_2]$  satisfying equation \eqref{e-high} with the estimate \eqref{est:modified-w1} or \eqref{est:modified-w2}. Moreover, $v=u-w$ satisfies \eqref{est:uniformboundE} on $[0,T_1+T_2]$. Now we can use $\overrightarrow{\phi^{(3)}}(0)=\vec{w}(T_1+T_2), \overrightarrow{\psi^{(3)}}(0)=\vec{v}(T_1+T_2)$ and Lemma~\ref{lem:criticalWP} to extend the solution by another interval of fixed length.     
	
    Repeating Steps 3 and 4 extends $u$ by an interval of fixed length at each iteration.   Thus we proved the solution exists globally.

In the case \((d,p)=(3,3)\),
the same argument applies, except that the increment \(T_i\) no longer has a fixed positive lower bound. Nevertheless, Lemma~\ref{lem:criticalWP} and \eqref{est:uniformboundE-cubic} give
\[
T_1=\frac{c\delta}{E(\vec v(0))},\qquad
T_{k+1}=\frac{c\delta}{E(\vec v(0))(1+T_1+\cdots+T_k)^{C\epsilon}}.
\]
It is easy to see that \(\sum_k T_k=+\infty\). Therefore, we can iterate the solution successively over arbitrarily large time intervals. We proved the solution exists globally in time.
\end{proof}

\subsection{Uniform bound for $E(\vec{v}(t))$}
We first bound the spacetime norms of $v$ in terms of its energy.
\begin{proposition}\label{essential prop}
    Let $w$ be as in Lemma~\ref{lem:modified-WP}. Set
		$
		E_T:=\sup_{0<t<T}E(v(t))
		$, 
	\begin{equation}
	\mathcal{A}(T):= \sup_{R>0}\frac{1}{R}\int_0^T \int_{|x|\le R}\left( |\nabla v|^2+\frac{|v|^2}{|x|^2}+v_t^2\right) \ud x\ud t +\int_0^T \int_{\RR^d}\frac{|v|^{p+1}}{|x|}\ud x\ud t.\label{def:AT}
\end{equation}
In the three-dimensional cubic case, for $K>0$ let
$\varphi_j(x)=\varphi(|x|/(2^jK))$, where
$0\leq\varphi\in C_c^\infty((1/2,2))$ and
$\sum_{j\in\ZZ}\varphi_j(x)=1$ for $x\ne0$. Define
\begin{equation}\label{de:BK}
\begin{aligned}
 \mathcal B_K^2(t)
 &:=\sum_{j\ge0}\frac{1}{2^jK}
 \|\varphi_j\partial_r w(t)\|_{\dot H^{-\frac{1}{2}}(\RR^3)}^2,\\
 \mathcal C_K^2(t)
 &:=\sum_{j\ge0}\frac{1}{2^jK}
 \|\varphi_j\partial_t w(t)\|_{\dot H^{-\frac{1}{2}}(\RR^3)}^2.
\end{aligned}
\end{equation}
	Suppose that $v=u-w$ satisfies \eqref{e-low} and $\vec{v}(t)\in \HLRd$. Then 
	\begin{equation}
	\label{est:uniformMorawetz}
	\mathcal{A}(T)
	\lesssim
	\begin{cases}
	E_T, & d\ge 4,\\[4pt]
	E_T+\eps E_T^{1+2\frac{p-3}{p+3}}, & d=3,\ 3<p<5,\\[4pt]
	E_T+\displaystyle\int_0^T E(v(t))\mathcal{B}^2_{E_T^{-1}}(t)\,\ud t, & d=3,\ p=3,
    \end{cases}
	\end{equation}
    with an implicit constant independent of $T$.
\end{proposition}
\begin{proof}   
	By \eqref{w-data} and Lemma~\ref{lem:modified-WP}, all the norms in the applicable estimate, \eqref{est:modified-w1} or \eqref{est:modified-w2} are bounded by $C\epsilon$.  

	
    Let $M_R(v(t))$ be the Morawetz functional defined in \eqref{definition-morawetz}, and set
	\[ m(v(t))= \int_{\mathbb{R}^d} v_t\Big(\frac{x}{|x|} \cdot\nabla v +  \frac{d-1}{2}\frac{v}{|x|}\Big) \ud x.\]
    Write $M_R(t)=M_R(v(t))$ and $m(t)=m(v(t))$. Then $m(t)=\lim_{R\to0}M_R(t)$
	and 
	\[|M_R(t)|+|m(t)|\lesssim E(v(t)), \quad  \forall t\in [0,T].\]
	
    For $R>0$, we differentiate $M_R(t)+m(t)$ as in \eqref{identity:morawetz1}--\eqref{identity:morawetz4} and integrate from $0$ to $T$. We write the nonlinearity in \eqref{e-low} as
		$|v|^{p-1}v+F$, with $$F=\left(1-\chi\left( \frac{v+w}{w}\right)\right)  |v+w|^{p-1}(v+w)-|v|^{p-1}v , $$ where the cutoff is interpreted with the same convention as in the modified equation \eqref{e-low}.  Setting $\mu_{d,p}=\frac{(d-1)(p-1)}{2(p+1)}$, 
    we obtain
	\begin{align}\label{morawetz-tx}
	&-\int_0^T	\frac{\ud}{\ud t}\left\lbrace M_R(t)+m(t)\right\rbrace \ud t =M_R(0)-M_R(T)+m(0)-m(T)
		\\&=\frac{1}{R}\int_0^T\int_{|x| \le R}\Bigl(\frac{1}{2}v_t^2+\frac{1}{2} |\nabla v|^2+\frac{(d-1)(p-1)-2}{2(p+1)}|v|^{p+1}-\frac{v^2}{2}(V+|x|V')\Bigr)\ud x\ud t\label{mora-1}\\&+\int_0^T\int_{|x| \ge R}\left(\mu_{d,p}\frac{|v|^{p+1}}{|x|}+\lambda_{d}\frac{v^2}{|x|^3}-\frac{v^2}{2}V'\right)\ud x\ud t\label{mora-2} +\int_0^T\int_{|x|=R}\frac{(d-1)v^2}{4R^2}\ud S\ud t\\&+\lim_{R \rightarrow 0}\int_0^T\int_{|x|=R}\frac{(d-1)v^2}{4R^2}\ud S\ud t+\int_0^T\int_{\RR^d}\left( \mu_{d,p}\frac{|v|^{p+1}}{|x|}+\lambda_{d}\frac{v^2}{|x|^3}-\frac{v^2}{2}V'\right) \ud x\ud t\label{mora-3}\\&+\frac{1}{R}\int_0^{T}\int_{|x| \le R}F\Big (x\cdot \nabla v+\frac{d-1}{2}v\Big)\ud x\ud t\label{error-in}\\&+\int_0^{T}\int_{|x| \ge R}F\Big(\frac{x}{|x|}\cdot \nabla v+\frac{d-1}{2}\frac{v}{|x|}\Big)\ud x\ud t\label{error-out}
	\\&+\int_0^{T}\int_{x\in \RR^d}F\Big(\frac{x}{|x|}\cdot \nabla v+\frac{d-1}{2}\frac{v}{|x|}\Big)\ud x\ud t\label{error-pl}.
		\end{align}

		By the local Hardy inequality, the boundary contribution, and assumption (A3), the non-error terms in the first three lines control the positive quantities in \eqref{def:AT}. Thus we only need to control 
	\eqref{error-in}, \eqref{error-out}, and \eqref{error-pl}. We have 
	\begin{equation}
	\left|\eqref{error-in}\right|+\left| \eqref{error-out}\right|+ \left|\eqref{error-pl} \right| \lesssim  \int_0^{T}\int_{x\in \RR^d}|F|\Big(|\nabla v|+ \frac{|v|}{|x|}\Big)\ud x\ud t. \label{est:error-control}
	\end{equation}
	For $d\ge4$, our goal is the estimate
	\begin{equation}
	\eqref{est:error-control}\leq  \delta [\AT+ E_T] \label{est:M-goal}
	\end{equation} 
    for some sufficiently small $\delta>0$ independent of $R$ and $T$.

    The pointwise bounds for $F$ depend on $p$ and on the relative sizes of $v$ and $w$ (see Lemma~\ref{calculus estimate}).
	\\
	$\bullet$ If $|v|\leq  |w|$, then $1-\chi\left( \frac{v+w}{w}\right) =0$
	and hence 
	\begin{equation}
	F=-|v|^{p-1}v. \label{OFvsmall}
	\end{equation}
	$\bullet$ If $|v|\geq 10 |w|$, then $1-\chi\left( \frac{v+w}{w}\right) =1$. Thus
	\begin{align}
	F= &\left\{\begin{array}{l}
	p|v|^{p-1}w+O(|v||w|^{p-1}+|v|^{p-2}|w|^2), \quad p \ge 3, \\
	p|v|^{p-1}w+O(|v||w|^{p-1}), \quad 2\le p<3,
	\\O(\inf \left\lbrace |v||w|^{p-1},|v|^{p-1}|w|\right\rbrace) ,\quad 1<p<2.
\end{array}\right. \label{OFvlarge}
	\end{align}
		$\bullet$  When $|w|\leq |v|\leq 10 |w|$,  the factors $|v|$ and $|w|$ are comparable, so the same pointwise upper bounds hold up to a constant. 
        
Notice that $3\le d\le 5$ implies $p\geq 2$, while $d\ge6$ implies $p<2$. Thus we reach the fact that $F$ satisfies
		\begin{align}
		F= & \left\{\begin{array}{l}
		O(|v|^{p-1}|w|), \quad 3\le d\le 5, \\
		O(\inf\left\lbrace |v||w|^{p-1},|v|^{p-1}|w|\right\rbrace), \quad d\geq 6.
		\end{array}\right.  
		\end{align}	
	The advantage of $F$ is  the freedom to choose different powers of $v$ when performing estimates. 
  This comes from using the modified equations \eqref{e-high} and \eqref{e-low} and is useful in the argument below.


    Recall that our goal is \eqref{est:M-goal}.  To  illustrate the role of the spatial weights,  consider $d\geq6$. The desired estimate takes the form
	$$
	\eqref{est:error-control}\lesssim\Big\| \nabla v\Big\|_{L_t^\infty L_x^2}^{p-1}\cdot \Big\| |x|^{-\frac{1}{2}}\nabla v\Big\|_{L_t^2L_x^2}^{2-p} \cdot \Big\||x|^{-\frac{3}{2}} v\Big\|_{L_{t,x}^2}\cdot\Big\| |x|^{\frac{d-1}{2}-s_c}w\Big\|_{L_t^2L_x^{\infty}}^{p-1}.
	$$
	However, using \eqref{mora-1}--\eqref{mora-3}, we can only control the norms $\Big\| |x|^{-\frac{1}{2}}\nabla v\Big\|_{L_t^2L_x^2}$ and 
	$\Big\||x|^{-\frac32}v\Big\|_{L^2_{t,x}}$ locally.  (For $a>-\lambda_d$ we have global control of $\Big\||x|^{-\frac32}v\Big\|_{L^2_{t,x}}$,  but we will only use the local version in order to have a unified approach for $a\geq -\lambda_d$.) We therefore estimate the error on individual annuli, choosing the weights so that we can sum the resulting bounds.  Also, when  $s_c=\frac12$, Lemma~\ref{lem:modified-WP} gives a weighted $L_t^2L_x^r$ estimate for arbitrarily large finite $r$ but not $L^2_tL^\infty_x$. We use this estimate with its corresponding spatial weight.

    Now we perform the detailed estimates by considering various cases depending on $d$ and $s_c$.
    
	\noindent\textbf{Case 1: $\frac{1}{2}< s_c<1$, $d\ge 6$.} In this case, $p<2$.\\
    For $K>0$ to be chosen later, set
    $$I_j=[0,T]\times \left\lbrace 2^jK\le |x|\le2^{j+1}K\right\rbrace.$$

	\noindent \textbf{Exterior Region:}  $ |x|\ge K$. 
    Fix $\theta_0\in(0,\frac{1}{2}\min\{p-1,2-p\})$. By \eqref{OFvlarge} and \eqref{OFvsmall},
	\[|F| \lesssim |v|^{1-\theta_0}|w|^{p-1+\theta_0}.\]
    It follows that
	\begin{align}
	& \sum_{j\geq 0}\iint_{I_j}|F|\Big(|\nabla v|+ \frac{|v|}{|x|}\Big)\ud x\ud t \notag \\
	\lesssim &\sum_{j \ge 0}\Bigl(\| \nabla v\|_{L_t^\infty L_x^2(I_j)}^{p-1-\theta_0}\cdot \Big\| |x|^{-\frac{1}{2}}  \nabla v\Big\|_{L_t^2L_x^2(I_j)}^{2-p+\theta_0}\notag\\ &\qquad{}+ \|\frac{v}{|x|}\|_{L_t^\infty L_x^2(I_j)}^{p-1-\theta_0}\cdot \Big\| |x|^{-\frac{3}{2}}  v \Big\|_{L_t^2L_x^2(I_j)}^{2-p+\theta_0}\Bigr) \notag\\
	&\times   \Big\||x|^{-\frac{3}{2}} v\Big\|_{L_{t,x}^2(I_j)}^{1-\theta_0}\cdot\Big\| |x|^{-s_c}w\Big\|_{L_t^\infty L_x^{2}(I_j)}^{\theta_0}\cdot\Big\| |x|^{\frac{d-1}{2}-s_c}w\Big\|_{L_t^2L_x^{\infty}(I_j)}^{p-1}\notag\\ &\qquad{}\times \Big\| |x| ^{(s_c-1)\theta_0}\Big\|_{L_{t,x}^\infty(I_j)}
	\notag \\ 
	\lesssim &\eps^{p-1+\theta_0}\cdot \left(\|  \nabla v\|_{L_t^\infty L_x^2}^{p-1-\theta_0}+\|  \frac{v}{|x|}\|_{L_t^\infty L_x^2}^{p-1-\theta_0}\right )\cdot  \AT^{\frac{3-p}{2}}  \sum_{j \ge 0} \Big\||x|^{(s_c-1)\theta_0}\Big\|_{L_{t,x}^\infty(I_j)} \notag
	\\\lesssim & \eps^{p-1+\theta_0}\cdot K^{(s_c-1)\theta_0} E_T^{\frac{p-1-\theta_0}{2}} \cdot  \AT^{\frac{3-p}{2}} .\label{gw-p<2->K}
	\end{align}

	\noindent	\textbf{Interior Region:}  $ |x|\le K$. Now we use 
	\[|F| \lesssim |v|^{1+\theta_0}|w|^{p-1-\theta_0}.\]
	\begin{equation}\label{gw-p<2-<K}
	\begin{aligned}
	& \sum_{j\leq 0}\iint_{I_j}|F|\Big(|\nabla v|+ \frac{|v|}{|x|}\Big)\ud x\ud t	\\
	\lesssim&
	\sum_{j \le 0}
	\Bigl(\| \nabla v\|_{L_t^\infty L_x^2(I_j)}^{p-1-\theta_0}\cdot \Big\| |x|^{-\frac{1}{2}}  \nabla v\Big\|_{L_t^2L_x^2(I_j)}^{2-p+\theta_0}+\|\frac{v}{|x|}\|_{L_t^\infty L_x^2(I_j)}^{p-1-\theta_0}\cdot \Big\| |x|^{-\frac{3}{2}}  v \Big\|_{L_t^2L_x^2(I_j)}^{2-p+\theta_0}\Bigr)\\
	& \times  \Big\||x|^{-\frac{3}{2}} v\Big\|_{L_{t,x}^2(I_j)}\cdot\Big\| |x|^{\frac{d-2}{2}}v\Big\|_{L_{t,x}^{\infty}(I_j)}^{\theta_0}\cdot\Big\| |x|^{\frac{d-1}{2}-s_c}w\Big\|_{L_t^2 L_x^{\infty}(I_j)}^{p-1-\theta_0}  
	\cdot \| |x|^{(1-s_c)\theta_0}\|_{L_{t,x}^\infty(I_j)}  \\
&\lesssim \eps^{p-1-\theta_0}
 E_T^{\frac{p-1-\theta_0}{2}} E_T^{\frac{\theta_0}{2}}
 \AT^{\frac{3-p+\theta_0}{2}}
 \sum_{j\le0}(2^jK)^{(1-s_c)\theta_0}\\
&\lesssim \eps^{p-1-\theta_0}K^{(1-s_c)\theta_0}
 E_T^{\frac{p-1}{2}}\AT^{\frac{3-p+\theta_0}{2}}.
	\end{aligned}
	\end{equation}
With $K=E_T^{-\frac{1}{2(1-s_c)}}$ for $E_T>0$, the interior bound becomes
\[
 \eps^{p-1-\theta_0}E_T^{\frac{p-1-\theta_0}{2}}
 \AT^{\frac{3-p+\theta_0}{2}}
 \le \eps^{p-1-\theta_0}\bigl(E_T+\AT\bigr)
\]
by Young's inequality.

		\noindent\textbf{Case 2: $s_c= \frac{1}{2}$, $d\ge 6$.} Here $p=p_{con}=\frac{d+3}{d-1}$. \\
    We follow the proof of Case~1, using the weighted $L^2_tL^r_x$ estimate for $w$ from Lemma~\ref{lem:modified-WP} with $r$ sufficiently large.
		
	Choose $\theta_0$ as in Case~1 and fix $0<\epsilon_0\ll1$. Set $\theta =\frac{\eps_0}{2}\frac{d}{p_{con}-1}=\frac{d(d-1)\eps_0}{8}, \delta=\frac{\eps_0}{2}\frac{d}{p_{con}-1-\theta_0}$.
	
	\noindent	\textbf{Exterior Region:}  $ |x|\ge K$.   We again use $|F| \lesssim |v|^{1-\theta_0}|w|^{p_{con}-1+\theta_0}$ as in Case~1.
	\begin{align}
	& \sum_{j\geq 0}\iint_{I_j}|F|\Big(|\nabla v|+ \frac{|v|}{|x|}\Big)\ud x\ud t \notag \\
	\lesssim &\sum_{j \ge 0}\Bigl(\| \nabla v\|_{L_t^\infty L_x^2(I_j)}^{p_{con}-1-\theta_0-\eps_0}\cdot \Big\| |x|^{-\frac{1}{2}}  \nabla v\Big\|_{L_t^2L_x^2(I_j)}^{2-p_{con}+\theta_0+\eps_0}\notag\\
&\qquad{}+\|\frac{v}{|x|}\|_{L_t^\infty L_x^2(I_j)}^{p_{con}-1-\theta_0-\eps_0}\cdot \Big\| |x|^{-\frac{3}{2}}  v \Big\|_{L_t^2L_x^2(I_j)}^{2-p_{con}+\theta_0+\eps_0}\Bigr) \notag\\
		&\times  \Big\||x|^{-\frac{3}{2}} v\Big\|_{L_{t,x}^2(I_j)}^{1-\theta_0-\eps_0}\cdot \||x|^{\frac{d-2}{2}}v\|_{L^\infty_{t,x}(I_j)}^{\epsilon_0}\notag\\
&\qquad\times\Big\| |x|^{-\frac{1}{2}}w\Big\|_{L_t^\infty L_x^{2}(I_j)}^{\theta_0} \cdot\Big\| |x|^{\frac{d-2}{2}-\theta}w\Big\|_{L_t^2L_x^{\frac{d}{\theta}}(I_j)}^{p_{con}-1}
		\cdot\Big\| |x|^{-\frac{1}{2}\theta_0}\Big\|_{L_{t,x}^\infty(I_j)}
	\notag \\ 
	\lesssim & \eps^{p_{con}-1+\theta_0}\cdot K^{-\frac{1}{2}\theta_0} E_T^{\frac{p_{con}-1-\theta_0}{2}} \cdot  \AT^{\frac{3-p_{con}}{2}} .\label{gw-pcon->K}
	\end{align}
	The parameter $\eps_0$ provides room for the weighted estimate of $w$.

	\noindent	\textbf{Interior Region:}  $ |x|\le K$. Now we use 
$|F| \lesssim |v|^{1+\theta_0}|w|^{p_{con}-1-\theta_0}.$
	Then we have	
	\begin{equation}\label{gw-pcon-<K}
	\begin{aligned}
	& \sum_{j\leq 0}\iint_{I_j}|F|\Big(|\nabla v|+ \frac{|v|}{|x|}\Big)\ud x\ud t	\\
	\lesssim&
	\sum_{j \le 0}
	\Bigl(\| \nabla v\|_{L_t^\infty L_x^2(I_j)}^{p_{con}-1-\theta_0-\eps_0}\cdot \Big\| |x|^{-\frac{1}{2}}  \nabla v\Big\|_{L_t^2L_x^2(I_j)}^{2-p_{con}+\theta_0+\eps_0}\\
&\qquad{}+\|\frac{v}{|x|}\|_{L_t^\infty L_x^2(I_j)}^{p_{con}-1-\theta_0-\eps_0}\cdot \Big\| |x|^{-\frac{3}{2}}  v \Big\|_{L_t^2L_x^2(I_j)}^{2-p_{con}+\theta_0+\eps_0}\Bigr)\\
	& \times     \Big\||x|^{-\frac{3}{2}} v\Big\|^{1-\eps_0}_{L_{t,x}^2(I_j)}\cdot\Big\| |x|^{\frac{d-2}{2}}v\Big\|_{L_{t,x}^{\infty}(I_j)}^{\theta_0+\eps_0}\\
&\qquad\cdot\Big\| |x|^{\frac{d-2}{2}-\delta}w\Big\|_{L_t^2 L_x^{\frac{d}{\delta}}(I_j)}^{p_{con}-1-\theta_0} \cdot \| |x|^{\frac{1}{2} \theta_0}\|_{L_{t,x}^\infty(I_j)}\\
		&\lesssim \eps^{p_{con}-1-\theta_0}\cdot K^{\frac{1}{2}\theta_0}E_T^{\frac{p_{con}-1}{2}}  \AT^{\frac{3-p_{con}+\theta_0}{2}}.
	\end{aligned}
	\end{equation}
	\noindent\textbf{Case 3: $s_c=\frac{1}{2}$, $d=5$.}\\
		\textbf{Exterior Region:}  $ |x|\ge K$. 
\begin{equation}\label{gw-pcon-5->K}
\aligned
&\sum_{j\geq 0}\int\int_{I_j}|F|\Big(|\nabla v|+ \frac{|v|}{|x|}\Big)\ud x\ud t
\\&\lesssim\sum_{j\ge 0} \Big\| |x|^{-\frac{1}{3}} v\Big\|_{L_{t,x}^3(I_j)} \cdot\Big\| |x|^{-\frac{1}{2}}\nabla v\Big\|_{L_{t,x}^2(I_j)}^{\frac{1}{3}} \| \nabla v\|_{L_t^\infty L_x^2}^{\frac{2}{3}}\\
&\qquad\cdot \||x|w\|_{L_t^2L_x^{10}} \cdot\| |x|^{-\frac{1}{2}}\|_{L_t^\infty L_x^{15}(I_j)}
\\& \lesssim \eps \cdot \AT^{\frac{1}{2}}  E_T^{\frac{1}{3}} K^{-\frac{1}{6}}.
\endaligned
\end{equation}
\textbf{Interior Region:}  $ |x|\le K$. For a suitable $\theta_0\in(0,1)$, we argue as in the proof of \eqref{gw-pcon-<K}.

		\par\noindent\textbf{Case 4: $s_c=\frac{1}{2}$, $d=4$.}\par\nopagebreak[4]
	\noindent \textbf{Exterior Region: $|x|\ge K$}  
	For any fixed $0<\kappa< \frac{2}{5},$
	\begin{equation}\label{eq:7/3}
	\aligned
	&\sum_{j\geq 0}\int\int_{I_j}|F|\Big(|\nabla v|+ \frac{|v|}{|x|}\Big)\ud x\ud t
	\\&\lesssim E_T^{\frac{2}{5}} \AT^{\frac{1}{2}}
	\sum_{j\ge 0}  \| |x|^{\frac{1}{2}} w\|_{L_t^2 L_x^{10}(I_j)}\\& \lesssim  E_T^{\frac{2}{5}} \AT^{\frac{1}{2}}\sum_{j \ge 0} \| |x|^{1-\kappa}w\|_{L_t^2L_x^{\frac{4}{\kappa}}}\cdot \| |x|^{\kappa-\frac{1}{2}}\|_{L_t^\infty L_x^{\frac{20}{2-5\kappa}}(I_j)}
	\\& \lesssim  \eps \cdot K^{-\frac{1}{10}}E_T^{\frac{2}{5}} \AT^{\frac{1}{2}} .
	\endaligned
	\end{equation} 
	
	\noindent \textbf{Interior Region: $|x|\le K$}	  
	\begin{equation}\label{Morawetz-case-4I}
	\aligned
	\sum_{j\leq 0}\iint_{I_j}&|F|\Big(|\nabla v|+ \frac{|v|}{|x|}\Big)\ud x\ud t
	\\
	\lesssim & \epsilon \AT^{\frac{1}{2}} \sum_{j\leq 0 } \Big\||x|^{\frac{3}{8}}v\Big\|^{\frac{4}{3}}_{L_t^\infty L_x^{\frac{16}{3}}( I_j)}\\
	\lesssim & \epsilon \AT^{\frac{1}{2}}  \sum_{j\leq 0 } \Big\||x|^{\frac{1}{8}}\Big\|^{\frac{4}{3}}_{L_{t,x}^\infty( I_j)} \||x|^{\frac{1}{4}}v\|_{L^\infty_tL_x^{\frac{16}{3}}}^{\frac{4}{3}}\\
	\lesssim & \epsilon \AT^{\frac{1}{2}}  \Big(\sup_{t\in [0,T]}E(v(t))\Big)^{\frac{2}{3}} K^{\frac{1}{6}}.
	\endaligned
	\end{equation}

\Needspace{5\baselineskip}	\noindent \textbf{Case 5: $\frac{1}{2}<s_c<1$, $4\le d\le5$.}\par\nopagebreak[4]

	\noindent\textbf{Exterior Region: $|x|\ge K$}  
	\begin{equation}\label{Morawetz-case-3I}	
\aligned
&\sum_{j\geq 0}\int\int_{I_j}|F|\Big(|\nabla v|+ \frac{|v|}{|x|}\Big)\ud x\ud t
\\
	\lesssim &\sum_{j \ge 0} \left(\| \nabla v \|_{L_t^\infty L_x^2(I_j)}^{\frac{2(p-1)}{p+1}}
	\cdot\| \frac{\nabla v}{|x|^\frac{1}{2}} \|_{L_{t,x}^2(I_j)}^{\frac{3-p}{p+1}} + \| \frac{v}{|x|}  \|_{L_t^\infty L_x^2(I_j)}^{\frac{2(p-1)}{p+1}}
	\cdot\|\frac{v}{|x|^\frac32} \|_{L_{t,x}^2(I_j)}^{\frac{3-p}{p+1}}
	\right)
 \\ &\times	 \| |x|^{\frac{1}{2}} w\|_{L_t^2 L_x^{\frac{2(p+1)}{3-p}}(I_j)}	\| |x|^{-\frac{1}{p+1}} v\|_{ L_{t,x}^{p+1}(I_j)}^{p-1}	
 \\
	\lesssim &  E_T^{\frac{p-1}{p+1}} \AT^{\frac{3-p}{2(p+1)}+\frac{p-1}{p+1}} \sum_{j\ge 0}  \| |x|^{\frac{1}{2}} w\|_{L_t^2 L_x^{\frac{2(p+1)}{3-p}}(I_j)} \\
	\lesssim & E_T^{\frac{p-1}{p+1}}\AT^{\frac{1}{2}} \sum_{j\ge 0}  \| |x|^{\frac{d-1}{2}-s_c} w\|_{L_t^2 L_x^{\infty}}
	\||x|^{s_c-\frac{d-2}{2}}\|_{L^\infty_t L^{\frac{2(p+1)}{3-p}}_x(I_j)}\\
	\lesssim & 
	\epsilon E_T^{\frac{p-1}{p+1}} \AT^{\frac{1}{2}} K^{\Big(d-\frac{2(p+1)}{p-1}\Big)\frac{(3-p)}{2(p+1)}}.
\endaligned
	\end{equation}
		\noindent \textbf{Interior Region: $|x|\le K$}	  
	\begin{align}
	& \sum_{j\leq 0}\iint_{I_j}|F|\Big(|\nabla v|+ \frac{|v|}{|x|}\Big)\ud x\ud t
	\notag
	\\ \lesssim &\sum_{j \le 0} \left(\|  \frac{\nabla v}{|x|^\frac{1}{2}}\|_{L_{t,x}^2(I_j)} + \| \frac{ v}{|x|^{\frac32}}\|_{L_{t,x}^2(I_j)}
	\right)\cdot\Big\||x|^{\frac{1}{2(p-1)}}v\Big\|^{p-1}_{L_t^\infty L_x^{\frac{2d(p-1)}{1+2s_c}}( I_j)}\|w\|_{L_t^2L_x^{\frac{2d}{d-1-2s_c}}(I_j)}\notag
	\\
	\lesssim & \epsilon \AT^\frac{1}{2} \sum_{j\leq 0 } \Big\||x|^{\frac{1}{2(p-1)}}v\Big\|^{p-1}_{L_t^\infty L_x^{\frac{2d(p-1)}{1+2s_c}}( I_j)}\notag\\
	\lesssim & \epsilon \AT^\frac{1}{2}  \sum_{j\leq 0 } \Big\||x|^{\frac{s_c+1}{p-1}-\frac{d-2}{2}}\Big\|^{p-1}_{L_{t,x}^\infty( I_j)}\cdot\||x|^{\frac{d-2}{2}-\frac{2s_c+1}{2(p-1)}}v\|_{L^\infty_tL_x^{\frac{2d(p-1)}{1+2s_c}}}^{p-1}
	\notag\\
	\lesssim & \epsilon \AT^\frac{1}{2}  E_T^{\frac{p-1}{2}} K^{s_c+1-\frac{(d-2)(p-1)}{2}}.
	\end{align}
		
In Cases 1--5, combine the two bounds and take 
$ K=E_T^{-\frac{1}{2(1-s_c)}}$.
In Cases~1 and~2, both $p-1-\theta_0$ and $p-1+\theta_0$ are positive.
Given $\delta$ in \eqref{est:M-goal}, choose $0<\epsilon\le1$ so that
$C\epsilon^{p-1-\theta_0}\le\delta$ in these two cases.
Applying Young's inequality and taking $\epsilon$ sufficiently small in each case gives
\begin{align}
 \iint_{[0,T]\times \RR^d}|F|\Big(|\nabla v|+ \frac{|v|}{|x|}\Big)\ud x\ud t
\le \delta\bigl(\AT+E_T\bigr).
\end{align}

\noindent\textbf{Case 6: $\frac{1}{2}<s_c<1$, $d=3$.}\\
For $3<p<5$, we have
\begin{equation}\label{Morawetz-case-3Ill}
\begin{aligned}
&\int_0^T\!\!\int_{\mathbb R^3}
|v|^{p-1}|w|
\left(|\nabla v|+\frac{|v|}{|x|}\right)\,\ud x\,\ud t\\
&\lesssim
\left\||x|^{\frac{3(5-p)}{2(p+3)}}w\right\|_{L_t^2L_x^\infty}
\| \nabla v\|_{L_t^\infty L_x^2}
\left\||x|^{\frac{4}{p+3}}v\right\|_{L_{t,x}^\infty}^{\frac{p-3}{2}}
\Big\| |x|^{-\frac{1}{p+1}} v\Big\|_{L_{t,x}^{p+1}}^{\frac{p+1}{2}}
\\
&\lesssim
\eps \cdot
E_T^{\frac{1}{2}+\frac{p-3}{p+3}}
\mathcal A(T)^{\frac{1}{2}} \lesssim \eps \AT +\eps E_T^{1+\frac{2(p-3)}{p+3}}.
\end{aligned}
\end{equation}
Since $\frac{1}{2}<1-\frac{3(5-p)}{2(p+3)}<s_c$, we have \[
\begin{aligned}
\bigl\||x|^{\frac{3(5-p)}{2(p+3)}}w\bigr\|_{L_t^2L_x^\infty}
&\lesssim \|w_0\|_{\dot{H}^{1-\frac{3(5-p)}{2(p+3)}}}  +
\|w\|_{L_{t,x}^{2(p-1)}}^{p-1}
\bigl\||x|^{\frac{3(5-p)}{2(p+3)}}w\bigr\|_{L_t^2L_x^\infty}.
\\& \lesssim\|w_0\|_{\dot{H}^{s_c}}  +
\|w\|_{L_{t,x}^{2(p-1)}}^{p-1}
\bigl\||x|^{\frac{3(5-p)}{2(p+3)}}w\bigr\|_{L_t^2L_x^\infty}.
\end{aligned}
\]
Therefore we can deduce 
$
\bigl\||x|^{\frac{3(5-p)}{2(p+3)}}w\bigr\|_{L_t^2L_x^\infty} \lesssim \eps.\\
$
\noindent\textbf{Case 7: $s_c=\frac{1}{2}$, $d=3$, $p=3$.}

The cutoff gives the pointwise bounds
$
 F=3v^2w+O(|v||w|^2).
$

\medskip
\noindent\textbf{Interior region.}
 By H\"older's inequality and \eqref{def:AT},
\begin{equation}\label{est:cubic-interior}
\begin{aligned}
 &\int_0^T\int_{|x|\le K}|F|
 \left(|\nabla v|+\frac{|v|}{|x|}\right)\ud x\ud t\\
 &\quad\lesssim
 \|v\|_{L_t^\infty L_x^6}^2\|w\|_{L_t^2L_x^6}
 K^{\frac{1}{2}}\mathcal A(T)^{\frac{1}{2}}
 \lesssim\epsilon E_T^{\frac{1}{2}}\mathcal A(T)^{\frac{1}{2}}.
\end{aligned}
\end{equation}

\medskip
\noindent\textbf{Exterior region.}
In the signed sum of \eqref{error-in}, \eqref{error-out} and
\eqref{error-pl}, we suppress the Morawetz factor $1+\min\{|x|/R,1\}$.
By Hardy's inequality and interpolation between $L^2$ and $\dot H^1$,
it is a bounded multiplier on $\dot H^{\frac{1}{2}}$ uniformly in $R$.
Its radial derivative is bounded by $|x|^{-1}$, so the resulting term
is controlled by the estimate for $v/|x|$ below.

For the terms with $j\ge0$, by using Hardy's inequality 
\[
 \int_0^T\int_{\RR^3}|v||w|^2
 \left(|\nabla v|+\frac{|v|}{|x|}\right)\ud x\ud t
 \lesssim E_T\|w\|_{L_t^2L_x^6}^2\lesssim\epsilon^2 E_T.
\]
For the leading term, integration by parts at fixed $t$ gives
\begin{align*}
 &3\int_{\RR^3}\varphi_j v^2w
 \left(\partial_rv+\frac{v}{|x|}\right)\ud x\\
 &\quad=-\int_{\RR^3}\varphi_j v^3\partial_rw\ud x
 +\int_{\RR^3}\left(\frac{\varphi_j}{|x|}
 -\partial_r\varphi_j\right)v^3w\ud x .
\end{align*}
Since $|\partial_r\varphi_j|\lesssim |x|^{-1}$ and the annuli have
finite overlap, the second terms contribute at most a constant times
\begin{align*}
 \int_0^T\int_{\RR^3}\frac{|v|^3|w|}{|x|}\ud x\ud t\lesssim
 \big\||x|^{-\frac{1}{4}}v\big\|_{L_{t,x}^4}^2
 \big\||x|^{-\frac{1}{2}}v\big\|_{L_t^\infty L_x^3}
 \|w\|_{L_t^2L_x^6}
 \lesssim\epsilon\mathcal A(T)^{\frac{1}{2}}E_T^{\frac{1}{2}}.
\end{align*}

To estimate the first term, fix $t$ and set
\[
 g_j=(\varphi_{j-1}+\varphi_j+\varphi_{j+1})v.
\]
 Integrating the radial derivative
of $|g_j|^3$ and applying Cauchy--Schwarz gives
\[
 \|g_j\|_{L^\infty}^3
 \lesssim (2^jK)^{-2}\int_{\RR^3}|g_j|^2|\nabla g_j|\ud x
 \lesssim (2^jK)^{-2}\|g_j\|_{L^4}^2\|\nabla g_j\|_{L^2}.
\]
By interpolation,
\begin{subequations}
\begin{equation}\label{est:cubic-annulus}
\begin{aligned}
 \|g_j^3\|_{\dot H^{\frac{1}{2}}}
 &\lesssim \|g_j^3\|_{L^2}^{\frac{1}{2}}
             \|\nabla(g_j^3)\|_{L^2}^{\frac{1}{2}}\\
 &\lesssim \|g_j\|_{L^\infty}^{\frac{3}{2}}\|g_j\|_{L^4}
             \|\nabla g_j\|_{L^2}^{\frac{1}{2}}\\
 &\lesssim (2^jK)^{-1}\|g_j\|_{L^4}^2\|\nabla g_j\|_{L^2}\\
 &\lesssim \frac{\|\nabla v\|_2}{\sqrt{2^jK}}
 \left(\int_{I_j}\frac{|v|^4}{|x|}\ud x\right)^{\frac{1}{2}}.
\end{aligned}
\end{equation}
We use duality, Cauchy--Schwarz in $j$ and the finite
overlap of the enlarged annuli to obtain
\begin{equation}\label{est:cubic-exterior}
\begin{aligned}
 &\int_0^T\left|\sum_{j\ge0}\int_{\RR^3}
 \varphi_j v^3\partial_rw\ud x\right|\ud t\\
 &\quad\le\int_0^T\sum_{j\ge0}
 \|g_j^3\|_{\dot H^{\frac{1}{2}}}
 \|\varphi_j\partial_rw\|_{\dot H^{-\frac{1}{2}}}\ud t\\
 &\quad\lesssim\int_0^T E(v(t))^{\frac{1}{2}}
 \left(\int_{\RR^3}\frac{|v|^4}{|x|}\ud x\right)^{\frac{1}{2}}
 \mathcal B_K(t)\ud t\\
 &\quad\leq \delta\mathcal A(T)
 +C_\delta\int_0^T E(v(t))\mathcal B_K^2(t)\ud t .
\end{aligned}
\end{equation}
The same estimate holds with $(\partial_rw,\mathcal B_K)$
replaced by $(\partial_tw,\mathcal C_K)$.

Fixing $\delta$ sufficiently small and then taking $\epsilon$ small,
we absorb the terms containing $\mathcal A(T)$ in the Morawetz identity.
This gives
\begin{equation}\label{est:cubic-morawetz}
 \mathcal A(T)\lesssim E_T+
 \int_0^T E(v(t))\mathcal B_K^2(t)\ud t .
\end{equation}
\end{subequations}
Taking $K=E_T^{-1}$ proves the last line of \eqref{est:uniformMorawetz}.

\medskip
Write $\partial_{t,r}=(\partial_t,\partial_r)$. For the linear part
of $w$ in \eqref{e-high}, Lemma~\ref{lem:Morawetz} gives
\[
 \|\varphi_j\partial_{t,r}S_V(t)(w_0,w_1)\|_{L_t^2L_x^2}
 \lesssim (2^jK)^{\frac{1}{2}}\|(w_0,w_1)\|_{\dot{\mathcal H}^1}.
\]
Since $|\nabla\varphi_j|\lesssim |x|^{-1}$, integration by parts,
Hardy's inequality and Corollary~\ref{weighted_L2_endpoint} give
\begin{align*}
 \|\varphi_j\partial_r S_V(t)(w_0,w_1)\|_{L_t^2\dot H^{-1}}
 &\lesssim \|S_V(t)(w_0,w_1)\|_{L_t^2L_x^2(|x|\le 2^{j+1}K)}\\
 &\lesssim (2^jK)^{\frac{1}{2}}
 \bigl(\|w_0\|_2+\|w_1\|_{\dot H^{-1}}\bigr).
\end{align*}
The estimate for $\partial_t$ follows similarly by applying
Lemma~\ref{lem:Morawetz} and Hardy's inequality to
$S_V(t)(-\mathcal L_V^{-1}w_1,w_0)$. We now prove this  estimate for solution $w$ in 
\eqref{e-high}
\begin{equation}\label{est:cubic-local}
\begin{aligned}
 &\|\varphi_j\partial_{t,r}w\|_{L_t^2([0,T];\dot H^{-\frac{1}{2}})}\\
 &\quad\lesssim \min\{2^jK,T\}^{\frac{1}{2}}
 \left(\|(w_0,w_1)\|_{\dot{\mathcal H}^{\frac{1}{2}}}
 +\big\|\chi(u/w)|u|^2u\big\|_{L_{t,x}^{\frac{4}{3}}}\right)\\
 &\quad\lesssim \min\{2^jK,T\}^{\frac{1}{2}}
 \left(\epsilon+\|w\|_{L_{t,x}^4}^3\right)
 \lesssim \epsilon\min\{2^jK,T\}^{\frac{1}{2}}.
\end{aligned}
\end{equation}
Here we used the cutoff property, \eqref{w-data} and
\eqref{est:modified-w2}. Summing over the annuli in \eqref{de:BK} gives
\begin{equation}\label{est:cubic-log}
\begin{aligned}
 &\int_0^T\bigl(\mathcal B_K^2(t)+\mathcal C_K^2(t)\bigr)\ud t
 \lesssim\epsilon^2\sum_{j\ge0}\min\left\{1,\frac{T}{2^jK}\right\}\\
 &\quad\lesssim\epsilon^2
 \left(\sum_{\substack{j\ge0\\2^jK\le T}}1
 +\sum_{\substack{j\ge0\\2^jK>T}}\frac{T}{2^jK}\right)
 \lesssim\epsilon^2\ln\left(1+\frac{T}{K}\right).
\end{aligned}
\end{equation}
Together with Cases~1--6, this completes the proof.
\end{proof}

Now we can   adapt the proof of Proposition~\ref{essential prop} to  give the energy bound for $v$, provided $\vec{v}(t)\in \HLRd$.
\begin{proposition}\label{prop:UniformE}
	Let $w$ be as in Lemma~\ref{lem:modified-WP}, and suppose that $v=u-w$ satisfies \eqref{e-low} with $\vec{v}(t)\in \HLRd$. Then, for $d\ge 3$ and $p\neq 3$, we have
	\begin{equation}
	\sup_{t\in [0,T]}E(v(t))\lesssim E(v(0)). \label{eq:UniformE}
	\end{equation}
	For $d=3,p=3$, we have 
	\begin{equation}
	\sup_{t\in [0,T]}E(v(t))\lesssim E(v(0))(1+T)^{C\eps}, \label{eq:UniformE-cubic}
	\end{equation}
	with implicit constants independent of $T$.
\end{proposition}
\begin{proof} Recall that $v$ satisfies the equation 
	\[ \square v +Vv+|v|^{p-1}v+F  = 0\]
	with $F=\left(1-\chi\left( \frac{v+w}{w}\right) \right)|v+w|^{p-1}(v+w)-|v|^{p-1}v $. 
	Choose $T_1\in [0,T]$ such that $E(v(T_1))=E_T$. We have 
	\begin{equation}\label{v_t}
	E(v(T_1))-E(v(0))=\int_0^{T_1}\frac{\ud}{\ud t}E(v(t))\ud t=  -\int_0^{T_1}\int v_t \cdot  F \ud x \ud t. 
	\end{equation}
    The error has the same form as in \eqref{est:error-control}, with $v_t$ in place of $\nabla v$. For $d\ge4$, arguing as in Proposition~\ref{essential prop}, we obtain
	\begin{align}
	| E(v(T_1))-E(v(0)) |\lesssim   \delta [\mathcal{A}(T_1) +\sup_{[0,T_1]}E(v(t))] 
	\lesssim \delta  E(v(T_1)).
	\end{align}
    The second inequality uses \eqref{est:uniformMorawetz}. Hence
	\[\sup_{[0,T]}E(v(t))=  E(v(T_1))\lesssim E(v(0)).\]
    The implicit constants are independent of $T$.
	For $d=3,3<p<5$,
	we have 
	$$
E_T \le E(v(0))+C\eps E_T^{1+\frac{2(p-3)}{p+3}}.
	$$
    Choose $\eps$ sufficiently small that $C\eps(2E(v(0)))^{\frac{2(p-3)}{p+3}}\ll1$. A bootstrap argument then gives $E_T\lesssim E(v(0))$.

For $d=3$ and $p=3$, we may assume $E_T>0$. Fix $K=E_T^{-1}$
on every initial subinterval $[0,t]\subset[0,T]$. We apply Case~7
of Proposition~\ref{essential prop} to \eqref{v_t}. In the exterior
region, integrating $3v^2v_t w$ by parts in time gives the term
in \eqref{est:cubic-exterior} with $\partial_tw$ in place of
$\partial_rw$. At either endpoint,
\[
 \left|\sum_{j\ge0}\int_{\RR^3}\varphi_j v^3 w\ud x\right|
 \leq\|v\|_4^2\|v\|_6\|w\|_3\lesssim\epsilon E(v).
\]
Thus \eqref{est:cubic-interior} and \eqref{est:cubic-exterior} give
\begin{align*}
 E_T\le E(v(0))+C\epsilon E_T+(C\epsilon+\delta)\mathcal A(T)+C_\delta\int_0^T E(v(t))\mathcal C_K^2(t)\ud t .
\end{align*}
We can use \eqref{est:cubic-morawetz} with the
same $K$. Absorbing the small terms yields
\[
 E_T\lesssim E(v(0))+
 \int_0^t E(v(t))
 \bigl(\mathcal B_K^2(t)+\mathcal C_K^2(t)\bigr)\ud t.
\]
Gronwall's inequality and \eqref{est:cubic-log},  we obtain
\[
 E_T\lesssim E(v(0))(1+T)^{C\epsilon}.
\]
This implies \eqref{eq:UniformE-cubic}.
\end{proof}

\subsection{Regularity of $v$}\label{subsec:regularity-v}
In Lemma~\ref{lem:uniformbound}, the data
$\vec v(0)=P_{<1}\vec u(0)$ belong to
$\dot{\mathcal H}^{s_c}\cap\dot{\mathcal H}^1$.
We show that this regularity persists on a short interval.

\begin{lemma}\label{lem:regularity-v-uniqueness}
Let $u$ be a radial solution of \eqref{NLWV} on $[0,T]$ given by the
local theory, and let $w$ be as in Lemma~\ref{lem:modified-WP}.
Set $v=u-w$. If $\vec v(0)\in\dot{\mathcal H}^1$, there exits $\delta>0$, such that
\[
 \vec v\in C([0,T_*];\dot{\mathcal H}^1\cap \dot{\mathcal H}^{s_c}),\qquad
 T_*=\min\left\{T,\delta\|\vec v(0)\|_{\dot{\mathcal H}^1}^{-\frac{1}{1-s_c}}\right\}.
\]
\end{lemma}
\begin{proof}
See Appendix~\ref{Appendix:WPtheory}.
\end{proof}

\subsection{Proof of Lemma~\ref{lem:uniformbound}} 
Finally, we can give the proof of  Lemma~\ref{lem:uniformbound}.  
\begin{proof} 
Since $\vec v(0)=P_{<1}\vec u(0)\in\dot{\mathcal H}^1$,
Lemma~\ref{lem:regularity-v-uniqueness} gives
\[
 \vec v\in C([0,T_*];\dot{\mathcal H}^1\cap\dot{\mathcal H}^{s_c}).
\]
Whenever this regularity holds on $[0,t_1]$ with $t_1<T$, (A4) and
Proposition~\ref{prop:UniformE} applied on the entire interval $[0,t_1]$ give
\begin{equation}\label{pf-lem56-bound}
   \|\vec v(t_1)\|_{\dot{\mathcal H}^1}^2
 \lesssim E(\vec v(t_1))
 \lesssim\begin{cases}
E(\vec v(0)) & (d,p)\ne(3,3),\\[4pt]
 \displaystyle E(\vec v(0))(1+T)^{C\epsilon}, & (d,p)=(3,3).
 \end{cases}  
\end{equation}
We now consider the problem starting at $t_1$, with data $\vec v(t_1)$ and the same $w$. Using Lemma~\ref{lem:regularity-v-uniqueness} and \eqref{pf-lem56-bound}, we can extend the solution to the next interval $[t_1,t_1+t_2]$. Repeating this procedure finitely many times, we observe that, as long as $\sum_i t_i<T$, Lemma~\ref{lem:regularity-v-uniqueness} guarantees that the $t_i$ can always be chosen with a fixed lower bound. Hence, after finitely many steps, we obtain
$\vec v\in C([0,T];\dot{\mathcal H}^1\cap\dot{\mathcal H}^{s_c})$.
Applying Proposition~\ref{prop:UniformE} on $[0,T]$ now yields
\eqref{est:uniformboundE} or \eqref{est:uniformboundE-cubic}.
 


\end{proof}

\section{Scattering}\label{sec:scattering}
\noindent
In this section, we consider equation \eqref{NLW}  and use hyperbolic coordinates to prove scattering for the global solution constructed in Section~\ref{sec:gwp}.

\begin{lemma}{\rm(Scattering)}\label{spacetime-bound}
	Let $u$ be a global solution to \eqref{NLW} satisfying the spacetime bound 
	\begin{equation}
	\|u\|_{L_{t,x}^{\frac{(d+1)(p-1)}{2}}(I \times \RR^d)} < \infty. \label{eq:scattering-norm}\end{equation}
	If $I=[T_0,+\infty)$,
    then $u$ scatters forward in time. If $I=(-\infty,T_0]$, then $u$ scatters backward in time. Here $T_0\in\RR$ is arbitrary.
\end{lemma}
\begin{proof}
   See Appendix~\ref{Appendix:WPtheory}. 
\end{proof}


It therefore suffices to establish \eqref{eq:scattering-norm}.
By the dominated convergence theorem, there exists $R=R(\epsilon)<\infty$ such that
\begin{equation}
\| S_{V_a}(t)(u_{0}, u_{1}) \|_{L_{t,x}^{\frac{(p-1)(d+1)}{2}}(|x| \geq R + |t|)} < \epsilon.
\end{equation}
For a global solution $u$ to \eqref{NLW}, finite propagation speed and the small-data theory then give
\begin{equation}
\| u \|_{L_{t,x}^{\frac{(p-1)(d+1)}{2}}(|x| \geq R + |t|)} \lesssim \epsilon.
\end{equation}
After rescaling the data via the transformation
\begin{equation}\label{scale}
(u_{0}(x), u_{1}(x)) \mapsto \bigl((2R)^{\frac{2}{p-1}}u_{0}(2 R x), (2 R)^{\frac{p+1}{p-1}} u_{1}(2R x)\bigr),
\end{equation}
we obtain
\begin{equation}\label{outside light cone}
\| u \|_{L_{t,x}^{\frac{(p-1)(d+1)}{2}}(|x| \geq \frac{1}{2} + |t|)} \lesssim \epsilon.
\end{equation}
After the time translation $t\rightarrow t-1$, this becomes 
\begin{equation}\label{outsider after translation}
\| u \|_{L_{t,x}^{\frac{(p-1)(d+1)}{2}}(\{(t,x):t\ge1,\ |x|\ge t-\frac12\})} \lesssim \epsilon.
\end{equation}
It remains to show that the quantity
\begin{equation}\label{inside after translation}
\| u \|_{L_{t,x}^{\frac{(p-1)(d+1)}{2}}(\{(t,x):t\ge T_0,\ |x|\le t-\frac12\})}
\end{equation}
is finite for some $T_0\geq1$.

Inside the cone, define
\begin{equation}\label{hyperbolic transform}
\tilde{u}(\tau, s) = \left( \frac{e^{\tau} \sinh s}{s}\right) ^{\frac{d-1}{2}} u(e^{\tau} \cosh s, e^{\tau} \sinh s).
\end{equation}
Following \cite{Shen3}, we express this transformation as a composition.
\noindent
We define $\mathbf{T}_1$ and $\mathbf{T}_2$ by
\begin{align}
\left(\mathbf{T}_1 u\right)(t,|x|)&=|x|^{\frac{d-1}{2}} u(t, x),\\
\left(\mathbf{T}_2 w\right)( \tau,s)&=w\left(e^\tau \cosh s, e^\tau \sinh s\right).
\end{align}
Then
$$
\tilde{u}(\tau,s)=\mathbf{T}_1^{-1} \circ \mathbf{T}_2 \circ \mathbf{T}_1u.
$$
These two transformations satisfy the intertwining identities
\begin{align}
\left(\partial_t^2-\partial_r^2+\frac{\lambda_{d}}{r^2}\right) \circ \mathbf{T}_1&=\mathbf{T}_1 \circ\left(\partial_t^2-\Delta_x\right),\\
\left(\partial_\tau^2-\partial_s^2\right) \circ \mathbf{T}_2&=e^{2 \tau} \mathbf{T}_2 \circ\left(\partial_t^2-\partial_r^2\right).
\end{align}
Set
$$
V_{a,h}(s)=\frac{a+\lambda_d}{\sinh ^2 s}-\frac{\lambda_{d}}{s^2}, \quad \gamma_{d, p}=\frac{(d-1)(p-1)}{2}-2,\quad \kappa_{d,p}=\frac{(d^2-1)(p-1)}{4}.
$$
As a result, if $u$ is a radial solution to \eqref{NLW}, then 
\begin{align*}
w=\mathbf{T}_1 u,\quad
w_1=\mathbf{T}_2 w,\quad
\tilde{u}=\mathbf{T}_1^{-1}w_1
\end{align*}
satisfy the following equations, respectively.
\begin{equation}
\partial_t^2 w-\partial_r^2 w=-\frac{a+\lambda_{d}}{r^2}w-\frac{1}{r^{\gamma_{d, p}+2}}|w|^{p-1} w,
\end{equation}
\begin{equation}
\partial_\tau^2 w_1-\partial_s^2 w_1=-\frac{a+\lambda_{d}}{\sinh ^2s}w_1-e^{-\gamma_{d, p} \tau} \frac{1}{\sinh ^{\gamma_{d, p}+2} s}\left|w_1\right|^{p-1} w_1,
\end{equation} 
\begin{equation}
\partial_\tau^2\tilde{u}-\partial_s^2 \tilde{u}-\frac{d-1}{s}\partial_s\tilde{u}=\frac{\lambda_{d}}{s^2}\tilde{u}-\frac{a+\lambda_{d}}{\sinh ^2s}\tilde{u}-e^{-\gamma_{d, p} \tau} \left( \frac{s}{\sinh s}\right)^{\gamma_{d, p}+2} \left|\tilde{u}\right|^{p-1} \tilde{u}.
\end{equation} 
\noindent
Define $$\square_{V_{a,h}} =\partial_{\tau}^2-\partial_{s}^2-\frac{d-1}{s}\partial_{s}+V_{a,h}(s).$$ Then $\tilde{u}(\tau,s)$ solves
\begin{equation}\label{e-hyperbolic}
\square_{V_{a,h}}\tilde{u} + e^{-\gamma_{d, p} \tau}\left(\frac{s}{\sinh s}\right)^{\gamma_{d, p}+2}|\tilde{u}|^{p-1} \tilde{u} = 0,
\end{equation}
with
\begin{equation}
\tilde{u}|_{\tau = 0} = \left(\frac{e^{\tau} \sinh s}{s}\right) ^{\frac{d-1}{2}} u(e^{\tau} \cosh s, e^{\tau} \sinh s)\big|_{\tau = 0},
\end{equation}
and
\begin{equation}
\tilde{u}_{\tau}|_{\tau = 0} =\left\lbrace  \partial_{\tau} \left[ \left( \frac{e^{\tau} \sinh s}{s}\right) ^{\frac{d-1}{2}} u(e^{\tau} \cosh s, e^{\tau} \sinh s)\right]\right\rbrace \Big|_{\tau = 0}.
\end{equation}
A change of variables gives
\begin{align}
\begin{split}
&\int_0^{\infty} \int_0^{\infty} e^{-(\kappa_{d,p}-d-1)\tau} |\tilde{u}(\tau, s)|^{\frac{(d+1)(p-1)}{2}}\left(\frac{s}{\sinh s}\right)^{\kappa_{d,p}-(d-1)} s^{d-1} \ud s \ud \tau \label{hyper-scattering norm}\\
&=\int_0^{\infty} \int_0^{\infty} \left|u\left(e^\tau \cosh s, e^\tau \sinh s\right)\right|^{\frac{(d+1)(p-1)}{2}} e^{(d+1) \tau} \sinh^{d-1}s \ud s \ud \tau \\
&=\int_1^{\infty} \int_{t^2-r^2 \geq 1} |u(t, r)|^{\frac{(d+1)(p-1)}{2}} r^{d-1} \ud r \ud t \\
&\geq \int_2^{\infty} \int_{t \geq r+\frac{1}{2}} |u(t, r)|^{\frac{(d+1)(p-1)}{2}} r^{d-1} \ud r\ud t.
\end{split}
\end{align}
Since $u$ is global, local well-posedness gives a finite critical
spacetime norm on a neighborhood of each $t\in[0,2]$. Taking a finite
subcover of $[0,2]$, we obtain
\[
 \|u\|_{S_{s_c}([0,2])}
 =\|u\|_{L_{t,x}^{\frac{(d+1)(p-1)}{2}}([0,2]\times\RR^d)}<\infty.
\]
For $t\ge 2$, the last line of \eqref{hyper-scattering norm} covers
$|x|\le t-\frac{1}{2}$, while \eqref{outsider after translation}
controls $|x|\ge t-\frac{1}{2}$. Thus, if the integral in
\eqref{hyper-scattering norm} is finite, we obtain
\begin{equation}
\| u \|_{L_{t,x}^{\frac{(p-1)(d+1)}{2}}([0, \infty) \times  \mathbb{R}^{d})} < \infty.
\end{equation}

The integral in \eqref{hyper-scattering norm} appears in the Morawetz estimate for \eqref{e-hyperbolic}. To apply this estimate, we need a finite-energy component of the data in hyperbolic coordinates.
The initial data for $\tilde u$ at $\tau=0$ correspond to the hyperboloid
$t^2-|x|^2=1$ in the original coordinates.
Following the idea of Dodson~\cite{Dodson, Dodson10}, we establish the following decomposition of these data.
\begin{lemma}\label{decomposition lemma}
	There exists a decomposition
	\begin{equation}
	\tilde{u}|_{\tau = 0} = \left( \frac{e^{\tau} \sinh s}{s} \right) ^{\frac{d-1}{2}}u(e^{\tau} \cosh s, e^{\tau} \sinh s)\Big|_{\tau = 0} = \tilde{v}_{0} + \tilde{w}_{0},
	\end{equation}
	and
	\begin{equation}
	\tilde{u}_{\tau}|_{\tau = 0} = \partial_{\tau} \lbrace \left( \frac{e^{\tau} \sinh s}{s}\right) ^{\frac{d-1}{2}} u(e^{\tau} \cosh s, e^{\tau} \sinh s) \rbrace \Big|_{\tau = 0} = \tilde{v}_{1} + \tilde{w}_{1},
	\end{equation}
	such that  
	\begin{align} \label{energy-hyperbolic}
E(\tilde{v}(0)) &=\frac{1}{2} \int \left( |\partial_{s} \tilde{v}_0|^{2} + |  \tilde{v}_1|^{2}  + V_{a,h}(s)|\tilde{v}_0|^2 \right) s^{d-1} \ud s\\&+\frac{1}{p+1} \int_0^{\infty}  |\tilde{v}_0( s)|^{p+1}\left(\frac{s}{\sinh s}\right)^{\gamma_{d, p}+2} s^{d-1} \ud s   <\infty
	\end{align}
	and the following bounds hold. Fix $\frac{1}{2}<s_c<1$. Let $\{\chi_k\}_{k\ge0}$ be a smooth radial partition of unity on $s\ge0$, with $\chi_k(s)=\chi(s-k)$ supported in $|s-k|\le1$ for $k\ge1$ and $\chi_0$ supported in $0\le s\le1$.
For $\sigma\in\{s_c,1\}$, let $\dot{\mathcal H}^{\sigma}_{\chi}$ consist of the radial data pairs with finite norm
\[
 \|(f,g)\|_{\dot{\mathcal H}^{\sigma}_{\chi}}^2
 :=\sum_{k\ge0} e^{-2(s_c-\frac{1}{2})k}
 \Bigl(\|\chi_k f\|_{\dot H^{\sigma}(\RR^d)}^2
      +\|\chi_k g\|_{\dot H^{\sigma-1}(\RR^d)}^2\Bigr),
 \qquad \dot H^0=L^2.
\]
Writing $(f,g)=(\tilde w_0,\tilde w_1)$, we have
\begin{equation}\label{small data-hyper}
\begin{aligned}
 \|(f,g)\|_{\dot{\mathcal H}^{s_c}_{\chi}+\dot{\mathcal H}^{1}_{\chi}}:=\inf_{\substack{f=f^{(1)}+f^{(2)}\\g=g^{(1)}+g^{(2)}}}
 \Bigl(\|(f^{(1)},g^{(1)})\|_{\dot{\mathcal H}^{s_c}_{\chi}}
       +\|(f^{(2)},g^{(2)})\|_{\dot{\mathcal H}^{1}_{\chi}}\Bigr)
 \lesssim \epsilon .
\end{aligned}
\end{equation}
The infimum is over decompositions of the data on $\RR^d$, using the same two pairs for every $k$.
    For $s_c=\frac{1}{2}$, we have
	\begin{equation}\label{small data-1/2}
	\|\tilde{w}_0\|_{\dot{H}^{\frac{1}{2}}}+\|\tilde{w}_1\|_{\dot{H}^{-\frac{1}{2}}} \lesssim \eps.
	\end{equation} 
\end{lemma}

\begin{proof}
    See Appendix~\ref{Appendix:DECOMlemma}.
\end{proof}
As in Section~\ref{sec:gwp}, we consider the following equation for $\tilde w$.
\begin{equation}\label{e-high-hyper}
\left\{\begin{array}{l}
\aligned
\square_{V_{a,h}}\tilde{w} +e^{-\gamma_{d, p}\tau} \left( \frac{s}{\sinh s}\right)^{\gamma_{d, p}+2} \chi\left( \frac{\tilde{v}+\tilde{w}}{\tilde{w}}\right) |\tilde{v}+\tilde{w}|^{p-1}(\tilde{v}+\tilde{w})&= 0, \\ \tilde{w}(0,s)= \tilde{w}_{0},  \tilde{w}_{\tau}(0,s) &= \tilde{w}_{1},\endaligned
\end{array}\right.
\end{equation}
We have a small-data theory for $\tilde{w}$.
\begin{lemma}\label{small data theory-hyper}
		Let $(\tilde{w}_0,\tilde{w}_1)$ be radial functions satisfying \eqref{small data-hyper} when $s_c>\frac{1}{2}$ and \eqref{small data-1/2} when $s_c=\frac{1}{2}$. Set $\Gamma(\tau,s)=e^{-(s_c-\frac{1}{2})\tau}\left( \frac{s}{\sinh s}\right) ^{s_c-\frac{1}{2}+\delta_0}$. Then there exists a unique global solution to \eqref{e-high-hyper}. Moreover,
	for $\frac{1}{2}<s_c <1$ and any fixed $\delta_{0}
	>0$, we have 
	\begin{align}
	&\|\Gamma(\tau,s)s^{\frac{d-1}{2}-s_c}\tilde{w}\|_{L_{\tau}^2L_s^\infty[0,T]}
	+ \|\Gamma(\tau,s)\tilde{w} \|_{L_{\tau,s}^{\frac{(d+1)(p-1)}{2}}[0,T]}+\|\Gamma(\tau,s) \tilde{w}\|_{L_\tau^2L_s^{\frac{2d}{d-1-2s_c}}[0,T]} 
	\notag	\\&\leq  C \eps. \label{est:modified-hyper-w1}
	\end{align}
	When $s_c=\frac{1}{2}$, for any $\theta\in (0,\frac{d-2}{2}]$, we have
	\begin{align} \|s^{\frac{d-2}{2}-\theta}\tilde{w}\|_{L_\tau^2L_s^{\frac{d}{\theta}}[0,T]}+\|\tilde{w}\|_{L_{\tau,s}^{\frac{2(d+1)}{d-1}}[0,T]}+\| \tilde{w}\|_{L_\tau^2L_s^{\frac{2d}{d-2}}[0,T]}
	\leq  C \eps.\label{est:modified-hyper-w2}
	\end{align}
\end{lemma}
\begin{proof}
	See Appendix~\ref{Appendix:WPtheory}.
\end{proof}
Since $u$ exists globally, so does $\tilde u$. The difference $\tilde v=\tilde u-\tilde w$ satisfies
\begin{equation}\label{e-low-hyper}
\left\{\begin{array}{l}
\aligned
\square_{V_{a,h}} \tilde{v}+ e^{-\gamma_{d, p}\tau}\left( \frac{s}{\sinh s}\right)^{\gamma_{d, p}+2} |\tilde{v}|^{p-1}\tilde{v} + \tilde{F}  & = 0,  \\
\tilde{v}(0,s) = \tilde{v}_{0},\quad \quad
\tilde{v}_{\tau}(0,s) &= \tilde{v}_{1},
\endaligned
\end{array}\right.
\end{equation}
where $$ \tilde{F} =e^{-\gamma_{d, p}\tau}\left(\frac{s}{\sinh s} \right)^{\gamma_{d, p}+2} \left\lbrace \left(1-\chi\left( \frac{\tilde{v}+\tilde{w}}{\tilde{w}}\right)\right)  |\tilde{v}+\tilde{w}|^{p-1}(\tilde{v}+\tilde{w})-|\tilde{v}|^{p-1}\tilde{v}\right\rbrace  $$
and the energy of $\tilde{v}$ is defined by 
\begin{align}
\nonumber
E(\tilde{v}(\tau)) &=\frac{1}{2} \int \left( |\partial_{s} \tilde{v}|^{2} + |\partial_{\tau} \tilde{v}|^{2}  + V_{a,h}\tilde{v}^2 \right) s^{d-1} \ud s\\&+\frac{1}{p+1} \int_0^{\infty} e^{-\gamma_{d, p} \tau}|\tilde{v}(\tau, s)|^{p+1}\left(\frac{s}{\sinh s}\right)^{\gamma_{d, p}+2} s^{d-1} \ud s.
\end{align}

The following proposition is the analogue of Proposition~\ref{essential prop} in hyperbolic coordinates.
\begin{proposition}\label{hyper-essential coro}
	
	Suppose that $\tilde{v}(\tau,s)$ solves \eqref{e-low-hyper} on the interval $[0,T]$.
	 Set
	$
	E_T:=\sup_{0<\tau<T}E(\tilde{v}(\tau))
	$
	and
	\begin{align*}
	\mathcal{A}(T)&:= \sup_{R>0}\frac{1}{R}\int_0^T \int_{s\le R}\left( |\tilde{v}_s|^2+\frac{|\tilde{v}|^2}{s^2}+\tilde{v}_\tau^2\right)s^{d-1} \ud s\ud \tau \\
	&+\int_0^T\int_0^\infty e^{-\gamma_{d,p}\tau}|\tilde{v}|^{p+1}\frac{\cosh s}{\sinh s}\left( \frac{s}{\sinh s}\right) ^{\gamma_{d,p}+2} s^{d-1}\ud s\ud \tau.
	\end{align*}
	
	 Let $\tilde w$ be as in Lemma~\ref{small data theory-hyper}.
    In the three-dimensional cubic case, set $K=E_T^{-1}$.
    Let $\varphi_j(s)=\varphi\bigl(s/(2^jK)\bigr)$ be a smooth partition of unity on $s>0$,
    with $0\le\varphi\in C_c^\infty((1/2,2))$. Define
    \[
    \widetilde{\mathcal B}^2_K(\tau)
    :=\sum_{j\ge0}\frac{e^{-2^jK/8}}{2^jK}
      \|\varphi_j\tilde w_s(\tau)\|_{\dot H^{-1/2}(\mathbb R^3)}^2 .
    \]
    Then, for $\frac{1}{2}\le s_c<1$,
	\begin{equation}\label{est:uniformM-hyper}
	\mathcal A(T)\lesssim
	\begin{cases}
	E_T, & d\ge4,\\[4pt]
	E_T+\epsilon E_T^{1+\frac{2(p-3)}{p+3}}, & d=3,\ 3<p<5,\\[4pt]
	E_T+\displaystyle\int_0^T E(\tilde v(\tau))\widetilde{\mathcal B}^2_K(\tau)\,\ud\tau, & d=3,\ p=3,
	\end{cases}
	\end{equation}
	with an implicit constant independent of $T$.
\end{proposition}
\begin{proof}
		Since the data for $\tilde w$ satisfy \eqref{small data-hyper} or \eqref{small data-1/2}, Lemma~\ref{small data theory-hyper} implies that the norms in \eqref{est:modified-hyper-w1} or \eqref{est:modified-hyper-w2} are bounded by $C\epsilon$. 
	Define the Morawetz functionals
	\begin{equation*}
	m(\tau) = \int \tilde{v}_{s} \tilde{v}_{\tau}s^{d-1} \ud s +\frac{d-1}{2} \int \tilde{v} \tilde{v}_{\tau} s^{d-2} \ud s,
	\end{equation*}
	and
	\begin{equation*}
	M_R(\tau)= \frac{1}{R}\int_{s\le R} \tilde{v}_{\tau} \Big( s\tilde{v}_s +
	\frac{d-1}{2} \tilde{v}\Big) s^{d-1}\ud s  + \int_{s\ge R}\tilde{v}_\tau\left(\tilde{v}_{s} +\frac{d-1}{2} \frac{\tilde{v}}{s} \right) s^{d-1} \ud s.
	\end{equation*}
	For later use, write
$
	\Omega(\tau,s):=e^{-\gamma_{d,p}\tau}\left(\frac{s}{\sinh s}\right)^{\gamma_{d,p}+2},
	\tilde{F}=\Omega \tilde{G},
$
	where
	\[
	\tilde{G}=\left(1-\chi\left( \frac{\tilde{v}+\tilde{w}}{\tilde{w}}\right)\right)|\tilde{v}+\tilde{w}|^{p-1}(\tilde{v}+\tilde{w})-|\tilde{v}|^{p-1}\tilde{v}.
	\]
	We apply the same multipliers as in Proposition~\ref{essential prop} to \eqref{e-low-hyper} and integrate by parts on $(0,T)\times (0,\infty)$.
	The contribution of the pure nonlinearity is
	\[
	\frac{\gamma_{d,p}+2}{p+1}\int_0^T\int_0^\infty
	\Omega(\tau,s)|\tilde{v}|^{p+1}\frac{\cosh s}{\sinh s}s^{d-1}\ud s\ud\tau.
	\]
	The boundary terms are nonnegative, and the terms produced by $V_{a,h}$ are controlled by the local Hardy inequality and $a+\lambda_d\ge0$.  Therefore, uniformly in $R$ and $T$, we obtain
	\begin{equation}\label{est:hyper-morawetz-reduction}
	\mathcal{A}(T)\lesssim E_T+\int_0^T\int_0^\infty |\tilde{F}|\left(|\tilde{v}_s|+\frac{|\tilde{v}|}{s}\right)s^{d-1}\ud s\ud\tau.
	\end{equation}
	For $d\ge4$, it therefore suffices to prove the following bound for a fixed sufficiently small $\delta>0$ by choosing $\epsilon$ small enough.
	\begin{equation}\label{est:M-goal-hyper}
	\int_0^T\int_0^\infty |\tilde{F}|\left(|\tilde{v}_s|+\frac{|\tilde{v}|}{s}\right)s^{d-1}\ud s\ud\tau
	\le \delta[\mathcal{A}(T)+E_T].
	\end{equation}
    Applying Lemma~\ref{calculus estimate} to $\tilde G$ as in Proposition~\ref{essential prop} gives the following bounds, including in the transition region $|\tilde w|\le |\tilde v|\le10|\tilde w|$.
	\begin{equation}\label{est:hyper-error-pointwise}
	|\tilde{G}|\lesssim
	\begin{cases}
	|\tilde{v}|^{p-1}|\tilde{w}|, & 3\le d\le5,\\
	\inf\{|\tilde{v}||\tilde{w}|^{p-1},|\tilde{v}|^{p-1}|\tilde{w}|\}, & d\ge6.
	\end{cases}
	\end{equation}
	The extra factor $\Omega$ is compatible with the weighted estimates in Lemma~\ref{small data theory-hyper}.  Indeed,
	\[
	\gamma_{d,p}=(p-1)\left(s_c-\frac{1}{2}\right),
	\]
	so every factor $e^{-(s_c-\frac{1}{2})\tau}(s/\sinh s)^{s_c-\frac{1}{2}+\delta_0}$ assigned to $\tilde{w}$ is dominated by the corresponding part of $\Omega$, after taking $\delta_0>0$ sufficiently small.  Since $s/\sinh s\le1$, the remaining hyperbolic weights only improve the Euclidean estimates.

	\noindent\textbf{Case 1: $\frac{1}{2}<s_c<1$, $d\ge6$.}
	Here $p<2$.  Let $K>0$ be chosen later and set
	\[
	I_j=[0,T]\times\{2^jK\le s\le2^{j+1}K\}.
	\]
 Fix $R_0\ge1$. In the exterior region $s\ge R_0$, we use
	$|\tilde{G}|\lesssim |\tilde{v}||\tilde{w}|^{p-1}$, a different pointwise bound from the one used in \eqref{gw-p<2->K}. Using \eqref{est:modified-hyper-w1} to absorb $\Omega$, we obtain 
	\begin{equation}\label{est:move1}
	\begin{aligned}
	&\int_0^T\int_{R_0}^\infty
	|\tilde F|\left(|\tilde v_s|+\frac{|\tilde v|}{s}\right)
	s^{d-1}\,ds\,d\tau\\
	&\lesssim
	\epsilon^{p-1}E_T^{\frac{p-1}{2}}
	\mathcal A(T)^{\frac{3-p}{2}}
	\sum_{j\ge0}
	\left(\frac{2^jR_0}{\sinh(2^jR_0)}\right)^{2-\delta_0(p-1)}\\
	&\lesssim_{d,p,a}
\epsilon^{p-1}E_T^{\frac{p-1}{2}}
		\mathcal A(T)^{\frac{3-p}{2}}.
	\end{aligned}
	\end{equation}
	
		In the middle region $K(\tau)<s\le R_0$, take $K(\tau)=e^{\frac{s_c-\frac{1}{2}}{1-s_c}\tau}E_T^{-\frac{1}{2(1-s_c)}}$.
		For each \(j\in\mathbb Z\), set \(R(\tau)=\min\{2^{j+1}K(\tau),R_0\}\). Then
		\[
		\frac{|R'(\tau)|}{R(\tau)}
		\le \frac{s_c-\frac12}{1-s_c}.
		\]
		Apply the preceding Morawetz argument with \(M_{R(\tau)}(\tau)+m(\tau)\). The two integrands defining \(M_R\) agree at \(s=R\), so the moving boundary terms cancel. The only additional term is
		\[
		R'(\tau)\partial_R M_R(\tau)
		=-\frac{R'(\tau)}{R(\tau)^2}
		\int_0^{R(\tau)} \tilde v_\tau
		\left(s\tilde v_s+\frac{d-1}{2}\tilde v\right)s^{d-1}\ud s.
		\]
		Since \(s\le R(\tau)\le R_0\), its time integral is bounded by
		\[
		\int_0^T |R'(\tau)\partial_R M_R(\tau)|\,d\tau
		\lesssim_{d,s_c}\int_0^T\int_0^{R_0}
		\left(|\tilde v_\tau|^2+|\tilde v_s|^2+\frac{|\tilde v|^2}{s^2}\right)
		s^{d-1}\ud s\ud\tau
		\lesssim\mathcal A(T).
		\]
		On \(2^jK(\tau)\le s\le R(\tau)\), we have \(s^{-1}\le 2/R(\tau)\). Thus the local energy term in the Morawetz identity, together with \(\eqref{est:hyper-morawetz-reduction}\), gives the following estimate uniformly in \(j\) and \(T\).
		\[
		\begin{aligned}
		&\int_0^T\int_{2^jK(\tau)\le s\le R(\tau)}
		\left(|\tilde v_s|^2+|\tilde v_\tau|^2+\frac{|\tilde v|^2}{s^2}\right)
		s^{d-2}\ud s\ud\tau\\
		&\qquad\lesssim
		E_T+\int_0^T\int_0^\infty
		|\tilde F|\left(|\tilde v_s|+\frac{|\tilde v|}{s}\right)s^{d-1}\ud s\ud\tau .
		\end{aligned}
		\]
	Therefore, we can get 
 \begin{equation}\label{est:move2}
		\begin{aligned}
		&\iint_{K(\tau)<s\le R_0}
		|\tilde F|\,|\tilde v_s|\,s^{d-1}\,ds\,d\tau\\
		&\lesssim
		\sum_{j\ge0}
		\sup_{0\le\tau\le T}
		\left[e^{(s_c-\frac12)\theta_0\tau}
		(2^jK(\tau))^{-(1-s_c)\theta_0}\right]\\
		&\qquad\times
		\|\tilde v_s\|_{L_\tau^\infty L_s^2(I_j)}^{p-1}
		\|s^{-\frac12}\tilde v_s\|_{L_{\tau,s}^2(I_j)}^{2-p}
		\|s^{-\frac32}\tilde v\|_{L_{\tau,s}^2(I_j)}^{1-\theta_0}
		\|\Gamma s^{\frac{d-1}{2}-s_c}\tilde w
		\|_{L_\tau^2L_s^\infty(I_j)}^{p-1+\theta_0}\\
		&\lesssim
		\epsilon^{p-1+\theta_0}
		E_T^{\frac{p-1+\theta_0}{2}}
		\left[ E_T+	\int_0^T\int_0^\infty
		|\tilde F|
		\left(|\tilde v_s|+|\tilde v_\tau|+\frac{|\tilde v|}{s}\right)
		s^{d-1}\ud s\ud\tau\right] ^{\frac{3-p-\theta_0}{2}}
		\end{aligned}
		\end{equation}

	In the interior region $s\le K(\tau)$, using $|\tilde{G}|\lesssim |\tilde{v}|^{1+\theta_0}|\tilde{w}|^{p-1-\theta_0}$ instead, the analogue of \eqref{gw-p<2-<K} yields
	\begin{equation}\label{est:move3}
	\begin{aligned}
	&\int_0^T\!\int_{0<s<K(\tau)}
	|\tilde F|\,|\tilde v_s|\,s^{d-1}\,ds\,d\tau\\
	&\lesssim
	\epsilon^{p-1-\theta_0}
	E_T^{\frac{p-1-\theta_0}{2}}
	\left[
	E_T+
	\int_0^T\!\int_0^\infty
	|\tilde F|
	\left(|\tilde v_s|+|\tilde v_\tau|+\frac{|\tilde v|}{s}\right)
	s^{d-1}\,ds\,d\tau
	\right]^{\frac{3-p+\theta_0}{2}}.
	\end{aligned}
		\end{equation}
   Applying Young's inequality, we have
    \[
    	\begin{aligned}
    	\int_0^T\!\int_0^\infty
    	|\tilde F|
    	\left(|\tilde v_s|+|\tilde v_\tau|+\frac{|\tilde v|}{s}\right)
    	s^{d-1}\,ds\,d\tau
    	\lesssim
    	\epsilon^{p-1-\theta_0}\bigl(E_T+\mathcal A(T)\bigr).
    	\end{aligned}
    \]

	\noindent\textbf{Case 2: $s_c=\frac{1}{2}$, $d\ge6$.}
	Here $p=p_{con}=\frac{d+3}{d-1}$ and $\gamma_{d,p}=0$.  Following the estimates in \eqref{gw-pcon->K} and \eqref{gw-pcon-<K},
	the exterior estimate becomes
	\begin{align}
	&\sum_{j\ge0}\iint_{I_j}|\tilde{F}|\left(|\tilde{v}_s|+\frac{|\tilde{v}|}{s}\right)s^{d-1}\ud s\ud\tau \notag\\
	&\qquad\lesssim \epsilon^{p_{con}-1+\theta_0} K^{-\frac{1}{2}\theta_0}E_T^{\frac{p_{con}-1-\theta_0}{2}}\mathcal{A}(T)^{\frac{3-p_{con}}{2}},\label{est:hyper-case2-out}
	\end{align}
	while the interior estimate is
	\begin{equation}
	\aligned
	&\sum_{j \le 0}\int\int_{I_j}|\tilde{F}|\left(|\tilde{v}_s|+\frac{|\tilde{v}|}{s}\right)s^{d-1}\ud s\ud\tau 
	\\&\lesssim \epsilon^{p_{con}-1-\theta_0} \cdot K^{\frac{1}{2}\theta_0}E_T^{\frac{p_{con}-1}{2}}\mathcal{A}(T)^{\frac{3-p_{con}+\theta_0}{2}}.\label{est:hyper-case2-in}
	\endaligned
	\end{equation}
	Since $s/\sinh s\le1$, the hyperbolic factor $(s/\sinh s)^2$ does not create any additional term.  Taking $K=E_T^{-1}$ and applying Young's inequality gives \eqref{est:M-goal-hyper}.
	\\
	\noindent\textbf{Case 3: $s_c=\frac{1}{2}$, $d=5$, $p=2$.}
For fixed $0<\theta_0<1$, the estimates \eqref{gw-pcon-5->K} and \eqref{est:hyper-case2-in} give
\begin{align*}
 \int_0^T\int_K^\infty |\tilde F|\left(|\tilde v_s|+\frac{|\tilde v|}{s}\right)s^4\ud s\,\ud\tau
 &\lesssim \epsilon K^{-\frac{1}{6}} E_T^{\frac{1}{3}}\mathcal A(T)^{\frac{1}{2}},\\
 \int_0^T\int_0^K |\tilde F|\left(|\tilde v_s|+\frac{|\tilde v|}{s}\right)s^4\ud s\,\ud\tau
 &\lesssim \epsilon^{1-\theta_0} K^{\frac{\theta_0}{2}} E_T^{\frac{1}{2}}\mathcal A(T)^{\frac{1+\theta_0}{2}}.
\end{align*}
For $E_T>0$, taking $K=E_T^{-1}$ and applying Young's inequality gives \eqref{est:M-goal-hyper}.

	\noindent\textbf{Case 4: $s_c=\frac{1}{2}$, $d=4$.}
Since $\Omega=(s/\sinh s)^2\le1$, the estimates \eqref{eq:7/3} and \eqref{Morawetz-case-4I}, with \eqref{est:modified-hyper-w2} in place of Lemma~\ref{lem:modified-WP}, give
	\begin{align*}
	\sum_{j\ge0}\iint_{I_j}|\tilde{F}|\left(|\tilde{v}_s|+\frac{|\tilde{v}|}{s}\right)s^{d-1}\ud s\ud\tau
	&\lesssim \epsilon K^{-\frac{1}{10}}E_T^{\frac25}\mathcal{A}(T)^{\frac{1}{2}},\\
	\sum_{j\le0}\iint_{I_j}|\tilde{F}|\left(|\tilde{v}_s|+\frac{|\tilde{v}|}{s}\right)s^{d-1}\ud s\ud\tau
	&\lesssim \epsilon K^{\frac16}E_T^{\frac23}\mathcal{A}(T)^{\frac{1}{2}}.
	\end{align*}
    If $E_T>0$, we take $K=E_T^{-1}$ and apply Young's inequality to obtain \eqref{est:M-goal-hyper}. The case $E_T=0$ is immediate.

\noindent\textbf{Case 5: $\frac{1}{2}<s_c<1$, $4\le d\le5$.}
Arguing as in \eqref{est:move1}, \eqref{est:move2}, and \eqref{est:move3} with $K=e^{\frac{s_c-\frac{1}{2}}{1-s_c}\tau}E_T^{-\frac{1}{2(1-s_c)}}$, we obtain the following estimates:\\
\textbf{Exterior Region: $s\ge R_0\ge 1$}
\begin{align*}
&\int_0^T\int_{s\ge R_0} |\tilde{F}|\left(|\tilde{v}_s|+\frac{|\tilde{v}|}{s}\right)s^{d-1}\ud s\ud\tau\\&\lesssim\eps\cdot E_T^{\frac{1}{2}}\Big\|e^{-\gamma_{d, p}\tau}\left(\frac{s}{\sinh s} \right) ^{2+\gamma_{d, p}} \frac{\cosh s}{\sinh s}|\tilde{v}|^{p+1}\Big\|_{L_{\tau,s}^1}^{\frac{\Theta_p}{2}} \cdot \sup_{j}\| s^{-\frac{3}{2}} \tilde{v}\|_{L_{\tau,s}^{2}(s\in I_j)}^{1-\Theta_p} 
\\&\lesssim \eps\cdot E_T^{\frac{1}{2}} \mathcal{A}(T)^{\frac{1}{2}}.
\end{align*}

Here $\Theta_p=\frac{2(p-2)}{p-1}$,
and we use the identities and inequalities
$$
\frac{\sinh s}{\cosh s} \le \min\left\lbrace 1,s\right\rbrace,\qquad \frac{s^3\cosh s}{\sinh^3 s} \lesssim 1,\qquad s^{\frac{\Theta_p}{2}-\frac{3(\Theta_p-1)}{2}}=s^{\frac{d-1}{2}-s_c}.
$$
These estimates give
\begin{align*}
& \|e^{-\frac{\gamma_{d, p}}{p-1}\tau}\left(\frac{s}{\sinh s} \right)^{\frac{2+\gamma_{d, p}}{p-1}}\left(\frac{\cosh s}{\sinh s} \right)^{\frac{-\Theta_p}{2}} \left( \frac{\cosh s}{\sinh^3 s}\right)^{\frac{\Theta_p-1}{2}}  \tilde{w}\|_{L_\tau^2L_s^{\infty}}
\\&= \left\|\Gamma(\tau,s)s^{\frac{d-1}{2}-s_c}
\left(\frac{s}{\sinh s}\right)^{1-\delta_0}
\left(\frac{\tanh s}{s}\right)^{\frac{1}{2}}\tilde w\right\|_{L_\tau^2L_s^\infty}
\\&\le \left\|\Gamma(\tau,s)s^{\frac{d-1}{2}-s_c}\tilde w\right\|_{L_\tau^2L_s^\infty}
\lesssim \epsilon,
\end{align*}
where we used $0<\delta_0<1$, $\tanh s\le s\le\sinh s$, and \eqref{est:modified-hyper-w1}.\\
\textbf{Middle Region: $K(\tau)\le s\le R_0$}
\[ \begin{aligned} &\int_0^T\int_{\{K(\tau)\le s<R_0\}} |\tilde F| \left(|\tilde v_s|+|\tilde v_\tau|+\frac{|\tilde v|}{s}\right) s^{d-1}\ud s\ud\tau\\&\lesssim \epsilon E_T^{\frac{1}{2}}\mathcal A(T)^{\frac{p-1}{p+1}} \left[ E_T+\int_0^T\int_0^\infty |\tilde F|\left(|\tilde v_s|+|\tilde v_\tau| +\frac{|\tilde v|}{s}\right)s^{d-1}\ud s\ud \tau \right]^{\frac{3-p}{2(p+1)}}. \end{aligned}  \]
\textbf{Interior Region: $s\le K(\tau)$}
\begin{equation*} 
\begin{aligned}
&\sum_{j \le 0}\int_0^T\int_{I_j}|\tilde{F}|\left( | \tilde{v}_s|+\frac{|\tilde{v}|}{s}\right)s^{d-1} \ud s\ud \tau
\\&\lesssim \epsilon E_T^{\frac{1}{2}} \left[ E_T+\int_0^T\int_0^\infty |\tilde F|\left(|\tilde v_s|+|\tilde v_\tau| +\frac{|\tilde v|}{s}\right)s^{d-1}\ud s\ud\tau \right]^{\frac{1}{2}}.
\end{aligned}
\end{equation*} 
Applying Young's inequality, we have
\[
\begin{aligned}
\int_0^T\!\int_0^\infty
|\tilde F|
\left(|\tilde v_s|+|\tilde v_\tau|+\frac{|\tilde v|}{s}\right)
s^{d-1}\ud s\ud\tau
\lesssim
\epsilon \bigl(E_T+\mathcal A(T)\bigr).
\end{aligned}
\]
	\noindent\textbf{Case 6: $\frac{1}{2}\le s_c<1$, $d=3$.}\\
    For $3<p<5$,
\begin{align*}
&\int_0^T\int_K^\infty |\tilde{F}|\left(|\tilde{v}_s|+\frac{|\tilde{v}|}{s}\right)s^{2}\ud s\ud\tau
	\\&\lesssim
	\left\|
	e^{-\frac{3(p-3)}{p+3}\tau}
	\left(\frac{s}{\sinh s} \right) ^{\frac{2(p-1)}{p+1}}
	s^{\frac{3(5-p)}{2(p+3)}}\tilde w
	\right\|_{L_\tau^2L_s^\infty}
	\|\nabla\tilde v\|_{L_\tau^\infty L_s^2}
	\\
	&\quad\times
	\left\|
	e^{-\frac{p-3}{p+3}\tau}
	\left(\frac{s}{\sinh s} \right) ^{\frac{p-1}{p+1}}
	s^{\frac4{p+3}}\tilde v
	\right\|_{L_{\tau,s}^{\infty}}^{\frac{p-3}{2}}
	\\
&\quad\times\left(
	\int_0^T\!\!\int_0^\infty
	e^{-(p-3)\tau}\left(\frac{s}{\sinh s} \right) ^{p-1}\frac{|\tilde v|^{p+1}}s\,s^2\ud s\,\ud \tau
	\right)^{\frac{1}{2}}
	\\
	&\lesssim
	\epsilon E_T^{\frac{1}{2}+\frac{p-3}{p+3}}
	\mathcal A(T)^{\frac{1}{2}}\lesssim
	\epsilon\mathcal A(T)
	+\epsilon E_T^{1+\frac{2(p-3)}{p+3}}.
	\end{align*}
The right-hand side is independent of $K$. 

\noindent\textbf{Case 7: $s_c=\frac{1}{2}$, $d=3$, $p=3$.}
Here $\gamma_{3,3}=0$ and $\Omega(s)=(s/\sinh s)^2$. As in
\cite[(5.40)]{Dodson}, we retain the decay of $\Omega$ on the exterior
annuli. Fix $K>0$ with $KE_T\le1$ and use the partition in \eqref{de:BK}
with $s$ in place of $|x|$.

Since $\Omega\le1$, the interior estimate \eqref{est:cubic-interior}
and the estimate for the $O(|\tilde v||\tilde w|^2)$ remainder in Case~7
of Proposition~\ref{essential prop} apply with \eqref{est:modified-hyper-w2}.
Their total contribution is
$O(\epsilon E_T^{\frac{1}{2}}\mathcal A(T)^{\frac{1}{2}}+\epsilon^2E_T)$.

For $j\ge0$, we integrate the leading term in the signed Morawetz
error by parts, suppressing the factor $1+\min\{s/R,1\}$ as in
Case~7 of Proposition~\ref{essential prop}.
The derivative of $\varphi_j\Omega s^2$ and the term containing
$\tilde v/s$ contribute at most a constant times
\begin{align*}
 &\int_0^T\int_0^\infty
 \Omega(1+s^{-1})|\tilde v|^3|\tilde w|s^2\ud s\ud\tau\\
 &\quad\lesssim\mathcal A(T)^{\frac{1}{2}}
 \|s^{-\frac{1}{2}}\tilde v\|_{L_\tau^\infty L_s^3}
 \|\tilde w\|_{L_\tau^2L_s^6}
 \lesssim_a\epsilon\mathcal A(T)^{\frac{1}{2}}E_T^{\frac{1}{2}},
\end{align*}
since $|\Omega'|\lesssim\Omega$ and
$(1+s^{-1})\sqrt{\Omega\tanh s}\lesssim s^{-\frac{1}{2}}$.

For the term containing $\tilde w_s$, apply \eqref{est:cubic-annulus}
with $\Omega^{1/3}\tilde v$ in place of $v$.
Since $s|(\Omega^{1/3})'|\lesssim1$, Hardy's inequality gives
$\|\nabla(\Omega^{1/3}\tilde v)\|_2\lesssim_a E(\tilde v(\tau))^{\frac{1}{2}}$.
On the enlarged annulus $I_j^*=\{2^{j-2}K<s<2^{j+2}K\}$,
\[
 \frac{\Omega^{4/3}}{s}
 =\frac{\Omega^{1/3}\tanh s}{s}\,\Omega\coth s
 \lesssim e^{-s/2}\Omega\coth s
 \le e^{-2^jK/8}\Omega\coth s.
\]
Hence the same summation as in \eqref{est:cubic-exterior} gives
\begin{equation}\label{est:hyper-cubic-exterior}
\begin{aligned}
 &\int_0^T\left|\sum_{j\ge0}\int_0^\infty
 \varphi_j\Omega\tilde v^3\tilde w_s\,s^2\ud s\right|\ud\tau\\
 &\quad\lesssim_a\int_0^T E(\tilde v(\tau))^{\frac{1}{2}}
 \left(\int_0^\infty\Omega\coth s\,|\tilde v|^4s^2\ud s\right)^{\frac{1}{2}}
 \widetilde{\mathcal B}_K(\tau)\ud\tau\\
 &\quad\le\delta\mathcal A(T)+C_{a,\delta}
 \int_0^T E(\tilde v(\tau))\widetilde{\mathcal B}_K^2(\tau)\ud\tau .
\end{aligned}
\end{equation}
Taking $\delta$ and then $\epsilon$ sufficiently small gives the
cubic bound in \eqref{est:uniformM-hyper} for every $K$ with $KE_T\le1$.
\end{proof} 

We can now prove forward scattering.
\begin{theorem}\label{scattering theorem}
	For any radial initial data $(u_{0}, u_{1}) \in  \dot{H}^{s_c}(\mathbb{R}^d) \times  \dot{H}^{s_c-1}(\mathbb{R}^d)$, the solution to
	\eqref{NLW} scatters forward in time.
\end{theorem}
\begin{proof}
    Differentiating the energy gives
	\begin{align}\label{hyper-energy}
	\frac{d}{d\tau} E(\tilde{v}(\tau))&=-\int e^{-\gamma_{d, p}\tau}\left(\frac{s}{\sinh s} \right) ^{\gamma_{d, p}+2}\tilde{v}_\tau \tilde{G} s^{d-1}\ud s\\&-\frac{\gamma_{d, p}}{p+1}\int e^{-\gamma_{d, p}\tau}\left(\frac{s}{\sinh s} \right) ^{\gamma_{d, p}+2} |\tilde{v}|^{p+1} s^{d-1}\ud s.
	\end{align}
For $d=3$ and $p=3$, we may assume $E_T>1$ and fix $K=E_T^{-1}$.
Define $\widetilde{\mathcal C}_K$ as $\widetilde{\mathcal B}_K$
with $\tilde w_\tau$ in place of $\tilde w_s$.
Here $V_{a,h}=a/\sinh^2s$ satisfies (A1)--(A5) and the source in
\eqref{e-high-hyper} is bounded by $C\Omega|\tilde w|^3$.
Its $L_{\tau,s}^{\frac{4}{3}}$ norm is $O(\epsilon^3)$ by
\eqref{est:modified-hyper-w2}. Arguing as in \eqref{est:cubic-local}
for \eqref{e-high-hyper} and using \eqref{str-small&energy sub} with
the data in \eqref{small data-1/2}, we obtain
\[
 (2^jK)^{-\frac{1}{2}}\|\varphi_j\partial_{\tau,s}\tilde w\|_{L_\tau^2\dot H^{-\frac{1}{2}}}
 +\|\tilde w\|_{L_\tau^\infty L_s^3}\lesssim_a\epsilon .
\]
Consequently,
\begin{equation}\label{est:hyper-cubic-log}
 \int_0^T\bigl(\widetilde{\mathcal B}_K^2+\widetilde{\mathcal C}_K^2\bigr)\ud\tau
 \lesssim_a\epsilon^2\sum_{j\ge0}e^{-2^jK/8}
 \lesssim_a\epsilon^2(1+\ln(1/K)).
\end{equation}
We now argue as in Proposition~\ref{prop:UniformE}. Since $\Omega$
is independent of $\tau$, integration by parts in \eqref{hyper-energy}
gives endpoint terms bounded by
$\|\Omega^{1/4}\tilde v\|_4^2\|\tilde v\|_6\|\tilde w\|_3
\lesssim_a\epsilon E(\tilde v)$.
Using \eqref{est:hyper-cubic-exterior} with $\tilde w_\tau$
in place of $\tilde w_s$, and \eqref{est:uniformM-hyper} with the same
$K$ on each $[0,\tau]\subset[0,T]$, we obtain
\[
 E_\tau\lesssim_a E(\tilde v(0))+
 \int_0^\tau E(\tilde v(\mu))
 \bigl(\widetilde{\mathcal B}_K^2(\mu)+
 \widetilde{\mathcal C}_K^2(\mu)\bigr)\ud\mu .
\]
Gronwall's inequality and \eqref{est:hyper-cubic-log} give
$E_T\lesssim_a E(\tilde v(0))E_T^{C_a\epsilon^2}$.
Choosing $C_a\epsilon^2\le\frac{1}{2}$ yields
$\sup_{T>0}E_T\lesssim_a 1+E(\tilde v(0))^2$.

 Second, for $d=3$ and $\frac{1}{2}<s_c<1$, we have 
 $$
 E_T\lesssim E(\tilde{v}(0))+\eps E_T^{1+\frac{2(p-3)}{p+3}}. $$
We use the following refinement of the decomposition lemma. 
\[
E(\tilde v(0))\lesssim N^{2(1-s_c)},\quad
\left\|
e^{-\frac{3(p-3)}{p+3}\tau}
\left(\frac{s}{\sinh s} \right)^{\frac{2(p-1)}{p+1}}
s^{\frac{3(5-p)}{2(p+3)}}\tilde w
\right\|_{L_\tau^{2} L_{s}^{\infty}}\lesssim
\epsilon N^{-2(1-s_c)\frac{p-3}{p+3}}.
\]
These bounds give, by a continuity argument, 
$
E_T \lesssim E(\tilde{v}(0)).
$

In the remaining cases, applying the error estimates in the proof of
    Proposition~\ref{hyper-essential coro} with $\tilde v_\tau$ in place of
    $\tilde v_s$ gives
	$$
	\sup_{0<\tau<T} E(\tilde{v}(\tau)) \lesssim E(\tilde{v}(0)).
    $$
  
    Given such a bound, the corresponding line of \eqref{est:uniformM-hyper}
    yields in each case
	$$
	\sup_{T>0}
	\int_0^T\int_0^\infty e^{-\gamma_{d, p}\tau} |\tilde{v}|^{p+1}\frac{\cosh s}{\sinh s}\left(\frac{s}{\sinh s} \right)^{2+\gamma_{d, p}}s^{d-1} \ud s\ud \tau <\infty.
	$$
    The radial Sobolev inequality gives, for all $\tau\ge0$,
	$$
	|\tilde{v}(\tau,s)| \lesssim s^{-(\frac{d}{2}-1)} \|\tilde{v}(\tau,\cdot)\|_{\dot{H}^{1}(\mathbb{R}^d)}\lesssim s^{-(\frac{d}{2}-1)} E(\tilde{v}(\tau))^{\frac{1}{2}}  \lesssim_{E(\tilde{v}(\tau))} \left(\frac{\cosh s}{\sinh s} \right) ^{\frac{d}{2}-1}.
	$$
    Since $p<\frac{d+2}{d-2}$, it follows that
	\begin{equation}
	|\tilde{v}|^{\frac{(d-1)p-(d+3)}{2}} \lesssim_{E(\tilde{v}(\tau))} \left( \frac{\cosh s}{\sinh s}\right)  ^{\frac{d-2}{2}\cdot\frac{(d-1)p-(d+3)}{2}}\lesssim_{E(\tilde{v}(\tau))}  \frac{\cosh s}{\sinh s}.
	\end{equation}
	Therefore, for the low-frequency component $\tilde{v}(\tau,s) $,
	\begin{align}\label{p+1 eqv scattering}
	\begin{split}
	&\int_0^{\infty} \int_0^{\infty} e^{-(\kappa_{d, p}-d-1)\tau} |\tilde{v}|^{p+1}|\tilde{v}|^{\frac{p(d-1)-(d+3)}{2}}\left(\frac{s}{\sinh s}\right)^{\gamma_{d, p}+2} s^{d-1} \ud s\ud \tau \\&\lesssim_{E(\tilde{v}(\tau))} \int_0^{\infty} \int_0^{\infty} e^{-\gamma_{d, p}\tau} |\tilde{v}|^{p+1} \left( \frac{s}{\sinh s}\right)^{\gamma_{d, p}+2}\left( \frac{\cosh s}{\sinh s}\right) s^{d-1} \ud s\ud \tau <\infty,
	\end{split}
    \end{align}
    where $
	\kappa_{d, p}=\frac{d+1}{2}\left( \gamma_{d, p}+2\right) .
    $
    The Morawetz estimate gives the last bound in \eqref{p+1 eqv scattering}.

    Changing variables gives
	$$
	\int_1^{\infty} \int_{t^2-r^2 \geq 1} |v(t, r)|^{\frac{(d+1)(p-1)}{2}} r^{d-1} \ud r \ud t <\infty.
	$$ 
	By small-data theory,
	$$
	\int_1^{\infty} \int_{t^2-r^2 \geq 1} |w(t, r)|^{\frac{(d+1)(p-1)}{2}} r^{d-1} \ud r \ud t \lesssim \eps.
	$$

	Combining these two facts, we obtain
	$$
	\int_1^{\infty} \int_{t^2-r^2 \geq 1} |u(t, r)|^{\frac{(d+1)(p-1)}{2}} r^{d-1} \ud r \ud t  \lesssim 1.
	$$

	Applying Lemma~\ref{spacetime-bound} completes the proof.
\end{proof}
Finally, we compare the linear asymptotic states to free waves.
\begin{lemma}\label{lem:potential-nonpotential}
    	Let $d\geq3$, $a\ge-\frac{(d-1)(d-3)}4$, and $\frac12\le s_c<1$. Let $v$ be the radial solution to the linear wave equation with an inverse-square potential
	\begin{equation}\label{free scattering-a}
	\left\{\begin{array}{l}
	(\partial_t^2-\Delta +a|x|^{-2}) v=0, \quad (t,x) \in \mathbb{R} \times \mathbb{R}^d, \\
	\left.\left(v, v_t\right)\right|_{t=0}=\left(v_0, v_1\right) \in \dot{H}^{s_c}(\RR^d) \times \dot{H}^{s_c-1}(\RR^d).
	\end{array}\right.
	\end{equation}
Then there exists a free wave $\tilde{v}$ solving the linear wave equation $(\partial_t^2 -\Delta)\tilde{v}=0$ such that
	\begin{equation}
	\lim _{t \rightarrow+\infty}\left\|\left(v, v_t\right)-\left(\tilde{v}, \tilde{v}_t\right)\right\|_{\dot{H}^{s_c} \times \dot{H}^{s_c-1}}=0.
	\end{equation}
\end{lemma}
\begin{proof}
    
    Duhamel's formula gives
	$$
	\vec v(t,x)=\mathbf{S}(t)\left[\begin{array}{l}
	v_0 \\
	v_1
	\end{array}\right]+\int_0^t \mathbf{S}(t-s)\left[\begin{array}{l}
	0 \\
	-\frac{a}{|\cdot|^2}v(s, \cdot)
	\end{array}\right]\ud s.
	$$
It follows that
	\begin{align*}
		&\mathbf{S}(-t)\left[\begin{array}{l}
	v \\
	v_t
	\end{array}\right]-\left( \left[\begin{array}{l}
	v_0 \\
	v_1
	\end{array}\right]+\int_0^\infty \mathbf{S}(-s)\left[\begin{array}{l}
	0 \\
	-\frac{a}{|\cdot|^2}v(s,\cdot)
	\end{array}\right]\ud s\right) 
	\\&= \int_t^\infty \mathbf{S}(-s)\left[\begin{array}{l}
	0 \\
	\frac{a}{|\cdot|^2}v(s, \cdot)
	\end{array}\right]\ud s.
	\end{align*}
The estimate for the improper integral is
    \begin{align*}
	&  \left\|\int_0^\infty \mathbf{S}(-s)\left[\begin{array}{l}
	 0 \\
	 a\frac{v(s,\cdot)}{|\cdot|^2}
	 \end{array}\right]\ud s\right\|_{\dot{\mathcal{H}}^{s_c} }\\
	\lesssim  & \left\||x|^{-(s_c+\frac{1}{2})} v\right\|_{L_{t, x}^2\left([0, \infty) \times \mathbb{R}^d\right)} \lesssim \| (v_0,v_1)\|_{\dot{H}^{s_c} \times \dot{H}^{s_c-1}}.
	\end{align*}   
The last inequality follows from ~Corollary~\ref{cor:weighted L2} (see also
~\cite[Corollary 1]{Planchon2}).
Applying the same estimate on $[t,\infty)$ gives
	\begin{equation*}
	\left\|\int_t^\infty \mathbf{S}(-s)\left[\begin{array}{l}
	0 \\
	a\frac{v(s,\cdot)}{|\cdot|^2}
	\end{array}\right]\ud s\right\|_{\dot{\mathcal{H}}^{s_c}}
	\lesssim \left\||x|^{-(s_c+\frac{1}{2})}v\right\|_{L_{t,x}^2([t,\infty)\times\mathbb{R}^d)}\rightarrow0
	\end{equation*}
	as $t\rightarrow\infty$.  Since $\mathbf{S}(t)$ is unitary on $\dot{\mathcal{H}}^{s_c}$, this proves the claimed convergence.
	\end{proof}
\appendix
\section{Well-posedness theory}\label{Appendix:WPtheory} 

This appendix proves the well-posedness theory for \eqref{NLW}, \eqref{NLWV}, \eqref{e-high}, \eqref{e-low}, \eqref{e-high-hyper}, and \eqref{e-low-hyper}, together with the Perturbation  Lemma~\ref{perturbation lemma}. We work with data in the critical space and, in some cases, in the energy space. The proofs are technical but standard and well known to experts; we include them for completeness.

Let us use the following norms.
\begin{align}
\|u\|_{S_{s_c}}&:=\left\| u\right\|_{L_{t,x}^{\frac{2(d+1)}{d-2s_c}}}, \qquad 
\|u\|_{W_{s_c}}:=\|\nabla^{s_c-\frac{1}{2}}u\|_{L_{t,x}^{\frac{2(d+1)}{d-1}}},
\\\|u\|_{N_{s_c}}&:=\| \nabla^{s_c-\frac{1}{2}}u\|_{L_{t,x}^{\frac{2(d+1)}{d+3}}},\qquad 
 \|u\|_{X_{s_c}}:= \| |x|^{\frac{d-1}{2}-s_c} u\|_{L_t^2L_{x}^\infty},
\\ \|u\|_{Z_{s_c}}&:= \| |x|^{-(\frac{1}{2}+s_c)} u\|_{L_{t,x}^2},\qquad 
\|u\|_{B_{s_c}}:=\|u\|_{L_t^2L_x^{\frac{2d}{d-1-2s_c}}},\\ \|u\|_{Y}&:=\| u\|_{L_t^{\frac{2(d+1)}{(2s_c-1)d-2}}L_x^{\frac{2(d+1)}{d-2s_c}}}, \quad s_c>1/2+1/d. 
\end{align}


\begin{lemma}

Under the hypotheses of Theorem~\ref{Thm:strichartz}, the following   estimates hold.
\begin{enumerate}
	\item 
	For $\frac{1}{2}\le s_c\le1$, we have \begin{equation}\label{str-small&energy sub}
	\begin{aligned} 
	\|u\|_{S_{s_c}\cap W_{s_c}}+\|(u,u_t) \|_{L_t^\infty \dot{\mathcal{H}}^{s_c}} 
	\lesssim\|(u_0,u_1) \|_{\dot{\mathcal{H}}^{s_c}} +\|F\|_{N_{s_c}}.	
	\end{aligned}
	\end{equation}	
	\item For $\frac{1}{2}<s_c<1$,
	\begin{equation}\label{str: lin weighted}
  \| S_{V}(t)(u_0,u_1)\|_{X_{s_c}\cap Z_{s_c}\cap B_{s_c}} \lesssim \|(u_0,u_1)\|_{\dot{\mathcal{H}}^{s_c}}.
	\end{equation}
	For $s_c=\frac{1}{2}$ and any $\theta \in (0,\frac{d-2}{2}]$,
\begin{equation}
    \Big\| |x|^{\frac{d-2}{2}-\theta}S_{V}(t)(u_0,u_1)\Big\|_{L_t^2L_x^{\frac{d}{\theta}}} +\Big\| |x|^{-1}S_{V}(t)(u_0,u_1)\Big\|_{L_{t,x}^2}\lesssim \|(u_0,u_1)\|_{\dot{\mathcal{H}}^{\frac{1}{2}}}.
\end{equation}
	\item If $F=F_1+F_2$, then
	\begin{equation}\label{str-uni}
	\begin{aligned}
	&\|u\|_{W_1}+\|u\|_{S_1} +\| |x|^{\frac{1}{2}}u\|_{L_{t,x}^{\frac{2(d+1)}{d-3}}}+\| |x|^{\frac{d-2}{2}-\frac{d+1}{2p}}u\|_{L_{t,x}^{2p}}\\&\lesssim \|(u_0,u_1)\|_{\dot{\mathcal{H}}^{1}}+\|F_1\|_{N_1}+ \sum_{l\in \mathbb{Z}} 2^{\frac{l}{2}}\|F_2\|_{ L_{t,x}^2\left(\mathbb{R} \times\left\{ 2^l \le |x| \le 2^{l+1}\right\}\right)}.
	\end{aligned}
	\end{equation}
\end{enumerate}
    
\end{lemma}
\begin{proof}
 Estimate~\eqref{str-small&energy sub} is a direct application of Theorem~\ref{Thm:strichartz}.

 For $\frac{1}{2}<s_c<1$, choose $r$ so that
	\[
	\frac{1}{2}-\frac{s_c}{d-1}<\frac{1}{r}<
	\frac{1}{2}-\frac{1}{2(d-1)},\qquad
	\alpha=\frac{d}{r}+s_c-\frac{d-1}{2}.
	\]
	This interval is nonempty since $s_c>\frac{1}{2}$. The left inequality gives
	$\alpha>\frac{1}{r}$, and the right inequality gives
	$\frac{1}{2}+\frac{d-1}{r}<\frac{d-1}{2}$, so $(2,r)$ is admissible for radial wave estimates.
	Writing $u=S_V(t)(u_0,u_1)$ and using $\frac{d}{r}-\alpha=\frac{d-1}{2}-s_c$,
	we obtain from Lemma~\ref{thm-RadialSob} and the homogeneous estimate in
	Theorem~\ref{Thm:strichartz} that
	\[
	\bigl\||x|^{\frac{d-1}{2}-s_c}u\bigr\|_{L_t^2L_x^\infty}
	\lesssim \bigl\||\nabla|^\alpha u\bigr\|_{L_t^2L_x^r}
	\lesssim \|(u_0,u_1)\|_{\dot{\mathcal H}^{s_c}}.
	\]
	The $Z_{s_c}$ bound in \eqref{str: lin weighted} follows from
	Corollary~\ref{cor:weighted L2} with $\beta=s_c+\frac{1}{2}$.

At $s_c=\frac{1}{2}$, Lemmas~\ref{thm-RadialSob} and~\ref{lem:eqvnorm} give
$$
\aligned
&\Big\| |x|^{\frac{d-2}{2}-\theta}S_{V}(t)(u_0,u_1)\Big\|_{L_t^2L_x^{\frac{d}{\theta}}}+\Big\||x|^{-1}S_{V}(t)(u_0,u_1)\Big\|_{L_{t,x}^2} \\&\lesssim \| \nabla^{\frac{d}{q}-\frac{d-2}{2}} S_{V}(t)(u_0,u_1)\|_{L_t^2L_x^{q}}
\lesssim \| {\sqrt{\mathcal{L}_V}}^{\frac{d}{q}-\frac{d-2}{2}} S_{V}(t)(u_0,u_1)\|_{L_t^2L_x^{q}}.
\endaligned
$$
Choosing $q$ sufficiently close to $\frac{2(d-1)}{d-2}$ gives
$$
\||x|^{\frac{d-2}{2}-\theta}S_{V}(t)(u_0,u_1)\|_{L_t^2L_x^{\frac{d}{\theta}}}+\||x|^{-1}S_{V}(t)(u_0,u_1)\|_{L_{t,x}^2} \lesssim \|(u_0,u_1)\|_{\dot{\mathcal{H}}^{\frac{1}{2}}}.
$$

Now we are left to prove \eqref{str-uni}.  Let $\|u\|_X$ denote the left-hand side of \eqref{str-uni}. Notice that for the Duhamel term,
\[
	\begin{aligned}
	&\left\|\int_0^\infty S_V(t-\mu)(0,F(\mu))\,d\mu\right\|_X
	\\&\lesssim
	\left\|\int_0^\infty
	\mathbf S_V(-\mu)\binom{0}{F(\mu)}\,d\mu
	\right\|_{\dot{\mathcal H}^{1}}
\\&\lesssim \|F_1\|_{N_1}
	+\sum_{l\in\mathbb Z}2^{\frac l2}
	\|F_2\|_{L_{t,x}^2([0,\infty)\times\{2^l\le |x|\le 2^{l+1}\})}.
	\end{aligned}
\]
The last inequality follows from \eqref{str-small&energy sub}, Sobolev Embedding and Corollary~\ref{weighted_L2_endpoint}
This handles the Duhamel term for the solution, by Christ-Kiselev lemma.
The free wave part $S_V(t)(u_0,u)$ can be handled by \eqref{str-small&energy sub}. Thus we finished the proof. 
\end{proof}

The following estimate will be useful in the uniqueness argument.
\begin{lemma}\label{uniq}
	Let $(u_0,u_1)\in\dot H^{s_c}\times\dot H^{s_c-1}$. Suppose that $u$ has these initial data, satisfies $\|u\|_{W_{s_c}\cap S_{s_c}(I\times\RR^d)}<\infty$, and solves
	$$
	\left( \square+V\right)u+|u|^{p-1}u=0.
	$$
	Then, for $\frac{1}{2}\le s_c\le 1$ and $[0,T]\subset I$,
	\begin{equation}
	\|\vec u(T)\|_{\dot{\mathcal{H}}^{s_c}} \lesssim \|\vec u(0)\|_{\dot{\mathcal{H}}^{s_c}}\cdot e^{C_{s_c}\int_0^T\int_{\RR^d} |u(t,x)|^{\frac{2(d+1)}{d-2s_c}}\ud x\ud t}.
	\end{equation}
\end{lemma}
\begin{proof}
	Let $u_{\rm lin}(t,x)$ be the solution of $(\square+V)u_{\rm lin}=0$ with the same initial data as $u(t,x)$. Choose $t_1$ so that 
	$$
	\|u\|_{S_{s_c}([0,t_1]\times \RR^d)} \lesssim \eps_0,
	$$
	where $\eps_0$ is sufficiently small that
	$$\|u-u_{\rm lin}\|_{W_{s_c}([0,t_1]\times \RR^d)}\lesssim \|u\|_{S_{s_c}([0,t_1]\times \RR^d)}^{p-1} \|u\|_{W_{s_c}([0,t_1]\times \RR^d)}\le \frac{1}{2} \|u\|_{W_{s_c}([0,t_1]\times \RR^d)}.$$
	It follows that
	\begin{equation}\label{critical}
	\|u\|_{W_{s_c}([0,t_1]\times \RR^d)}\le 2   \|u_{\rm lin}\|_{W_{s_c}([0,t_1]\times \RR^d)} \le 2C(d) \|(u_0,u_1)\|_{\dot{\mathcal{H}}^{s_c}}.
	\end{equation}
	Hence,
	\begin{align*}
	\|\vec u(t)-\vec u_{\rm lin}(t)\|_{\dot{\mathcal{H}}^{s_c}} &\lesssim \|u\|_{S_{s_c}([0,t_1]\times \RR^d)}^{p-1}\|u\|_{W_{s_c}([0,t_1]\times \RR^d)} \\&\le 2C(d)\eps_0^{p-1}\|(u_0,u_1)\|_{\dot{\mathcal{H}}^{s_c}},
	\end{align*}
	which implies that, for $t\in [0,t_1]$,
	$$
	\|\vec u(t)\|_{\dot{\mathcal{H}}^{s_c}} \le \|\vec u_{\rm lin}(t)\|_{\dot{\mathcal{H}}^{s_c}} +2C(d)\eps_0^{p-1}\|(u_0,u_1)\|_{\dot{\mathcal{H}}^{s_c}} \le 2\|(u_0,u_1)\|_{\dot{\mathcal{H}}^{s_c}}.
	$$

	For a given $T$, we divide the interval $[0,T]$ into subintervals such that
	$$
	\|u\|_{S_{s_c}(I_k \times \RR^d)}\lesssim \eps_0 ,\quad 0\le k \le N-1.
	$$
	Then we have 
	$$
	\int_0^T\int |u(t,x)|^{\frac{(d+1)(p-1)}{2}}\ud x\ud t \gtrsim  (N-1)\eps_0^{\frac{(d+1)(p-1)}{2}}.
	$$
	Iterating \eqref{critical} over the $N$ subintervals, with $t_N=T$, gives
	$$
	\|\vec u(t_N)\|_{\dot{\mathcal{H}}^{s_c}} \le 2^{N}\|\vec u(0)\|_{\dot{\mathcal{H}}^{s_c}}.
	$$
	Combining these estimates and recalling that $\frac{d}{2}-s_c=\frac{2}{p-1}$, we have
	\begin{equation}
	\|\vec u(T)\|_{\dot{\mathcal{H}}^{s_c}} \le  2e^{\ln (2) \eps_0^{-\frac{2(d+1)}{d-2s_c}} \int_0^T\int |u(t,x)|^{\frac{2(d+1)}{d-2s_c}}\ud x\ud t }\cdot \|\vec u(0)\|_{\dot{\mathcal{H}}^{s_c}}.
	\end{equation}

\end{proof}
\Needspace{5\baselineskip}\noindent
$\bullet$ \textbf{Small-data theory in the critical Sobolev space.}
\begin{proof}[Proof of Lemma~\ref{WP:smalldata}]
	We use the standard iteration scheme
\begin{align}\label{pf:WP:smalldata}
	\phi_{k}(t,x)=S_{V}(t)(u_0,u_1)+\int_0^t S_{V}(t-\mu)(0,-F(\phi_{k-1}(\mu,x)))\ud \mu,\quad \phi_0=0.
	\end{align}

By \eqref{str-small&energy sub},
	\begin{align*}
	\|\phi_k\|_{S_{s_c}\cap W_{s_c}}
	\lesssim\|(u_0,u_1) \|_{\dot{\mathcal{H}}^{s_c}} +\|\phi_{k-1}\|_{W_{s_c}}\|\phi_{k-1}\|_{S_{s_c}}^{p-1}.
	\end{align*}
	Therefore, if the initial data satisfy $\|u_0\|_{\dot H^{s_c}(\RR^d)}+\|u_1\|_{\dot H^{s_c-1}(\RR^d)}\le\epsilon$,  
	then for each $k\ge1$,
	\begin{equation}\label{seq-small}
	\|\phi_k\|_{S_{s_c}\cap W_{s_c}} \lesssim \eps.
	\end{equation}
	Let $\Omega_R=\{(t,x):0\le t\le T,\ |x|\le R-t\}$.
	By \eqref{seq-small}, for $k\ge2$ and sufficiently small $\eps$, we have
	\begin{align*}
	&\| \phi_k-\phi_{k-1}\|_{L_{t,x}^{\frac{2(d+1)}{d-1}}(\Omega_R)} \\
	&\lesssim \| \phi_{k-1}-\phi_{k-2}\|_{L_{t,x}^{\frac{2(d+1)}{d-1}}(\Omega_R)} \times \left(\|\phi_{k-1}\|_{S_{s_c}(\Omega_R)}+\|\phi_{k-2}\|_{S_{s_c}(\Omega_R)} \right) ^{p-1}\\& \le \frac{1}{2}\| \phi_{k-1}-\phi_{k-2}\|_{L_{t,x}^{\frac{2(d+1)}{d-1}}(\Omega_R)}.
	\end{align*}
	Since $\phi_0=0$ and $\Omega_R$ has finite measure, the initial difference satisfies
	$$
	\| \phi_1-\phi_0\|_{L_{t,x}^{\frac{2(d+1)}{d-1}}(\Omega_R)}  \lesssim C_R 	\| \phi_1-\phi_0\|_{S_{s_c}(\Omega_R)} <\infty.
	$$

Consequently, on each such cone,
	$$
	\phi_k \rightarrow \phi\quad\text{in }L_{\mathrm{loc}}^{\frac{2(d+1)}{d-1}}(\Omega_R).
	$$
Moreover,
	$$
	|\phi_k|^{p-1}\phi_k \rightarrow |\phi|^{p-1}\phi\quad\text{in }L_{\mathrm{loc}}^{1}(\Omega_R).
	$$
Indeed,
	\begin{align*}
	&\Big\||\phi_k|^{p-1}\phi_k-|\phi|^{p-1}\phi\Big\|_{L^1(\Omega_R)}\\
 &\qquad\lesssim |\Omega_R|^{\frac{d-1}{2(d+1)}}
	\left( \big\||\phi_{k}|^{p-1}\big\|_{L_{t,x}^{\frac{d+1}{2}}}+	\big\||\phi|^{p-1}\big\|_{L_{t,x}^{\frac{d+1}{2}}}\right) \cdot \| \phi_{k}-\phi\|_{L_{t,x}^{\frac{2(d+1)}{d-1}}}.
	\end{align*}
	Hence $\phi$ is a weak solution of \eqref{NLWV}.
	By Fatou's lemma,
	\begin{equation}\label{d+1/2}
	\|\phi\|_{ S_{s_c}} \le \liminf_{k\to\infty} \|\phi_k\|_{ S_{s_c}} \lesssim \| \phi_1\|_{S_{s_c}} \lesssim \|(u_0,u_1) \|_{\dot{\mathcal{H}}^{s_c}}.
	\end{equation}
	To bound the remaining norm, observe that for every $h \in C_0^{\infty}(\RR^{1+d})$,
	$$
	\left\langle \phi_k,h\right\rangle \rightarrow 	\left\langle \phi,h \right\rangle.
	$$
	Since $\|\phi_k\|_{W_{s_c}}<\eps$, we have
	\begin{equation}\label{weak norm}
	|	\left\langle \phi_k,h\right\rangle | \le \eps \||\nabla|^{\frac{1}{2}-s_c}h\|_{L_{t,x}^{\frac{2(d+1)}{d+3}}}.
	\end{equation}
	It follows directly that $\|\phi\|_{W_{s_c}}<\eps$.
	Combining this fact with \eqref{d+1/2} and Lemma~\ref{uniq}, we deduce that the weak solution is the strong solution. 
It remains to prove uniqueness.
	Let $\phi_{(1)},\phi_{(2)}$ be two solutions to \eqref{NLWV} with the same initial data and set $\tilde{\phi}=\phi_{(1)}-\phi_{(2)}$. Then $\tilde{\phi}(t,x)$ solves 
	$$
	\left( \square +V\right)\tilde{\phi}=|\phi_{(2)}|^{p-1}\phi_{(2)}-|\phi_{(1)}|^{p-1}\phi_{(1)}, \quad \tilde{\phi}(0,x)=\tilde{\phi}_t(0,x)=0 .
	$$

	Choose the intervals $[t_{k-1},t_k]$ so that on each region $\Omega_k=\{(t,x):t_{k-1}\le t\le t_k,\ |x|\le R-t\}$ we have
	$$
	\|\phi_{(1)}\|_{S_{s_c}(\Omega_k)}+\|\phi_{(2)}\|_{S_{s_c}(\Omega_k)} \lesssim \eps_0.
	$$
	Choose $\eps_0$ so that $C\eps_0^{p-1}\le\frac12$. The Strichartz estimate then gives
	\[\begin{aligned}
	\|\tilde{\phi}\|_{L_{t,x}^\frac{2(d+1)}{d-1}(\Omega_k)}&\le C \left( \|\phi_{(1)}\|_{S_{s_c}(\Omega_k)}+\|\phi_{(2)}\|_{S_{s_c}(\Omega_k)}\right) ^{p-1}\|\tilde{\phi}\|_{L_{t,x}^\frac{2(d+1)}{d-1}(\Omega_k)}\\
	&\le \frac{1}{2}\|\tilde{\phi}\|_{L_{t,x}^\frac{2(d+1)}{d-1}(\Omega_k)}.
	\end{aligned}\]
	For every $R>0$, the norm on the left is finite because
	$$
	\|\tilde{\phi}\|_{L_{t,x}^\frac{2(d+1)}{d-1}(\Omega_k)}\lesssim C_R \|\tilde{\phi}\|_{L_{t,x}^\frac{2(d+1)}{d-2s_c}(\Omega_k)} <\infty.
	$$
	Repeating this argument over finitely many intervals gives
	$$\tilde{\phi} \equiv 0, \quad t\in [0,T].$$
	This proves the uniqueness of the solution.
\end{proof}

\noindent$\bullet$ \textbf{Well-posedness theory in the energy space.}

\begin{proof}[Proof of Lemma~\ref{WP:energydata}]
	We again use the standard iteration scheme
	\begin{align}\label{pf:WP:energydata}
	\varphi_{k}(t,x)=S_{V}(t)(u_0,u_1)+\int_0^t S_{V}(t-\mu)(0,-F(\varphi_{k-1}(\mu,x)))\ud \mu,\quad \varphi_0=0.
	\end{align}
	When $s_c>\frac{1}{2}+\frac{1}{d}$, estimate~\eqref{str-small&energy sub} gives
	\begin{align*}
	&\|\varphi_k\|_{S_1\cap W_1}+\|\varphi_{k}\|_Y
	\lesssim\|(u_0,u_1)\|_{\dot{\mathcal{H}}^{1}} +\|\varphi_{k-1}\|_{W_1}\||\varphi_{k-1}|^{p-1}\|_{L_{t,x}^{\frac{d+1}{2}}}
	\\&\lesssim \|(u_0,u_1)\|_{\dot{\mathcal{H}}^{1}}+T^{(1-s_c)(p-1)}\|\varphi_{k-1}\|_{W_1}\|\varphi_{k-1}\|_Y^{p-1}.
	\end{align*}
Next, we estimate the differences between successive iterates.
	\begin{equation}\label{cauchy seq}
	\aligned
	&\| \varphi_k-\varphi_{k-1}\|_{L_{t,x}^{\frac{2(d+1)}{d-1}}(\Omega_R)} \\
	&\lesssim T^{(1-s_c)(p-1)}\| \varphi_{k-1}-\varphi_{k-2}\|_{L_{t,x}^{\frac{2(d+1)}{d-1}}(\Omega_R)}\\
	&\qquad\times \left(\|\varphi_{k-1}\|_Y+\|\varphi_{k-2}\|_Y \right) ^{p-1}.
	\endaligned
	\end{equation}
	Taking $T=cE(0)^{-\frac{1}{2(1-s_c)}}$ and $c$ small enough, we deduce from \eqref{cauchy seq} that the iterates converge locally on $I\times\RR^d$. More precisely,
	$$
	\varphi_k \rightarrow \varphi\quad\text{in }L_{\mathrm{loc}}^{\frac{2(d+1)}{d-1}}(I\times\RR^d).
	$$
Consequently,
	$$
	|\varphi_k|^{p-1}\varphi_k \rightarrow |\varphi|^{p-1}\varphi\quad\text{in }L_{\mathrm{loc}}^{1}(I\times\RR^d).
	$$
	Hence $\varphi$ is a weak solution of \eqref{NLWV}.
	By Fatou's lemma, for any finite time interval $I$, we obtain
	\begin{equation}\label{energy-fatou}
	\begin{aligned}
	&\|\varphi\|_{S_1(I)}+\|\varphi\|_{Y(I)} \\
	&\le \liminf_{k\to\infty}\Bigl(\|\varphi_k\|_{S_1(I)}+\|\varphi_k\|_{Y(I)}\Bigr)\\
	&\lesssim \| \varphi_1\|_{S_1(I)}+\|\varphi_{1}\|_{Y(I)} \lesssim \|(u_0,u_1)\|_{\dot{\mathcal{H}}^{1}}.
	\end{aligned}
	\end{equation}
	Arguing as in \eqref{weak norm}, we obtain
	$
	\|\varphi\|_{W_1} <\infty.
	$
	We combine this bound with \eqref{energy-fatou} and the estimate
	$$
	\| \varphi\|_{S_{s_c}(I)} \lesssim |I|^{1-s_c} \| \varphi\|_{Y(I)} <\infty.
	$$
	The argument of Lemma~\ref{uniq} then shows that the weak solution is a strong solution in the $\dot H^1$ sense.

It remains to prove uniqueness.
	Let $\varphi_{(1)},\varphi_{(2)}$ be two solutions to \eqref{NLWV} with the same initial data and set $\tilde{\varphi}=\varphi_{(1)}-\varphi_{(2)}$. Then $\tilde{\varphi}(t,x)$ solves 
	$$
	\left( \square +V\right)\tilde{\varphi}=|\varphi_{(2)}|^{p-1}\varphi_{(2)}-|\varphi_{(1)}|^{p-1}\varphi_{(1)}, \quad \tilde{\varphi}(0,x)=\tilde{\varphi}_t(0,x)=0 .
	$$ 
	Choose the intervals $[t_{k-1},t_k]$ so that on each region $\Omega_k=\{(t,x):t_{k-1}\le t\le t_k,\ |x|\le R-t\}$ we have
	$$
	\|\varphi_{(1)}\|_{Y(\Omega_k)}+\|\varphi_{(2)}\|_{Y(\Omega_k)} \lesssim \eps_0.
	$$
	For fixed $T$, choose $\eps_0$ so that $CT^{(1-s_c)(p-1)}\eps_0^{p-1}\le\frac12$. The Strichartz estimate then gives
	\begin{align*}
	\|\tilde{\varphi}\|_{L_{t,x}^\frac{2(d+1)}{d-1}(\Omega_k)}&\le CT^{(1-s_c)(p-1)} \left( \|\varphi_{(1)}\|_{Y(\Omega_k)}+\|\varphi_{(2)}\|_{Y(\Omega_k)}\right) ^{p-1}\|\tilde{\varphi}\|_{L_{t,x}^\frac{2(d+1)}{d-1}(\Omega_k)}\\& \le \frac{1}{2}\|\tilde{\varphi}\|_{L_{t,x}^\frac{2(d+1)}{d-1}(\Omega_k)}.
	\end{align*}
	
	For every $R>0$, the norm on the left is finite because
	$$
	\|\tilde{\varphi}\|_{L_{t,x}^\frac{2(d+1)}{d-1}(\Omega_k)}\lesssim C_R \|\tilde{\varphi}\|_{L_{t,x}^\frac{2(d+1)}{d-2}(\Omega_k)} <\infty.
	$$
	Repeating this argument over finitely many intervals gives
	$$\tilde{\varphi} \equiv 0, \quad t\in [0,T].$$
	This proves the uniqueness of the solution.
\end{proof}

\noindent
$\bullet$ \textbf{Perturbation lemma.}

\begin{proof}[Proof of Lemma~\ref{perturbation lemma}]\label{appendix-perturbation}
	By time translation, assume $t_0=0$. 

	The difference $h=u-\tilde u$ satisfies
	\begin{equation}\label{equ-error}
	\left\{\begin{array}{c}\aligned
	\left(\square+V \right)  h&=-|\tilde{u}+h|^{p-1}(\tilde{u}+h)+|\tilde{u}|^{p-1}\tilde{u}-e \\ 
	h(0)&=u_0-\tilde{u}_0, \quad h_t(0)=u_1-\tilde{u}_1.
	\endaligned
	\end{array}\right.
	\end{equation}

	By hypothesis, $\|\tilde u\|_{S_{s_c}(I)}\le\delta$ and $\|\tilde u\|_{W_{s_c}(I)}\le M$. We partition $I$ into intervals $I_j$, $0\le j\le N$, such that \[
	\|\tilde u\|_{W_{s_c}(I_j)}\le\delta,
	\qquad
	N\le1+\left(\frac M{\delta}\right)^{\frac{2(d+1)}{d-1}}.
	\]

	Recall that
$
	\left\|\left(h_0 ,h_1\right)\right\|_{\dot{H}^{s_c} \times \dot{H}^{s_c-1 }}\leq \epsilon.
$
	Therefore,
	$$\left\|S_{V}(t)\left(h_0, h_1\right)\right\|_{S_{s_c}\left(I_0\right)\cap W_{s_c}(I_0)} \lesssim \epsilon.$$
	Thus, applying the contraction mapping principle to \eqref{equ-error}, we obtain a unique local solution $h$. 
	
For $s_c=\frac{1}{2}$ or $p\ge2$, we obtain
	\begin{align*}
	\| h\|_{S_{s_c}\cap W_{s_c}}&\lesssim\eps+\|F(\tilde{u}+h)-F(\tilde{u})\|_{N_{s_c}}+\|e\|_{N_{s_c}}
	\\&\lesssim  \eps+\| \tilde{u}\|_{W_{s_c}}\|h \|_{S_{s_c}}^{p-1}+ \|h\|_{W_{s_c}}\|\tilde{u}+h\|_{S_{s_c}}^{p-1}+\|\tilde u\|_{W_{s_c}}\|\tilde u\|_{S_{s_c}}^{p-2}\|h\|_{S_{s_c}}\\&\lesssim \eps+ \delta \|h\|_{S_{s_c}}^{p-1}+\|h\|_{W_{s_c}}\|h\|_{S_{s_c}}^{p-1}+\delta^{p-1}\| h\|_{W_{s_c}}+\delta^{p-1}\|h\|_{W_{s_c}}.
	\end{align*}
Set
	\begin{equation}
	B(t)=\|h\|_{W_{s_c}([0,t])}+\|h\|_{S_{s_c}([0,t])}.
	\end{equation}
	The function $B$ is continuous and $B(0)=0$. The preceding estimate gives
	\begin{equation}
	B(t) \le C\left(\epsilon+\delta^{p-1} B(t)+\delta B(t)^{p-1}+B(t)^p\right),\quad t\in I_0.
	\end{equation}
	For $1<p<2$ and $s_c>\frac{1}{2}$, set
	\begin{equation}
 C(t)=\|h\|_{W_{s_c}([0,t])}+\|h\|_{S_{s_c}([0,t])}+\|h\|_{X_{s_c}([0,t])}.
	\end{equation}
The Strichartz estimates give
	\[
	\begin{aligned}
	&\|h\|_{ S_{s_c}\cap W_{s_c}\cap X_{s_c}}\lesssim \epsilon+
	\left\|
	|x|^{\frac{(3-2s_c)(d-1-2s_c)}{2(d-2s_c)}}
	\bigl(F(\tilde u+h)-F(\tilde u)\bigr)
	\right\|_{L_t^{\frac{2(d-2s_c)}{d+3-4s_c}}L_x^2}\\&\lesssim \epsilon+
	\bigl(\|\tilde{u}\|_{S_{s_c}} ^{p-1}+\|h\|_{S_{s_c}} ^{p-1}\bigr)
	\|h\|_{X_{s_c}}^{\frac{3-2s_c}{d-2s_c}}
	\|h\|_{S_{s_c}}^{\frac{d-3}{d-2s_c}},\qquad t\in I_0.
	\end{aligned}
	\]
	Then we have
	$$C(t) \le C\left( \epsilon+\delta^{p-1}C(t) +C(t)^p\right). $$
	We can choose the constants so that
	\begin{align*}
	K = 10C, \quad \delta \le  \frac{1}{(10C)^{\frac{1}{p-1}}},\quad C(K\epsilon)^{p-1} \le \frac{1}{10}.
	\end{align*}
	Then, by a continuity argument,  $B(t)+C(t) \le  10K\epsilon  $ for $t\in I_0$  and therefore  $$B(t)+C(t) \le  10K^N\epsilon ,\quad   t\in I=[0,T],$$ which further implies $\|(h,h_t)\|_{L_t^\infty(\dot H^{s_c}\times \dot H^{s_c-1})}\le C(M)\eps.$
\end{proof}

\noindent

\Needspace{5\baselineskip}
$\bullet$ \textbf{A finite spacetime norm implies scattering.}
\begin{proof}[Proof of Lemma~\ref{spacetime-bound}]
	Since the equation is invariant under time reversal, it suffices to consider the limit $t\to+\infty$. On any finite interval $[a,b]$, the Strichartz estimates give 
	\begin{align*}\label{pf:scattering norm-equiv}
	\|u\|_{W_{s_c}([a,b]\times \RR^d)}& \lesssim \|(u(a,\cdot), u_t(a,\cdot))\|_{\dot{\mathcal{H}}^{s_c} } +  \| (-|u|^{p-1}u)\|_{N_{s_c}([a,b]\times \RR^d)}\\
	& \lesssim \|(u(a,\cdot), u_t(a,\cdot))\|_{\dot{\mathcal{H}}^{s_c}} +  \|u\|_{S_{s_c}([a,b] \times \RR^d)}^{p-1} \| u\|_{W_{s_c}([a,b]\times \RR^d)}.
	\end{align*}
	The last inequality follows from the fractional chain rule. Since $\|u\|_{S_{s_c}([T_0,\infty)\times\RR^d)}<\infty$, we may choose $a$ sufficiently large that $\|u\|_{S_{s_c}([a,\infty)\times\RR^d)}^{p-1}<\frac12$. Using this smallness and the local bound $\|u\|_{W_{s_c}([a,b]\times\RR^d)}<\infty$,
	we obtain
	\[
	\| u\|_{W_{s_c}([a,b]\times \RR^d)} \lesssim  \|(u(a,\cdot), u_t(a,\cdot))\|_{\dot{\mathcal{H}}^{s_c}} < \infty.
	\]
	Here the finiteness of the $\dot{H}^{s_c}\times \dot{H}^{s_c-1}$ norm follows from the definition of a solution. The upper bound is independent of the right endpoint $b$. Combining this uniform bound with the fact that the matrix operator $\mathbf{S}_{V_a}(t)$ is uniformly bounded on $\dot{\mathcal H}^{s_c}$ gives
	\begin{align*}
	&  \limsup_{t_1, t_2 \rightarrow +\infty} \left\|\mathbf{S}_{V_a}(-t_2) \begin{pmatrix} u(t_2,\cdot)\\ u_t(t_2,\cdot)\end{pmatrix} - \mathbf{S}_{V_a} (-t_1) \begin{pmatrix} u(t_1,\cdot)\\ u_t(t_1,\cdot)\end{pmatrix}\right\|_{\dot{\mathcal{H}}^{s_c} } \\
	&\lesssim \limsup_{t_1, t_2 \rightarrow +\infty} \left\|\begin{pmatrix} u(t_2,\cdot)\\ u_t(t_2,\cdot)\end{pmatrix} - \mathbf{S}_{V_a} (t_2-t_1) \begin{pmatrix} u(t_1,\cdot)\\ u_t(t_1,\cdot)\end{pmatrix}\right\|_{\dot{\mathcal{H}}^{s_c} } \\
	&\lesssim  \limsup_{t_1, t_2 \rightarrow +\infty}  \| (-|u|^{p-1}u)\|_{N_{s_c} ([t_1,t_2]\times \RR^d)}\\
	&\lesssim   \limsup_{t_1, t_2 \rightarrow +\infty}  \left\lbrace \|u\|_{S_{s_c}([t_1,t_2] \times \RR^d)}^{p-1} \| u\|_{W_{s_c}([t_1,t_2]\times \RR^d)}\right\rbrace  = 0.
	\end{align*}
	Thus $\mathbf{S}_{V_a}(-t)\vec u(t)$ converges in $\dot{\mathcal H}^{s_c}$ as $t\to+\infty$. Denote its limit by $(u_0^+,u_1^+)$. Then
	\[
	\lim_{t \rightarrow +\infty} \left\|\mathbf{S}_{V_a}(-t) (u(t,\cdot), u_t(t,\cdot)) - (u_0^+, u_1^+)\right\|_{\dot{\mathcal{H}}^{s_c}} = 0.
	\]
\end{proof}

\noindent

\Needspace{5\baselineskip}
$\bullet$ \textbf{Finite energy for the low-frequency solution on a small interval.}
\begin{proof}[Proof of Lemma~\ref{lem:regularity-v-uniqueness}]
By the local theory and Lemma~\ref{lem:modified-WP}, $v=u-w$ satisfies
\[
 \vec v\in C([0,T];\dot{\mathcal H}^{s_c})\cap
 \in S_{s_c}([0,T]).
\]
and solves
$(\square+V)v+F_w(v)=0$, where
\[
 F_w(v)=\left(1-\chi\left(\frac{v+w}{w}\right)\right)|v+w|^{p-1}(v+w).
\]
By using the mean value theorem gives, uniformly in $w$,
\begin{equation}\label{eq:fw-lipschitz}
 |F_w(v_1)-F_w(v_2)|
 \lesssim (|v_1|^{p-1}+|v_2|^{p-1})|v_1-v_2|.
\end{equation}

Let $I=[0,T_*]$, where $0<T_*\le T$ will be chosen below.
With $w$ and the data $\vec v(0)=\vec u(0)-\vec w(0)$ fixed, define
\[
 \Phi(v)(t)=S_V(t)\vec v(0)
 -\int_0^t S_V(t-\mu)(0,F_w(v(\mu)))\ud\mu .
\]
We work with radial functions with these initial data such that
$\vec v\in C(I;\dot{\mathcal H}^{s_c}\cap\dot{\mathcal H}^1)$ and
\[
 \|v\|_{X(I)}:=
 \|\vec v\|_{L_t^\infty(I;\dot{\mathcal H}^1)}
 +\|v\|_{S_1(I)}
 +\big\||x|^{\frac{d-2}{2}-\frac{d+1}{2p}}v\big\|_{L_{t,x}^{2p}(I)}
 <\infty.
\]
Choose $K=2^J\simeq T_*$ and set
$\Omega_j=I\times\{2^j\le |x|<2^{j+1}\}$.
All time norms below are taken over $I$ unless otherwise indicated.

\medskip
\noindent\textit{Energy estimates.}
For $|x|<K$, we use \eqref{str-uni} and the dual of
Corollary~\ref{weighted_L2_endpoint}. For $|x|\ge K$, we use the
homogeneous estimate and Minkowski's inequality. Since $p\ge\frac d{d-2}$
and $|F_w(v)|\lesssim |v|^p$, H\"older's inequality and radial Sobolev
embedding give
\begin{align}
\|\Phi(v)\|_{X(I)}&\lesssim \|\vec v(0)\|_{\dot{\mathcal H}^1}
 +\sum_{j<J}2^{\frac j2}\|F_w(v)\|_{L_{t,x}^2(\Omega_j)}
 +\|F_w(v)\|_{L_t^1L_x^2(|x|\ge K)}\notag\\
 &\quad\lesssim \|\vec v(0)\|_{\dot{\mathcal H}^1}
 +\sum_{j<J}2^{\frac j2}\|v\|_{L_{t,x}^{2p}(\Omega_j)}^p
 +T_*\|v\|_{L_t^\infty L_x^{2p}(|x|\ge K)}^p\notag\\
 &\quad\lesssim \|\vec v(0)\|_{\dot{\mathcal H}^1}
 +\sum_{j<J}2^{j(1-s_c)(p-1)}
 \big\||x|^{\frac{d-2}{2}-\frac{d+1}{2p}}v\big\|_{L_{t,x}^{2p}(\Omega_j)}^p\notag\\
 &\qquad\quad+T_*
 \|v\|_{L_{t,x}^\infty(|x|\ge K)}^{p-\frac d{d-2}}
 \|v\|_{L_t^\infty L_x^{\frac{2d}{d-2}}}^{\frac d{d-2}}\notag\\
 &\quad\lesssim \|\vec v(0)\|_{\dot{\mathcal H}^1}
 +\left(K^{(1-s_c)(p-1)}+T_*K^{\frac{d-(d-2)p}{2}}\right)
 \|v\|_{X(I)}^p\notag\\
 &\quad\lesssim \|\vec v(0)\|_{\dot{\mathcal H}^1}
 +T_*^{(1-s_c)(p-1)}\|v\|_{X(I)}^p .
 \label{eq:phi-energy-bound}
\end{align}
Here we used $\dot H^1\hookrightarrow L^{\frac{2d}{d-2}}$,
$\frac{d+2-(d-2)p}{2}=(1-s_c)(p-1)>0$ and $K\simeq T_*$.
Applying H\"older's inequality to \eqref{eq:fw-lipschitz} on the same
regions, we obtain
\begin{equation}\label{eq:phi-energy-difference}
\begin{aligned}
 \|\Phi(v_1)-\Phi(v_2)\|_{X(I)}
\lesssim T_*^{(1-s_c)(p-1)}
 \bigl(\|v_1\|_{X(I)}^{p-1}+\|v_2\|_{X(I)}^{p-1}\bigr)
 \|v_1-v_2\|_{X(I)} .
\end{aligned}
\end{equation}

\medskip
\noindent\textit{Critical Sobolev estimates.}
For $|x|<K$, we apply the dual of Corollary~\ref{cor:weighted L2}
with $\beta=\frac32-s_c$ .
For $|x|\ge K$, we use H\"older's inequality and radial Sobolev
embedding. Using the interior estimate
in \eqref{eq:phi-energy-bound} and $K\simeq T_*$, we obtain
\begin{align}
 &\left\|\int_0^t S_V(t-\mu)(0,F_w(v(\mu)))\ud\mu
 \right\|_{L_t^\infty\dot H^{s_c}}\notag\\
 &\quad\lesssim \big\||x|^{\frac32-s_c}F_w(v)\big\|_{L_{t,x}^2(|x|<K)}
 +\|\mathbf{1}_{|x|\ge K}F_w(v)\|_{L_t^1\dot H^{s_c-1}}\notag\\
 &\quad\lesssim \sum_{j<J}2^{j(\frac32-s_c)}
 \|F_w(v)\|_{L_{t,x}^2(\Omega_j)}
 +\|F_w(v)\|_{L_t^1L_x^{\frac{2d}{d+2-2s_c}}(|x|\ge K)}\notag\\
 &\quad\lesssim K^{1-s_c}\sum_{j<J}2^{\frac j2}
 \|F_w(v)\|_{L_{t,x}^2(\Omega_j)}\notag+T_*\|v\|_{L_t^\infty L_x^{d(p-1)}(|x|\ge K)}^{p-1}
 \|v\|_{L_t^\infty L_x^{\frac{2d}{d-2s_c}}}\notag\\
 &\quad\lesssim K^{p(1-s_c)}\|v\|_{X(I)}^p\notag+T_*
 \|v\|_{L_{t,x}^\infty(|x|\ge K)}^{p-1-\frac2{d-2}}
 \|v\|_{L_t^\infty L_x^{\frac{2d}{d-2}}}^{\frac2{d-2}}
 \|v\|_{L_t^\infty\dot H^{s_c}}\notag\\
 &\quad\lesssim K^{p(1-s_c)}\|v\|_{X(I)}^p
 +T_*K^{1-\frac{(d-2)(p-1)}2}
 \|v\|_{X(I)}^{p-1}\|v\|_{L_t^\infty\dot H^{s_c}}\notag\\
 &\quad\lesssim T_*^{(1-s_c)(p-1)}\|v\|_{X(I)}^{p-1}
 \bigl(T_*^{1-s_c}\|v\|_{X(I)}+\|v\|_{L_t^\infty\dot H^{s_c}}\bigr).
 \label{Fvw-sc}
\end{align}
Combining \eqref{Fvw-sc} with the homogeneous estimate, we obtain
\begin{equation}\label{eq:phi-critical-bound}
\begin{aligned}
 \|\Phi(v)\|_{L_t^\infty\dot H^{s_c}}
\lesssim \|\vec v(0)\|_{\dot{\mathcal H}^{s_c}}
 +T_*^{(1-s_c)(p-1)}\|v\|_{X(I)}^{p-1}\bigl(T_*^{1-s_c}\|v\|_{X(I)}
                 +\|v\|_{L_t^\infty\dot H^{s_c}}\bigr).
\end{aligned}
\end{equation}
Similarly, by \eqref{eq:fw-lipschitz},
\begin{equation}\label{eq:phi-critical-difference}
\begin{aligned}
 &\|\Phi(v_1)-\Phi(v_2)\|_{L_t^\infty\dot H^{s_c}}\\&\lesssim T_*^{(1-s_c)(p-1)}
 \bigl(\|v_1\|_{X(I)}^{p-1}+\|v_2\|_{X(I)}^{p-1}\bigr)
 \bigl(T_*^{1-s_c}\|v_1-v_2\|_{X(I)}
       +\|v_1-v_2\|_{L_t^\infty\dot H^{s_c}}\bigr).
\end{aligned}
\end{equation}

\noindent\textit{Contraction mapping.}
On the closed subset of the above space defined by
$\|v\|_{X(I)}\le 2C\|\vec v(0)\|_{\dot{\mathcal H}^1}$, use the metric
\[
 d_I(v_1,v_2)=T_*^{1-s_c}\|v_1-v_2\|_{X(I)}
 +\|\vec v_1-\vec v_2\|_{L_t^\infty(I;\dot{\mathcal H}^{s_c})}.
\]
This is a complete metric space containing the linear solution.
By \eqref{eq:phi-energy-difference}, \eqref{eq:phi-critical-difference},
\[
\begin{aligned}
 d_I(\Phi(v_1),\Phi(v_2))\le CT_*^{(1-s_c)(p-1)}
 \bigl(\|v_1\|_{X(I)}^{p-1}+\|v_2\|_{X(I)}^{p-1}\bigr)d_I(v_1,v_2).
\end{aligned}
\]
 Take
$
 T_*=\min\left\{T,\delta
 \|\vec v(0)\|_{\dot{\mathcal H}^1}^{-\frac1{1-s_c}}\right\}.
$
Since $T_*^{1-s_c}\|\vec v(0)\|_{\dot{\mathcal H}^1}\le\delta^{1-s_c}$,
we can choose $\delta>0$ small enough,
so that \eqref{eq:phi-energy-bound} and \eqref{eq:phi-critical-bound}
give a self-map and
\[
 d_I(\Phi(v_1),\Phi(v_2))\le\tfrac12 d_I(v_1,v_2).
\]
Thus $\Phi$ has a unique fixed point in this subset.
Since this fixed point belongs to $S_{s_c}(I)$ by interpolation,
the uniqueness argument in the proof of Lemma~\ref{WP:smalldata},
applied with \eqref{eq:fw-lipschitz}, identifies it with $v=u-w$,
so $\vec v\in C(I;\dot{\mathcal H}^{s_c}\cap\dot{\mathcal H}^1)$.
\end{proof}

\noindent
$\bullet$ \textbf{Modified small-data theory in the critical Sobolev space in $(t,x)$ coordinates.}
\begin{proof}[Proof of Lemma~\ref{lem:modified-WP}]
	The argument follows the proof of Lemma~\ref{small data theory-hyper}. We include the details.
	At $s_c=\frac12$, the proof requires no derivatives and follows the argument of Lemma~\ref{WP:smalldata}.
	For $\frac12<s_c<1$, we use a weighted norm to construct the contraction mapping.
	We define the iterates by
	\begin{equation}\label{pf:modified small data theory-tx}
	w_{k}(t,x)=S_{V}(t)(w_0,w_1)+\int_0^t S_{V}(t-\mu)\Big(0,-\chi \Big(\frac{u}{w_{k-1}}\Big)|u|^{p-1}u\Big)\ud \mu.
	\end{equation}

	\noindent
\textbf{Super-conformal case: $\frac{1}{2}<s_c<1$.}\par\nopagebreak[4]

	Set $F(w_k)=\chi\bigl(u/w_k\bigr)|u|^{p-1}u$. For $1< p<2$, take $r=2/p$ and apply Corollary~\ref{cor:weighted L2} to obtain
	\begin{equation}
	\begin{aligned}
	&\left\|\int_0^\infty S_{V}(-\mu) (0, F(w_{k-1})) \ud \mu\right\|_{\dot{H}^{s_c}} \lesssim \||x|^{2-\frac{1}{r}-s_c}F(w_{k-1})\|_{L_t^{2/p} L_x^2(\mathbb{R}^{1+d} )}
	\\&\lesssim
	\left\||x|^{\frac{2}{p-1}-\frac{1}{2}} w_{k-1}\right\|_{L_{t}^2 L_x^{\infty}}^{p-1}\cdot
	\left\|   |x|^{-(s_c+\frac{1}{2})}w_{k-1}\right\|_{L_{t,x}^2}.
	\end{aligned}
	\end{equation}
	Since $r<2$, the Christ--Kiselev lemma gives
	\begin{align}\label{contra}
	\begin{split}
	\| w_{k}\|_{X_{s_c}\cap Z_{s_c}\cap B_{s_c}}\lesssim \|(w_0,w_1)\|_{\dot{\mathcal{H}}^{s_c}}
+\| w_{k-1}\|^{p-1}_{X_{s_c}}\|w_{k-1}\|_{Z_{s_c}}.
	\end{split}
	\end{align}
	For $p>2$, take $r=\frac{2(d+1)}{d+5}$, so that $\frac1r=\frac{2}{d+1}+\frac12$.
By H\"older's inequality and the definitions of $X_{s_c}$ and $Z_{s_c}$,
	\begin{equation}
\begin{aligned}
&\left\|\int_0^\infty S_{V}(-\mu)(0,F(w_{k-1}))\ud\mu\right\|_{\dot H^{s_c}}
 \lesssim \big\||x|^{2-\frac1r-s_c}F(w_{k-1})\big\|_{L_t^r L_x^2}\\
&\quad\lesssim \|w_{k-1}\|_{S_{s_c}}^{p-1}
 \big\||x|^{2-\frac1r-s_c}w_{k-1}\big\|_{L_t^2 L_x^{\frac{2(d+1)}{d-3}}}\\
&\quad\le \|w_{k-1}\|_{S_{s_c}}^{p-1}
 \|w_{k-1}\|_{X_{s_c}}^{\frac4{d+1}}
 \|w_{k-1}\|_{Z_{s_c}}^{\frac{d-3}{d+1}} .
\end{aligned}
	\end{equation}
In dimension three, $r=1$ and the weighted factor is exactly $\|w_{k-1}\|_{X_{s_c}}$.

  \textbf{Conformal case: $s_c=\frac{1}{2}$}	
By \eqref{str-small&energy sub},	$$
	\begin{aligned}
	&\left\|\int_0^t S_{V}(t-\mu) (0, F(w_{k-1})) \ud \mu\right\|_{S_{\frac{1}{2}}\cap B_{\frac{1}{2}}} \lesssim \Big\||w_{k-1}|^{\frac{d+3}{d-1}}\Big\|_{L_{t,x}^{\frac{2(d+1)}{d+3}}}=\| w_{k-1}\|_{S_{\frac{1}{2}}}^{\frac{d+3}{d-1}}.
	\end{aligned}
	$$
	Thus, for any $\theta\in (0,\frac{d-2}{2}]$, 
	$$
\| |x|^{\frac{d-2}{2}-\theta} w_{k}\|_{L_t^2 L_x^{\frac{d}{\theta}}}+\| w_{k}\|_{S_{\frac{1}{2}}\cap B_{\frac{1}{2}}} \lesssim \|(w_0,w_1)\|_{\dot{\mathcal{H}}^{\frac{1}{2}}}+\| w_{k-1}\|_{S_{\frac{1}{2}}}^{\frac{d+3}{d-1}}.
	$$
	To prove contraction, we take the difference of the two cutoff factors.
	\begin{align}\label{differ}
	\chi\Big(\frac{u}{w}\Big)-\chi\Big(\frac{u}{\tilde{w}}\Big)&=\int_0^1\frac{\ud}{\ud t}\chi\left( \frac{u}{tw+(1-t)\tilde{w}}\right) \ud t \\&=-\int_0^1 \chi'
	\Big(\frac{u}{tw+(1-t)\tilde{w}}\Big)\left(\frac{u}{tw+(1-t)\tilde{w}} \right) ^2\frac{w-\tilde{w}}{u}\ud t.\notag
	\end{align}

	Using \eqref{differ}, we obtain
	$$
	\begin{aligned}
		&\left[\chi\left(\frac{u}{w_{k-1}}\right)-\chi \left( \frac{u}{w_{k-2}}\right) \right]|u|^{p-1} u \lesssim\left|w_{k-1}-w_{k-2}\right|\left(\left|w_{k-1}\right|^{p-1}+\left|w_{k-2}\right|^{p-1}\right).
	\end{aligned}
	$$
As a result,
\[
\begin{aligned}
\|w_k-w_{k-1}\|_{Z_{s_c}}
&\lesssim \|w_{k-1}-w_{k-2}\|_{Z_{s_c}}
\sum_{j=k-2}^{k-1}
\|w_j\|_{X_{s_c}}^{\frac4{d+1}}
\|w_j\|_{L_t^\infty\dot H^{s_c}}^{p-1-\frac4{d+1}}\\
&\lesssim \epsilon^{p-1}\|w_{k-1}-w_{k-2}\|_{Z_{s_c}} .
\end{aligned}
\]
	For sufficiently small initial data, the iterates $w_k$ therefore converge in the norm in \eqref{contra} to a solution $w$ of \eqref{e-high}.
\end{proof}
$\bullet$ \textbf{Modified small-data theory in weighted spaces in hyperbolic coordinates $(\tau,s)$.}

	In hyperbolic coordinates, the nonlinearity carries an additional exponentially decaying weight.

We claim that, for any fixed $\delta>0$,
$$
\|s^{-\frac{1}{2}-s_c}e^{-\delta s}S_{V_{a,h}}(\tau)\left(f,g \right)\|_{L_\tau^2 L_s^2} +
\|s^{\frac{d-1}{2}-s_c}e^{-\delta s}S_{V_{a,h}}(\tau)\left(f,g \right)\|_{L_\tau^2 L_s^{\infty}}\lesssim  \|(f,g)\|_{\dot{\mathcal{H}}^1}.
$$
\begin{proof}
By the radial Sobolev embedding in Lemma~\ref{thm-RadialSob}, for $\lambda>\frac{1}{2}$ we have 
\begin{align*}
&\|s^{-\frac{1}{2}-s_c}e^{-\delta s}S_{V_{a,h}}(\tau)\left(f,g \right)\|_{L_\tau^2 L_s^2} +
\|s^{\frac{d-1}{2}-s_c}e^{-\delta s}S_{V_{a,h}}(\tau)\left(f,g \right)\|_{L_\tau^2 L_s^{\infty}}
\\& \lesssim \| s^{-(s_c+\frac{1}{2}-\lambda)} \nabla^{\lambda}\left( e^{-\delta s}S_{V_{a,h}}(\tau)\left(f,g \right)\right) \|_{L_{\tau}^2L_s^2}.
\end{align*}
Taking $\lambda=1$ and applying the product rule, we obtain
\begin{align*}
&\left\|s^{\frac{1}{2}-s_c}\nabla\left(e^{-\delta s}S_{V_{a,h}}(\tau)(f,g)\right)\right\|_{L_\tau^2L_s^2}\\&\le \delta\left\|s^{\frac{1}{2}-s_c}e^{-\delta s}S_{V_{a,h}}(\tau)(f,g)\right\|_{L_\tau^2L_s^2}+\left\|s^{\frac{1}{2}-s_c}e^{-\delta s}\nabla S_{V_{a,h}}(\tau)(f,g)\right\|_{L_\tau^2L_s^2}.
\end{align*}
We estimate the two terms separately. For the first term,
\begin{align*}
&\left\|s^{\frac{1}{2}-s_c}e^{-\delta s}S_{V_{a,h}}(\tau)(f,g)\right\|_{L_\tau^2L_s^2}
=\left\|s^{-\frac{3}{2}}S_{V_{a,h}}(\tau)(f,g)\cdot s^{2-s_c}e^{-\delta s}\right\|_{L_\tau^2L_s^2}\\
&\le\sum_{l\in\ZZ}
\left\|s^{-\frac{3}{2}}S_{V_{a,h}}(\tau)(f,g)\right\|_{L_\tau^2L_s^2(2^l\le s\le2^{l+1})}\times\left\|s^{2-s_c}e^{-\delta s}\right\|_{L_s^\infty(2^l\le s\le2^{l+1})}\\
&\lesssim_{\delta,s_c}\sup_{l\in\ZZ}2^{-\frac{3}{2}l}
\left\|S_{V_{a,h}}(\tau)(f,g)\right\|_{L_\tau^2L_s^2(2^l\le s\le2^{l+1})}\\
&\lesssim_{\delta,s_c}\|(f,g)\|_{\dot{\mathcal H}^1}.
\end{align*}
For the second term,
\begin{align*}
&\left\|s^{\frac{1}{2}-s_c}e^{-\delta s}\nabla S_{V_{a,h}}(\tau)(f,g)\right\|_{L_\tau^2L_s^2}
=\left\|s^{-\frac{1}{2}}\nabla S_{V_{a,h}}\tau)(f,g)\cdot s^{1-s_c}e^{-\delta s}\right\|_{L_\tau^2L_s^2}\\
&\le\sum_{l\in\ZZ}
\left\|s^{-\frac{1}{2}}\nabla S_{V_{a,h}}(\tau)(f,g)\right\|_{L_\tau^2L_s^2(2^l\le s\le2^{l+1})}\times\left\|s^{1-s_c}e^{-\delta s}\right\|_{L_s^\infty(2^l\le s\le2^{l+1})}\\
&\lesssim_{\delta,s_c}\sup_{l\in\ZZ}2^{-\frac{l}{2}}
\left\|\nabla S_{V_{a,h}}(\tau)(f,g)\right\|_{L_\tau^2L_s^2(2^l\le s\le2^{l+1})}\\
&\lesssim_{\delta,s_c}\|(f,g)\|_{\dot{\mathcal H}^1}.
\end{align*}
Here both dyadic weight sums converge because $s_c<1$ and $\delta>0$, and the last inequality in each estimate follows from Lemma~\ref{lem:Morawetz}.
Combining the two estimates proves the claim.
	\end{proof}
\begin{proof}[Proof of Lemma~\ref{small data theory-hyper}]
	Write $(f,g)=(\tilde w_0,\tilde w_1)$. For $s_c>\frac{1}{2}$, choose a decomposition in \eqref{small data-hyper} for which the sum of the two norms is within $\epsilon$ of the infimum. At $s_c=\frac{1}{2}$, we use \eqref{small data-1/2} directly.
For $k\ge1$, define the Picard iterates by
	\begin{align}\label{pf:modified small data theory-hyper}
	w_{k}(\tau)&=w_{0}(\tau)+\int_0^\tau S_{V_{a,h}}(\tau-\mu)\left( 0,-e^{-\gamma_{d,p}\mu}\left(\frac{s}{\sinh s} \right) ^{2+\gamma_{d,p}}\chi\left( \frac{\tilde{u}}{w_{k-1}}\right) |\tilde{u}|^{p-1} \tilde{u} \right) \ud \mu,\\&
	w_0(\tau)=S_{V_{a,h}}(\tau)(f,g).
	\end{align}

For $s_c>\frac{1}{2}$, finite propagation speed gives
\[
 S_{V_{a,h}}(\tau)(\chi_k f,\chi_k g)(s)=0
 \qquad\text{whenever } k>s+\tau+1,
\]
since $\chi_k$ is supported in $|s-k|\le1$. Using $\sum_{k\ge0}\chi_k=1$
and applying Cauchy--Schwarz in $k$, we obtain
\[
\begin{aligned}
&\bigl|\Gamma(\tau,s)S_{V_{a,h}}(\tau)(f,g)(s)\bigr|^2\\
&\quad\le \Gamma(\tau,s)^2
 \left(\sum_{0\le k\le s+\tau+1}e^{2(s_c-\frac{1}{2})k}\right)
 \sum_{k\ge0}e^{-2(s_c-\frac{1}{2})k}
 \bigl|S_{V_{a,h}}(\tau)(\chi_k f,\chi_k g)(s)\bigr|^2\\
&\quad\lesssim_{s_c,\delta_0} e^{-\delta_0s}
 \sum_{k\ge0}e^{-2(s_c-\frac{1}{2})k}
 \bigl|S_{V_{a,h}}(\tau)(\chi_k f,\chi_k g)(s)\bigr|^2.
\end{aligned}
\]
The last inequality follows by summing the geometric series and using
\[
 e^{(s_c-\frac{1}{2})(s+\tau)}\Gamma(\tau,s)
 =e^{(s_c-\frac{1}{2})s}
  \left(\frac{s}{\sinh s}\right)^{s_c-\frac{1}{2}+\delta_0}
 \lesssim_{s_c,\delta_0}e^{-\delta_0s/2}.
\]
Integrating with the spatial weight in $Z_{s_c}$, or taking the weighted
spatial supremum before integrating in $\tau$ for $X_{s_c}$, gives
\[
\begin{aligned}
&\bigl\|\Gamma S_{V_{a,h}}(\tau)(f,g)\bigr\|_{Z_{s_c}\cap X_{s_c}}^2\\
&\qquad\lesssim_{s_c,\delta_0}
 \sum_{k\ge0}e^{-2(s_c-\frac{1}{2})k}
 \bigl\|e^{-\delta_0s/2}S_{V_{a,h}}(\tau)(\chi_k f,\chi_k g)
 \bigr\|_{Z_{s_c}\cap X_{s_c}}^2.
\end{aligned}
\]
Apply this estimate separately to the two components of the data in
\eqref{small data-hyper}. For $(f^{(1)},g^{(1)})$, use
$e^{-\delta_0s/2}\le1$ and the homogeneous estimate \eqref{str: lin weighted}.
For $(f^{(2)},g^{(2)})$, use the preceding weighted energy estimate with
$\delta=\delta_0/2$. By the definition of the weighted data norms,
\[
\begin{aligned}
\bigl\|\Gamma S_{V_{a,h}}(\tau)(f,g)\bigr\|_{Z_{s_c}\cap X_{s_c}}
&\lesssim_{s_c,\delta_0}
 \|(f^{(1)},g^{(1)})\|_{\dot{\mathcal H}^{s_c}_{\chi}}
 +\|(f^{(2)},g^{(2)})\|_{\dot{\mathcal H}^{1}_{\chi}}\lesssim_{s_c,\delta_0}\eps .
\end{aligned}
\]

For $1<p<2$, we estimate the Duhamel term as follows.
	\begin{equation}
	\begin{aligned}
		&\left\|\Gamma(\tau,s)s^{-\frac{1}{2}-s_c}\int_0^\tau S_{V_{a,h}}(\tau-\mu) (0, \tilde{F}(\mu,s ))\ud \mu\right\|_{L_{\tau,s}^2}\\&\quad+\left\|\Gamma(\tau,s)s^{\frac{d-1}{2}-s_c}\int_0^\tau S_{V_{a,h}}(\tau-\mu) (0, \tilde{F}(\mu,s ) )\ud \mu\right\|_{L_{\tau}^2L_s^\infty}
 \\&\lesssim \Big\|e^{-(s_c-\frac{1}{2})\tau}s^{2-\frac{p}{2}-s_c} \tilde{F}(\tau,s )\Big\|_{L_\tau^{2/p}L_s^2}
 \\
&\lesssim \left\|\Gamma(\tau,s)s^{-\frac{1}{2}-s_c}w_{k-1}\right\|_{L_{\tau,s}^2}\cdot \left\|\Gamma(\tau,s)s^{\frac{d-1}{2}-s_c} w_{k-1}\right\|_{L_{\tau}^2L_s^\infty}^{p-1}.
	\end{aligned}
	\end{equation}	 Then, by the Christ--Kiselev lemma,
	$$
	\begin{aligned}
	\|\Gamma(\tau,s)w_k\|_{X_{s_c}\cap Z_{s_c}\cap B_{s_c}}
\lesssim \eps +\|\Gamma(\tau,s)w_{k-1}\|_{Z_{s_c}}\cdot\|\Gamma(\tau,s)w_{k-1}\|_{X_{s_c}}^{p-1}.
	\end{aligned}
	$$
For \(p>2\), take \(r=\frac{2(d+1)}{d+5}\). It suffices to consider \(0<\delta_0\le \frac{2-(s_c-\frac12)}{p}\), since \(\Gamma\) decreases as \(\delta_0\) increases. Using \(\gamma_{d,p}=(p-1)(s_c-\frac12)\), the cutoff bound, and Hölder’s inequality as in the \((t,x)\) case, we obtain
\[ \begin{aligned} &\|\Gamma(w_k-w_0)\|_{S_{s_c}\cap X_{s_c}\cap Z_{s_c}\cap B_{s_c}}\\ &\quad\lesssim \left\|s^{2-\frac1r-s_c} e^{-(s_c-\frac12+\gamma_{d,p})\tau} \left(\frac{s}{\sinh s}\right)^{2+\gamma_{d,p}} |w_{k-1}|^p\right\|_{L_\tau^rL_s^2}\\ &\quad\le \left\|s^{2-\frac1r-s_c}|\Gamma w_{k-1}|^p \right\|_{L_\tau^rL_s^2}\\ &\quad\le \|\Gamma w_{k-1}\|_{S_{s_c}}^{p-1} \left\|s^{2-\frac1r-s_c}\Gamma w_{k-1} \right\|_{L_\tau^2L_s^{\frac{2(d+1)}{d-3}}}\\ &\quad\le \|\Gamma w_{k-1}\|_{S_{s_c}}^{p-1} \|\Gamma w_{k-1}\|_{X_{s_c}}^{\frac4{d+1}} \|\Gamma w_{k-1}\|_{Z_{s_c}}^{\frac{d-3}{d+1}} . \end{aligned} \]

For the difference of two successive iterates, we have
	\begin{align*}
	\| \Gamma(\tau,s)(w_{k}-w_{k-1})\|_{Z_{s_c}}
&\lesssim 
	\| \Gamma(\tau,s)(w_{k-1}-w_{k-2})\|_{Z_{s_c}}\\&\qquad{}\times\left(\| \Gamma(\tau,s)w_{k-1}\|_{X_{s_c}}^{p-1}+\| \Gamma(\tau,s)w_{k-2}\|_{X_{s_c}}^{p-1} \right).
	\end{align*}

	For sufficiently small initial data, it follows that $w_k$ converges in $Z_{s_c}$.
\end{proof}
\section{Decomposition lemma}
\label{Appendix:DECOMlemma}
In this section, we prove the decomposition lemma, which extends Dodson's decomposition lemma \cite{Dodson, Dodson10} to general dimensions.
\begin{proof}[Proof of Lemma~\ref{decomposition lemma}]

The weighted radial function satisfies
	\[
	(\partial_t^2-\partial_r^2)(r^{\frac{d-1}{2}}u)
	=-r^{\frac{d-1}{2}}|u|^{p-1}u
	-(a+\lambda_d)r^{\frac{d-5}{2}}u.
	\]
Consequently, we have
	\begin{equation}\label{eq:decom_main}
	\begin{aligned}
	r^{\frac{d-1}{2}}u(t,r)&=\frac{1}{2}\left( (r+t-1)^{\frac{d-1}{2}}u_0(r+t-1)+(r-t+1)^{\frac{d-1}{2}}u_0(r-t+1)\right) \\&+\frac{1}{2}\int_{r-t+1}^{r+t-1}y^{\frac{d-1}{2}}u_1(y)\ud y\\&-\frac{1}{2}\int_1^t\int_{r-(t-\mu)}^{r+(t-\mu)}\left( y^{\frac{d-1}{2}}|u|^{p-1}u
	+(a+\lambda_d)y^{\frac{d-5}{2}}u\right) \ud y\ud \mu.
		\end{aligned}
	\end{equation}
After the time translation, $(u_0,u_1)=(u,\partial_t u)|_{t=1}$.
For each fixed $s>0$, we use the following formula only for $\tau$ near zero, so that both characteristics meet $t=1$ at positive radii.
Recalling the hyperbolic transform \eqref{hyperbolic transform}, we obtain 
\begin{equation}\label{eq:u and hu}
 \begin{aligned} s^{\frac{d-1}{2}}\tilde u(\tau,s) &=\frac{1}{2}\Big[ (e^{\tau+s}-1)^{\frac{d-1}{2}}u_0(e^{\tau+s}-1)\\
&\qquad +(1-e^{\tau-s})^{\frac{d-1}{2}}u_0(1-e^{\tau-s}) \Big]\\ &+\frac{1}{2}\int_{1-e^{\tau-s}}^{e^{\tau+s}-1} y^{\frac{d-1}{2}}u_1(y)\ud y\\ &-\frac{1}{2}\int_1^{e^\tau\cosh s} \int_{\mu-e^{\tau-s}}^{e^{\tau+s}-\mu} \Big[ y^{\frac{d-1}{2}}|u|^{p-1}u +(a+\lambda_d)y^{\frac{d-5}{2}}u \Big]\ud y\ud \mu\\&:=s^{\frac{d-1}{2}}\tilde u^{(1)}_{\rm lin}(\tau,s)+s^{\frac{d-1}{2}}\tilde u^{(2)}_{\rm lin}(\tau,s)+s^{\frac{d-1}{2}}\tilde u_{\rm non}(\tau,s).
  \end{aligned} \end{equation}
	\textbf{Part 1: Duhamel term $\tilde{u}_{\rm non}$.}
	\begin{equation}
	\begin{aligned}
		s^{\frac{d-1}{2}}\tilde u_{\rm non}(\tau,s)
		=-\frac{1}{2}\int_1^{e^\tau\cosh s}
		\int_{t-e^{\tau-s}}^{e^{\tau+s}-t}
		\bigl(r^{\frac{d-1}{2}}|u|^{p-1}u
		+(a+\lambda_d)r^{\frac{d-5}{2}}u\bigr)\ud r\ud t .
		\end{aligned}
	\end{equation}

\textbf{Case I: $\frac{1}{2}<s_c<1$.} Set $\Lambda_{t,x}=\{(t,x):t\ge1,\ |x|\ge t-\frac{1}{2}\}.$ We treat the endpoint separately below.
	Direct differentiation gives the following bound for the energy norm of $\tilde u_{\rm non}$.

	\begin{equation*}
	\aligned
	&\int_{0}^{k} (\partial_{s, \tau}(s^{\frac{d-1}{2}} 	\tilde{u}_{
\rm non})|_{\tau = 0})^{2} \ud s\\
	&\lesssim \int_{0}^{k} e^{2s} \Big(\int_{1}^{\cosh s} (e^{s} - t)^{\frac{d-1}{2}} |u|^{p - 1} u(t, e^{s} - t) \ud t\Big)^{2} \ud s \\& + \int_{0}^{k} e^{-2s} \Big(\int_{1}^{\cosh s} (t - e^{-s})^{\frac{d-1}{2}} |u|^{p - 1} u(t, t - e^{-s}) \ud t\Big)^{2} \ud s
	\\&{+} \int_{0}^{k} e^{2s} \Big(\int_{1}^{\cosh s} (e^{s} - t)^{\frac{d-5}{2}} u(t, e^{s} - t) \ud t\Big)^{2} \ud s \\& + \int_{0}^{k} e^{-2s} \Big(\int_{1}^{\cosh s} (t - e^{-s})^{\frac{d-5}{2}}  u(t, t - e^{-s}) \ud t\Big)^{2} \ud s.
	\endaligned
	\end{equation*}
	By H{\"o}lder's inequality and the fact that $e^s-\cosh s\sim e^s$ for $s\ge1$, we have, for $k\ge1$,
	\begin{align*}
	&\int_1^k e^{2s} (\int_{1}^{\cosh s} (e^{s} - t)^{\frac{d-1}{2}} |u|^{p - 1} u(t, e^{s} - t) \ud t)^{2} \ud s \\& \lesssim \int_1^k \int_{1}^{\cosh s} e^{3s} (e^{s} - t)^{d-1} |u|^{2p}(t, e^{s} - t) \ud t \ud s \\&
	{\lesssim\int_{\Lambda_{t,x}\cap\{\,t^2-r^2\le1,\ 1\le r\le e^k\,\}}
		|u(t,r)|^{2p}r^{d+1}\ud r\ud t}
	\\&\lesssim \|u\|_{L_{t,x}^{\frac{(d+1)(p-1)}{2}}({\Lambda_{t,x}})}^{\frac{(d+1)(p-1)}{2}}\cdot \Big\| |x|^{\frac{d}{2}-s_c} u\Big\|_ {L_{t,x}^\infty({\Lambda_{t,x}})}^{\frac{(d+1)-p(d-3)}{2}}
	e^{2(s_{c} - \frac{1}{2})k}\lesssim \eps\cdot 
	e^{2(s_{c} - \frac{1}{2})k}.
	\end{align*}
	The norms $\|u\|_{L_{t,x}^{\frac{(d+1)(p-1)}{2}}({\Lambda_{t,x}})}^{\frac{(d+1)(p-1)}{2}}$ and $\| |x|^{\frac{d}{2}-s_c} u\|_ {L_{t,x}^\infty({\Lambda_{t,x}})}$ are invariant under the scaling \eqref{scaling} and small outside the light cone.
	
	Since $t-e^{-s}\gtrsim1$ for $s\ge1$ and $t\ge1$, a change of variables and H{\"o}lder's inequality give 
	\begin{equation*}
	\aligned
	&\int_{1}^{\infty} e^{-2s} \Big(\int_{1}^{\cosh s} (t - e^{-s})^{\frac{d-1}{2}} |u|^{p - 1} u(t, t - e^{-s}) \ud t\Big)^2  \ud s \\& \lesssim \int_{1}^{\infty} \int_{1}^{\cosh s} e^{-s} (t - e^{-s})^{d-1} |u|^{2p}(t, t-e^{-s} ) \ud t \ud s \\ &
	{\lesssim\int_{\Lambda_{t,x}\cap\{\,t^2-r^2\le1,\ r\ge1-e^{-1}\,\}}
		|u(t,r)|^{2p}r^{d-1}\ud r\ud t}
	\\&\lesssim	\|u\|_{L_{t,x}^{\frac{(d+1)(p-1)}{2}}({\Lambda_{t,x}})}^{\frac{(d+1)(p-1)}{2}}\cdot \Big\| |x|^{\frac{d}{2}-s_c} u\Big\|_ {L_{t,x}^\infty({\Lambda_{t,x}})}^{\frac{(d+1)-p(d-3)}{2}} \lesssim \eps.
	\endaligned
	\end{equation*}
	For $0<s\le 1$, we have
	\begin{equation*}
	\aligned
	&{\Bigl(}\int_{0}^{1} e^{-2s} \Big(\int_{1}^{\cosh s} (t - e^{-s})^{\frac{d-1}{2}}
	|u|^{p - 1} u(t, t - e^{-s}) \ud t\Big)^{2} \ud s{\Bigr)^{\frac{1}{2}}} \\ &\lesssim \int_{1}^{3} \Big(\int_{t^{2} - r^{2} \leq 1} {|u(t, r)|^{2p}} r^{d-1} \ud r\Big)^{\frac{1}{2}} \ud t
	\\&\lesssim \int_{1}^{3} 	\left\|  |x|^{\frac{d}{2}-s_c}u\right\| _{L_x^{\infty}(t^2-r^2\le 1)}^{p} \cdot\left( \int_{t^2-r^2\le 1} |x|^{2p(s_c-\frac{d}{2})+d-1} \ud r	\right)^{\frac{1}{2}} \ud t\\&\lesssim \int_{1}^{3} (t - 1)^{\frac{s_c}{2}-1}\ud t.
	\endaligned
	\end{equation*}

	Similarly, using $e^s-\cosh s\sim e^s$ for $s\ge1$, we obtain
	\begin{equation*}
	\aligned
	&\int_1^k e^{2s} \Big(\int_{1}^{\cosh s} (e^{s} - t)^{\frac{d-5}{2}}  u(t, e^s-t ) \ud t\Big)^{2} \ud s \\& \lesssim \int_1^k \int_{1}^{\cosh s} e^{3s} (e^{s} - t)^{d-5} u^2(t, e^s-t ) \ud t \ud s \\ &
	{\lesssim\int_{\Lambda_{t,x}\cap\{\,t^2-r^2\le1,\ 1\le r\le e^k\,\}}
		|u(t,r)|^2r^{d-3}\ud r\ud t}
	\\& \lesssim \Big\| |x|^{\frac{d}{2}-s_c}u\Big\|_{L_{t,x}^\infty{(\Lambda_{t,x})}}^2e^{2(s_{c} - \frac{1}{2})k}\lesssim \eps \cdot e^{2(s_{c} - \frac{1}{2})k}.
	\endaligned
	\end{equation*}
	Again, $t-e^{-s}\gtrsim1$ for $s\ge1$ and $t\ge1$, so a change of variables and H{\"o}lder's inequality give
	\begin{equation*}
	\aligned
	&\int_{1}^{\infty} e^{-2s} \Big(\int_{1}^{\cosh s} (t - e^{-s})^{\frac{d-5}{2}}  u(t, t - e^{-s}) \ud t\Big)^{2} \ud s \\& \lesssim \int_{1}^{\infty} \int_{1}^{\cosh s} e^{-s} (t - e^{-s})^{d-5} u^2(t, t-e^{-s}) \ud t \ud s \\ &
	{\lesssim\int_{\Lambda_{t,x}\cap\{\,t^2-r^2\le1,\ r\ge1-e^{-1}\,\}}
		|u(t,r)|^2r^{d-5}\ud r\ud t\lesssim\eps.}
	\endaligned
	\end{equation*}
	Also, by the radial Sobolev embedding theorem and Young's inequality,
	\begin{equation*}
	\aligned
	&{\Bigl(}\int_{0}^{1} e^{-2s} \Big(\int_{1}^{\cosh s} (t - e^{-s})^{\frac{d-5}{2}}
	u(t, t - e^{-s}) \ud t\Big)^{2} \ud s{\Bigr)^{\frac{1}{2}}} \\ &\lesssim \int_{1}^{3} \Big(\int_{t^{2} - r^{2} \leq 1} u(t, r)^{2} r^{d-5} \ud r\Big)^{\frac{1}{2}} \ud t \lesssim\int_{1}^{3} (t - 1)^{\frac{s_c}{2}-1}\ud t < \infty.
	\endaligned
	\end{equation*}
\textbf{Case II: $s_c=\frac{1}{2}$.} This is the conformal case, which is compatible with the hyperbolic transform, and we obtain
 $$
 \int_1^\infty \left|\left.\partial_{\tau,s}\bigl(s^{\frac{d-1}{2}}\tilde u_{\rm non}\bigr)\right|_{\tau=0}\right|^2\ud s\lesssim
 \big\||x|^{\frac{d-1}{d+3}}u\big\|_{L^{\frac{2(d+3)}{d-1}}_{t,x}(\Lambda_{t,x})}^{\frac{2(d+3)}{d-1}}
 +
 \big\||x|^{-1}u\big\|_{L^2_{t,x}(\Lambda_{t,x})}^2<\infty.
 $$
On the remaining interval,
$$
\int_0^1 \left|\left.\partial_{\tau,s}\bigl(s^{\frac{d-1}{2}}\tilde u_{\rm non}\bigr)\right|_{\tau=0}\right|^2\ud s
\lesssim\int_{1}^{3} (t - 1)^{\frac{s_c}{2}-1}\ud t < \infty.
$$

	This completes the estimate for the Duhamel term.\par
	\noindent
	\textbf{$\bullet$ Part 2: Linear term I} 
	
	We first consider  $$s^{\frac{d-1}{2}}\tilde{u}^{(1)}_{\rm lin}=\frac{1}{2}\Big[ (e^{\tau+s}-1)^{\frac{d-1}{2}}u_0(e^{\tau+s}-1) +(1-e^{\tau-s})^{\frac{d-1}{2}}u_0(1-e^{\tau-s}) \Big].$$	The two summands correspond to the characteristic directions $r+t$ and $r-t$. We decompose each summand in physical space and in frequency. Each summand $f$ satisfies $\partial_\tau f=\pm\partial_s f$, with the sign determined by the characteristic direction. Thus, it is enough to estimate the derivative with respect to $s$.

	\noindent
	\textbf{Case I: $\frac{1}{2}<s_c<1$.}\\
	Take $\phi \in C_{0}^{\infty}(\mathbb{R}^{d})$ such that $\phi = 1$ on $|x| \leq 1$ and $\phi$ is supported on $|x| \leq 2$. Let $n$ be an integer satisfying $2^{n} \sim 2R$ (the scale used in \eqref{scale}). Observe that \[s^{\frac{d-1}{2}}\partial_s\tilde{u}_{\rm lin}=\partial_s(s^{\frac{d-1}{2}}\tilde{u}_{\rm lin})-\frac{d-1}{2}(s^{\frac{d-3}{2}}\tilde{u}_{\rm lin}).\]
	
	\par\begingroup
	After the rescaling in \eqref{scale}, choose $n$ with $2^n\simeq2R$
		so that its high-frequency cutoff lies in the small tail from
		\eqref{w-data}. Thus
		\[
		\|P_{\ge n}u_0\|_{\dot H^{s_c}}
		+\|P_{\ge n}u_1\|_{\dot H^{s_c-1}}
		+\|(1-\phi)u_0\|_{\dot H^{s_c}}
		+\|(1-\phi)u_1\|_{\dot H^{s_c-1}}\lesssim\eps.
		\]
	\par\endgroup
	\textbf{Region 1.1: $|e^{s}-1| \lesssim 1$}, i.e., $0<s\lesssim 1$.
	By a change of variables and Hardy's inequality,
	\begin{equation}\label{low-ds-1}
	\begin{aligned}
	&\| \partial_{s} [\phi(e^{\tau + s} - 1) P_{\leq n} u_{0}(e^{\tau + s} - 1) \cdot (e^{\tau + s} - 1)^{\frac{d-1}{2}} ]|_{\tau = 0} \|_{L^{2}([0, \infty))} 
	\\&{\lesssim
		\left(\int_0^2
		\left(|\partial_rP_{\le n}u_0(r)|^2+
		\left|\frac{P_{\le n}u_0(r)}r\right|^2\right)
		r^{d-1}\ud r\right)^{\frac{1}{2}}}
	\lesssim 2^{n (1 - s_{c})} \| u_{0} \|_{\dot{H}^{s_{c}}(\mathbb{R}^{d})},
 	\end{aligned}
	\end{equation}
and
	\begin{equation}\label{low-ds-2}
	\begin{aligned}	
	&\| s^{\frac{d-3}{2}} [\phi(e^{\tau + s} - 1) P_{\leq n} u_{0}(e^{\tau + s} - 1) \cdot \Big(\frac{e^{\tau + s} - 1}{s}\Big)^{\frac{d-1}{2}} ]|_{\tau = 0} \|_{L^{2}([0, \infty))} 
	\\&\lesssim\left(\int_0^2\Big|\frac{P_{\leq n} u_{0}(r)}{r}\Big|^2 \cdot r^{d-1}\ud r\right)^{\frac{1}{2}}
	\lesssim 2^{n (1 - s_{c})} \| u_{0} \|_{\dot{H}^{s_{c}}(\mathbb{R}^{d})}.
	\end{aligned}
	\end{equation}
For the high-frequency part, we obtain
	\begin{equation}\label{high-1}
	\| \phi(e^{\tau + s} - 1) (P_{\ge n} u_{0})(e^{\tau + s} - 1) \cdot \Big(\frac{e^{\tau + s} - 1}{s}\Big)^{\frac{d-1}{2}}|_{\tau = 0} \|_{\dot{H}^{s_{c}}(\mathbb{R}^{d})} \lesssim \|P_{\ge n} u_0\|_{\dot{H}^{s_c}}\le\epsilon.
	\end{equation}
	\textbf{Region 1.2: $|e^{s}-1| \gtrsim 1$},	i.e., $1\lesssim s<\infty$.\\
Choose the smooth cutoffs so that
		$\operatorname{supp}\chi_k\subset[k-1,k+1]$
		and $\sum_{k\ge1}\chi(s-k)=1$, so	\begin{equation*}
		1 = \phi(e^s-1)+{[1-\phi(e^s-1)]}\sum_{k \ge 1} \chi(s - k),
		\end{equation*}
	where Region~1.1 covers a neighborhood of zero. Thus
	\begin{equation}
	\begin{aligned}
	&[1 - \phi(e^{\tau + s} - 1)] {u_0(e^{\tau+s}-1)
		\Bigl(\frac{e^{\tau+s}-1}{s}\Bigr)^{\frac{d-1}{2}}}|_{\tau=0}\\&=\sum_{k\ge 1}\chi(s-k){[1-\phi(e^{\tau+s}-1)]}u_{0}(e^{\tau + s} - 1) \cdot \Big(\frac{e^{\tau + s} - 1}{s}\Big)^{\frac{d-1}{2}}|_{\tau = 0}.
		\end{aligned}
	\end{equation}

Choose $\psi\in C_c^\infty((e^{-3},e^3))$ with
$0\le\psi\le1$ and $\psi=1$ on $[e^{-2},e^2]$, and set
$\psi_k(r)=\psi(e^{-k}r)$.
A change of variables and the radial Sobolev embedding yield
	\begin{equation}\label{high-2}
	\aligned
	&\| \chi(s - k) [1 - \phi(e^{\tau + s} - 1)] u_{0}(e^{\tau + s} - 1) \cdot \Big(\frac{e^{\tau + s} - 1}{s}\Big)^{\frac{d-1}{2}}|_{\tau = 0} \|_{\dot{H}^{s_{c}}}\\ 
	&{\lesssim e^{k(s_c-\frac{1}{2})}
		\|\psi_k(1-\phi)u_0\|_{\dot H^{s_c}}
}.
	\endaligned
	\end{equation}
As a result,
\[ \sum_{k\ge1}\|\psi_k(1-\phi)u_0\|_{\dot H^{s_c}}^2 \lesssim\|(1-\phi)u_0\|_{\dot H^{s_c}}^2 \lesssim\epsilon^2. \]
	
We next consider the other characteristic direction.\par
	\noindent
	\textbf{Region 2.1:} $|1-e^{-s}|\lesssim 1$, i.e., $0<s< \infty$.
	\begin{equation}\label{low-ds-3}
	\aligned
	&\| \partial_{s} [ (P_{\leq n } u_{0})(1 - e^{\tau - s}) \cdot (1 - e^{\tau - s})^{\frac{d-1}{2}}]|_{\tau = 0} \|_{L^{2}([0, \infty))} 
	\\&=\left( \int_0^1(1-r)
\left|\partial_r\left[r^{\frac{d-1}{2}}P_{\le n}u_0(r)\right]\right|^2\ud r\right)^{\frac{1}{2}} \\
&\lesssim \|\nabla P_{\le n}u_0\|_{L^2(\mathbb R^d)}\lesssim 2^{n(1-s_c)}\|u_0\|_{\dot H^{s_c}}.
	\endaligned
	\end{equation}

We also have
	$$
	\begin{aligned}
	\left\|\left. \frac{P_{\leq n} u_0\left(1-e^{\tau-s}\right)}{s} \cdot{\left(1-e^{\tau-s}\right)^{\frac{d-1}{2}}}\right|_{\tau=0}\right\|_{L^2([0, \infty))}  \lesssim 2^{n\left(1-s_c\right)}\left\|u_0\right\|_{\dot{H}^{s_c}\left(\mathbb{R}^d\right)} .
	\end{aligned}
	$$
For the high-frequency part, we obtain
	\begin{equation}\label{high-3}
	\begin{aligned}
	&\Big\|  (P_{> n } u_{0})(1 - e^{\tau - s}) \cdot \Big(\frac{1 - e^{\tau - s}}{s}\Big)^{\frac{d-1}{2}}|_{\tau = 0} \Big\|_{\dot{H}^{s_c}(\mathbb{R}^{d})} \lesssim \eps.
	\end{aligned}
	\end{equation}

	These bounds complete the estimate for $s^{\frac{d-1}{2}}\tilde u_{\rm lin}^{(1)} (\tau ,s)$.
	\par\smallskip\noindent
	
\textbf{$\bullet$ Part 3: Linear term II.}

 Recall that
\[
 s^{\frac{d-1}{2}}\tilde u^{(2)}_{\rm lin}(\tau,s)
 =\frac{1}{2}\int_{1-e^{\tau-s}}^{e^{\tau+s}-1}
 r^{\frac{d-1}{2}}u_1(r)\ud r.
\]
As in Part 2, write
\[
 u_1=\phi P_{\le n}u_1+g,\qquad
 g=u_1-\phi P_{\le n}u_1
   =(1-\phi)u_1+\phi P_{>n}u_1,
 \qquad \|g\|_{\dot H^{s_c-1}}\lesssim\eps.
\]
For the first term, define
\[
 s^{\frac{d-1}{2}}\tilde v^{(2)}_{\rm lin}(\tau,s)
 =\frac{1}{2}\int_{1-e^{\tau-s}}^{e^{\tau+s}-1}
 r^{\frac{d-1}{2}}\phi(r)P_{\le n}u_1(r)\ud r.
\]
It follows that
\begin{align*}
 &\left\|\left.s^{\frac{d-1}{2}}\partial_{s}
   \tilde v^{(2)}_{\rm lin}
   \right|_{\tau=0}\right\|_{L^2}
 +\left\|\left.s^{\frac{d-3}{2}}\tilde v^{(2)}_{\rm lin}
   \right|_{\tau=0}\right\|_{L^2}
 \lesssim 2^{n(1-s_c)}\|u_1\|_{\dot H^{s_c-1}}.
\end{align*}

Recall the free wave identity
\[
 \frac{\sin(t\sqrt{-\Delta})}{\sqrt{-\Delta}}g
 =\partial_t\bigl(\cos(t\sqrt{-\Delta})\Delta^{-1}g\bigr).
\]
As in \eqref{eq:u and hu}, we define
\begin{equation}\label{eq:velocity-primitive}
 f(r)=r^{-\frac{d-1}{2}}\int_0^r y^{\frac{d-1}{2}}g(y)\ud y,
 \qquad
 \partial_r\bigl(r^{\frac{d-1}{2}}f(r)\bigr)
 =r^{\frac{d-1}{2}}g(r).
\end{equation}
We claim that, for $\frac{1}{2}<s_c<1$,
\begin{equation}\label{eq:velocity-primitive-bound}
\begin{aligned}
 \|f\|_{\dot H^{s_c}}\lesssim_{d,s_c}\|g\|_{\dot H^{s_c-1}}\lesssim\eps.
\end{aligned}
\end{equation}
Set $f_0=\Delta^{-1}g$. Since $g=f_0''+(d-1)f_0'/r$, integration by parts in
\eqref{eq:velocity-primitive}, followed by the substitution $y=\theta r$, gives
\begin{equation}\label{eq:f=f_0+err}
f(r)=f_0'(r)+\frac{d-1}{2}
\int_0^1\theta^{\frac{d-3}{2}}f_0'(\theta r)\ud\theta.
\end{equation}

Minkowski's inequality and Sobolev scaling yield
\[
\begin{aligned}
\|f\|_{\dot H^{s_c}}
&\le\left(1+\frac{d-1}{2}
\int_0^1\theta^{s_c-\frac32}\ud\theta\right)
\|f_0'\|_{\dot H^{s_c}}\\
&=\left(1+\frac{d-1}{2(s_c-\frac{1}{2})}\right)
\|\partial_r(\Delta^{-1}g)\|_{\dot H^{s_c}}
\lesssim_{d,s_c}\|g\|_{\dot H^{s_c-1}}.
\end{aligned}
\]
The contribution of $g$ is
\begin{equation}\label{eq:velocity-reduction}
\begin{aligned}
 s^{\frac{d-1}{2}}\tilde w^{(2)}_{\rm lin}(\tau,s)
=\frac{1}{2}\Big[
 (e^{\tau+s}-1)^{\frac{d-1}{2}}f(e^{\tau+s}-1)
 -(1-e^{\tau-s})^{\frac{d-1}{2}}f(1-e^{\tau-s})\Big],
\end{aligned}
\end{equation}
and the time derivative can be written as
\begin{equation}\label{eq:velocity-reduction-trace}
\begin{aligned}
\left.s^{\frac{d-1}{2}}\partial_\tau
        \tilde w^{(2)}_{\rm lin}(\tau,s)\right|_{\tau=0}
&=\frac{1}{2}\left[
 e^{\tau+s}(e^{\tau+s}-1)^{\frac{d-1}{2}}f'(e^{\tau+s}-1)
 \right]_{\tau=0}\\
&+\frac{1}{2}\left[
 e^{\tau-s}(1-e^{\tau-s})^{\frac{d-1}{2}}f'(1-e^{\tau-s})
 \right]_{\tau=0}\\
&\quad+\frac{d-1}{4}\left[
 e^{\tau+s}(e^{\tau+s}-1)^{\frac{d-3}{2}}f(e^{\tau+s}-1)
 \right]_{\tau=0}\\
&\quad+\frac{d-1}{4}\left[
 e^{\tau-s}(1-e^{\tau-s})^{\frac{d-3}{2}}f(1-e^{\tau-s})
 \right]_{\tau=0}.
\end{aligned}
\end{equation}
$\bullet$ The two terms in \eqref{eq:velocity-reduction} and the terms in
\eqref{eq:velocity-reduction-trace} where the derivative falls on $f$
are treated as in Part 2, with $u_0$ and $u'_0$ replaced by $f$ and $f'$, respectively.\\
$\bullet$ The last two terms in
\eqref{eq:velocity-reduction-trace} have the same characteristic form
as the first two. For example,
$$
 e^{\tau+s}(e^{\tau+s}-1)^{\frac{d-3}{2}}f(e^{\tau+s}-1)= e^{\tau+s}(e^{\tau+s}-1)^{\frac{d-1}{2}} \frac{f(e^{\tau+s}-1)}{e^{\tau+s}-1}.
$$
We then replace $f'$ by $f/r$. Together with 
\eqref{eq:velocity-primitive-bound}, this gives the required estimate
\[
\|f'\|_{\dot H^{s_c-1}}+\|f/r\|_{\dot H^{s_c-1}}
\lesssim\|f\|_{\dot H^{s_c}}\lesssim\eps.
\]
\textbf{Case II: $s_c=\frac{1}{2}$}\\
We give the modifications required at the endpoint.
 
  (i) Choose smooth cutoffs $\chi_k$ such that
 $$ \sum_{k\ge1}\chi_k(s)=1-\phi(s),
\quad
  \operatorname{supp}\chi_k\subset\{|s-k\ln2|\le 1\}.
  $$
For the endpoint analogue of \eqref{high-3}, write
 \[
 \begin{aligned}
 &\left(\frac{1-e^{-s}}s\right)^{\frac{d-1}{2}}
 (P_{\ge n}u_0)(1-e^{-s})\\
 &\quad=\phi(s)\left(\frac{1-e^{-s}}s\right)^{\frac{d-1}{2}}
 (P_{\ge n}u_0)(1-e^{-s})+V(s)+W(s),
 \end{aligned}
 \] where
  \[
\begin{aligned}
V(s)
&=\sum_{k\ge1}\chi_k(s)
\left(\frac{1-e^{-s}}s\right)^{\frac{d-1}{2}}
(P_{\le k}P_{\ge n}u_0)(1-e^{-s}),\\
W(s)
&=\sum_{k\ge1}\chi_k(s)
\left(\frac{1-e^{-s}}s\right)^{\frac{d-1}{2}}
(P_{>k}P_{\ge n}u_0)(1-e^{-s}).
\end{aligned}
\]
Following Dodson's argument~\cite{Dodson}, we obtain
$$
\|V\|_{\dot H^1}+\|W\|_{\dot H^{\frac{1}{2}}}
\lesssim_d\|P_{\ge n}u_0\|_{\dot H^{\frac{1}{2}}}\lesssim \eps.
$$

(ii) Estimate~\eqref{eq:velocity-primitive-bound} does not hold for $s_c=\frac{1}{2}$, so we split the two contributions
in \eqref{eq:f=f_0+err}. Since we still have 
$$
 \|f_0'\|_{\dot H^{\frac{1}{2}}}
 \lesssim_d\|f_0\|_{\dot H^{\frac{3}{2}}}
 =\|g\|_{\dot H^{-\frac{1}{2}}}\lesssim\eps,
$$
the $f_0'$ contribution in \eqref{eq:velocity-reduction} is treated as in Part 2. For the integral contribution, \eqref{eq:velocity-reduction} gives
\begin{equation}\label{eq:velocity-integral-endpoint}
 s^{\frac{d-1}{2}}\tilde w^{(2)}_{\rm lin,int}(\tau,s)
 =\frac{d-1}{4}\int_{1-e^{\tau-s}}^{e^{\tau+s}-1}
 r^{\frac{d-3}{2}}f_0'(r)\ud r.
\end{equation}
Here $\tilde w^{(2)}_{\rm lin,int}$ denotes only this contribution.

\emph{Exterior region.} Differentiating \eqref{eq:velocity-integral-endpoint} gives
\[
\begin{aligned}
 \left.\partial_s\bigl(s^{\frac{d-1}{2}}
 \tilde w^{(2)}_{\rm lin,int}\bigr)\right|_{\tau=0}
 &=\frac{d-1}{4}\Big[
 e^s(e^s-1)^{\frac{d-3}{2}}f_0'(e^s-1)
\\
 &\qquad -e^{-s}(1-e^{-s})^{\frac{d-3}{2}}f_0'(1-e^{-s})\Big],\\
 \left.\partial_\tau\bigl(s^{\frac{d-1}{2}}
 \tilde w^{(2)}_{\rm lin,int}\bigr)\right|_{\tau=0}
 &=\frac{d-1}{4}\Big[
 e^s(e^s-1)^{\frac{d-3}{2}}f_0'(e^s-1)
\\
 &\qquad +e^{-s}(1-e^{-s})^{\frac{d-3}{2}}f_0'(1-e^{-s})\Big].
\end{aligned}
\]
Changing variables and applying Hardy's inequality give
\[
\begin{aligned}
 &\int_1^\infty\Big(
 |e^s(e^s-1)^{\frac{d-3}{2}}f_0'(e^s-1)|^2
 +|e^{-s}(1-e^{-s})^{\frac{d-3}{2}}f_0'(1-e^{-s})|^2
 \Big)\ud s\\
 &=\int_{e-1}^\infty(1+r)r^{d-3}|f_0'(r)|^2\ud r
 +\int_{1-e^{-1}}^1(1-r)r^{d-3}|f_0'(r)|^2\ud r\\
 &\lesssim_d\int_0^\infty r^{d-2}|f_0'(r)|^2\ud r
 \lesssim_d\|f_0'\|_{\dot H^{\frac{1}{2}}}^2.
\end{aligned}
\]
Consequently,
\begin{equation}\label{eq:velocity-integral-exterior}
 \|(1-\phi)\tilde w^{(2)}_{\rm lin,int}(0)\|_{\dot H^1}
 +\|(1-\phi)\partial_\tau\tilde w^{(2)}_{\rm lin,int}(0)\|_{L^2}
 \lesssim_d\|g\|_{\dot H^{-\frac{1}{2}}}\lesssim\eps.
\end{equation}

\emph{Interior region.} 
In \eqref{eq:velocity-integral-endpoint}, set $r_\theta(s)=(1-\theta)(1-e^{-s})+\theta(e^s-1)$ for $0\le\theta\le1$. Then
\[
 \phi(s)\tilde w^{(2)}_{\rm lin,int}(0,s)
 =\frac{d-1}{4}\int_0^1
 \phi(s)s\frac{e^s+e^{-s}-2}{s^2}
 \left(\frac{r_\theta(s)}s\right)^{\frac{d-3}{2}}
 f_0'(r_\theta(s))\ud\theta.
\]
On the support of the cutoff, $r_\theta(s)\simeq s$ and $r_\theta'(s)\simeq1$, uniformly in $\theta$.

Minkowski's inequality and a change of variables give
\[
\begin{aligned}
 \|\phi\tilde w^{(2)}_{\rm lin,int}(0)\|_{L^2}
 \lesssim_d\|f_0'\|_{L^2},\quad
 \|\phi\tilde w^{(2)}_{\rm lin,int}(0)\|_{\dot H^1}
 \lesssim_d\|f_0'/r\|_{L^2}
 \lesssim_d\|f_0'\|_{\dot H^1}.
\end{aligned}
\]
Interpolation gives
\[
 \|\phi\tilde w^{(2)}_{\rm lin,int}(0)\|_{\dot H^{\frac{1}{2}}}
 \lesssim_d\|f_0'\|_{\dot H^{\frac{1}{2}}}\lesssim \eps.
\]
For the time derivative,
\[
\begin{aligned}
 \phi(s)\partial_\tau\tilde w^{(2)}_{\rm lin,int}(0,s)
 =\frac{d-1}{4s}\Bigg[
 &\phi(s)e^s\left(\frac{e^s-1}s\right)^{\frac{d-3}{2}}
 f_0'(e^s-1)\\
 +{}&\phi(s)e^{-s}\left(\frac{1-e^{-s}}s\right)^{\frac{d-3}{2}}
 f_0'(1-e^{-s})\Bigg].
\end{aligned}
\]
By the dual fractional Hardy inequality and the preceding formula,
\begin{align*}
&\|\phi\partial_\tau\tilde w^{(2)}_{\rm lin,int}(0)\|_{\dot H^{-\frac{1}{2}}}\\
&\lesssim_d
\|s^{\frac{1}{2}}\phi\partial_\tau\tilde w^{(2)}_{\rm lin,int}(0)\|_{L^2}\\
&\lesssim_d
\left\|s^{-\frac{1}{2}}\phi(s)e^s
\left(\frac{e^s-1}{s}\right)^{\frac{d-3}{2}}
f_0'(e^s-1)\right\|_{L^2}\\
&\quad+
\left\|s^{-\frac{1}{2}}\phi(s)e^{-s}
\left(\frac{1-e^{-s}}{s}\right)^{\frac{d-3}{2}}
f_0'(1-e^{-s})\right\|_{L^2}\\
&\lesssim_d\|r^{-\frac{1}{2}}f_0'\|_{L^2}
\lesssim_d\|f_0'\|_{\dot H^{\frac{1}{2}}}
\lesssim\epsilon.
\end{align*}
Indeed, on the support of $\phi$, where $0<s\le2$, both changes of variables
$r=e^s-1$ and $r=1-e^{-s}$ satisfy $r\simeq s$ and $\ud r/\ud s\simeq1$,
and the remaining coefficients are bounded. Thus each weighted $L^2$ norm
is bounded by $C_d\|r^{-\frac{1}{2}}f_0'\|_{L^2}$.
We then apply the fractional Hardy inequality and the bound for $f_0'$ above.

Thus,
\begin{equation}\label{eq:velocity-integral-interior}
 \|\phi\tilde w^{(2)}_{\rm lin,int}(0)\|_{\dot H^{\frac{1}{2}}}
 +\|\phi\partial_\tau\tilde w^{(2)}_{\rm lin,int}(0)\|_{\dot H^{-\frac{1}{2}}}
 \lesssim_d\|g\|_{\dot H^{-\frac{1}{2}}}\lesssim\eps.
\end{equation}

\end{proof}

\renewcommand{\bibname}{References}

\end{document}